\documentclass[12pt,
]{extarticle}
\usepackage{amssymb,amsfonts,amsthm,amsmath,bbold} 
\usepackage{mathrsfs,pifont}
\usepackage[all]{xy}
\usepackage{array}
\usepackage{tikz}
\usetikzlibrary{arrows.meta}
\usepackage[mathscr]{euscript}
\usepackage{etoc}

\usepackage[top=1.2in, bottom=1.2in, left=0.5in,
right=0.5in]{geometry}

\usepackage{graphicx} 

\usepackage{polyglossia}
\setdefaultlanguage{english}
\setotherlanguage[variant=polytonic]{greek}

\newfontfamily\greekfont[
  Path=./, Extension=.ttf,
  UprightFont=LibertinusSerif-Regular,
  ItalicFont=LibertinusSerif-Regular,
  BoldFont=LibertinusSerif-Regular,
  BoldItalicFont=LibertinusSerif-Regular,
  Script=Greek]{LibertinusSerif-Regular}

\title{Unfolding the charts}
\author{Andrei Okounkov}
\date{}

\newcommand{\bP}{\mathbb{P}}

\newcommand{\Z}{\mathbb{Z}}

\newcommand{\Q}{\mathbb{Q}}
\newcommand{\C}{\mathbb{C}}
\newcommand{\Ct}{\mathbb{C}^\times}
\newcommand{\R}{\mathbb{R}}
\newcommand{\cO}{\mathscr{O}}

\newcommand{\cA}{\mathscr{A}}
\newcommand{\cX}{\mathscr{X}}
\newcommand{\cM}{\mathscr{M}}
\newcommand{\cMb}{\overline{\mathscr{M}}}

\newcommand{\bPi}{\boldsymbol{\Pi}}

\newcommand{\bx}{\boldsymbol{x}}
\newcommand{\bv}{\boldsymbol{v}}

\newcommand{\GW}{\mathsf{GW}}
\newcommand{\DT}{\mathsf{DT}}

\newcommand{\HBM}{H^{\textup{\textsc{BM}}}}

\DeclareMathOperator{\Aut}{Aut}

\DeclareMathOperator{\pt}{\mathsf{pt}}

\DeclareMathOperator{\Ker}{Ker}

\DeclareMathOperator{\Gr}{Gr}
\DeclareMathOperator{\Reg}{Reg}
\DeclareMathOperator{\Hilb}{Hilb}
\DeclareMathOperator{\Chow}{Chow}
\DeclareMathOperator{\cycle}{cycle}
\DeclareMathOperator{\sgn}{sgn}

\newtheorem{Theorem}{Theorem}

\newtheorem*{Corollary*}{Corollary}

\theoremstyle{definition}

\definecolor{clr1}{RGB}{0,140,60}
  \definecolor{clr2}{RGB}{0,140,255}

\usepackage[backrefs,msc-links]{amsrefs}
\usepackage{hyperref}
\hypersetup{
    colorlinks=true,
    linkcolor=clr2,
    filecolor=clr2,      
    urlcolor=clr2,
    citecolor=clr1
    }

\newcommand{\sqcuptimesPic}[2]{%
  \vcenter{\hbox{\tikz[x=1ex,y=1ex,scale=#1,line width=#2,
                        line cap=butt,line join=miter]{%
    \draw (0,1.6)--(0,0)--(1.6,0)--(1.6,1.6);   
    \draw (0,1.6)--(1.6,0);                     
    \draw (0,0)--(1.6,1.6);}}}}
\newcommand{\sqcuptimes}{\mathbin{\mathchoice
  {\sqcuptimesPic{1}{0.4pt}}{\sqcuptimesPic{1}{0.4pt}}
  {\sqcuptimesPic{0.72}{0.3pt}}{\sqcuptimesPic{0.52}{0.25pt}}}}

\newcommand{\starfootnotetext}[1]{%
  \begingroup
  \renewcommand{\thefootnote}{\fnsymbol{footnote}}%
  \footnotetext[1]{#1}%
  \endgroup}

\newcommand{\skwu}{%
  \mathbin{
    \begin{tikzpicture}[
      baseline=0pt,
      scale=0.1,
      line width=0.6pt,
      line join=round
    ]
  
    \draw (-1,1) -- (1,-1);
    \draw[densely dotted] (-1,-1)--(-0.3,-0.3) (0.3,0.3)--(1,1);
      
    \end{tikzpicture}%
  }%
}

\newcommand{\skwd}{%
  \mathbin{
    \begin{tikzpicture}[
      baseline=0pt,
      scale=0.1,
      line width=0.6pt,
      line join=round
    ]
  
    \draw [densely dotted] (-1,1) -- (1,-1);
    \draw (-1,-1)--(-0.3,-0.3) (0.3,0.3)--(1,1);
      
    \end{tikzpicture}%
  }%
}

\newcommand{\skw}{%
  \mathbin{
    \begin{tikzpicture}[
      baseline=0pt,
      scale=0.1,
      line width=0.6pt,
      line join=round
    ]
  
      \draw (-1,1) -- (1,-1) (-1,-1)--(-0.3,-0.3) (0.3,0.3)--(1,1);
      
    \end{tikzpicture}%
  }%
}
  
\newcommand{\crss}{%
  \mathbin{
    \begin{tikzpicture}[
      baseline=0pt,
      scale=0.1,
      line width=0.6pt,
      line join=round
    ]
  
      \draw (-1,1) -- (1,-1) (-1,-1)--(1,1);
      
    \end{tikzpicture}%
  }%
}

\newcommand{\tetrahedron}{%
  \mathbin{
    \begin{tikzpicture}[
      baseline=0pt,
      scale=0.4,
      line width=0.4pt,
      line join=round
    ]
      \coordinate (A) at (0.4, 0.75);   
      \coordinate (B) at (0, 0.15);     
      \coordinate (C) at (0.45, -0.1);  
      \coordinate (D) at (0.85, 0.2);   

      \draw (A) -- (B) -- (C) -- cycle;
      \draw (A) -- (D) -- (C);
      
      \draw[dashed, line width=0.3pt] (B) -- (D);
      \draw (A) -- (D);
    \end{tikzpicture}%
  }%
}

\newcommand{\whitecube}{%
  \begingroup\normalfont
  \begin{tikzpicture}[baseline=0pt, scale=0.4, line width=0.4pt, line join=round]
    \draw (0,0.5) -- (0,0) -- (0.433,-0.25) -- (0.866,0) -- (0.866,0.5) -- (0.433,0.75) -- cycle;
    \draw (0,0.5) -- (0.433,0.25) -- (0.866,0.5);
    \draw (0.433,0.25) -- (0.433,-0.25);
  \end{tikzpicture}%
  \endgroup
}

\newcommand{\ico}{
\begin{tikzpicture}[scale=0.15, x=1cm,y=1cm,line cap=round,line join=round,
  visible/.style={draw=black,line width=.35pt},
  hidden/.style={draw=black!55,line width=.45pt,dash pattern=on 2pt off 2pt}]
\coordinate (v0) at (0.00000,-1.27500);
\coordinate (v1) at (0.00000,0.45616);
\coordinate (v2) at (0.00000,-0.45616);
\coordinate (v3) at (0.00000,1.27500);
\coordinate (v4) at (-0.67365,-0.66246);
\coordinate (v5) at (-0.67365,0.66246);
\coordinate (v6) at (0.67365,-0.66246);
\coordinate (v7) at (0.67365,0.66246);
\coordinate (v8) at (-1.08999,-0.53496);
\coordinate (v9) at (1.08999,-0.53496);
\coordinate (v10) at (-1.08999,0.53496);
\coordinate (v11) at (1.08999,0.53496);
\draw[visible] (v0)--(v4) (v0)--(v6) (v0)--(v8) (v0)--(v9) (v1)--(v3) (v1)--(v4) (v1)--(v6) (v1)--(v10) (v1)--(v11) (v3)--(v10) (v3)--(v11) (v4)--(v6) (v4)--(v8) (v4)--(v10) (v6)--(v9) (v6)--(v11) (v8)--(v10) (v9)--(v11);
\end{tikzpicture}
}

\newcommand{\boxhanded}{1}
\newcommand{\drawface}[5]{
  \pgfpointanchor{#2}{center}\pgfgetlastxy{\sbax}{\sbay}
  \pgfpointanchor{#3}{center}\pgfgetlastxy{\sbbx}{\sbby}
  \pgfpointanchor{#4}{center}\pgfgetlastxy{\sbcx}{\sbcy}
  \pgfmathparse{\boxhanded*((\sbbx-\sbax)*(\sbcy-\sbby)-(\sbby-\sbay)*(\sbcx-\sbbx))>0 ? 1 : 0}
  \ifnum\pgfmathresult=#1\relax
    \filldraw[fill=\sbface, draw=\sbedge, line width=0.8pt, line join=round]
      (#2) -- (#3) -- (#4) -- (#5) -- cycle;
  \fi}

\newcommand{\solidbox}[6]{%
  \begin{scope}
    \def\sbedge{#5}\def\sbface{#6}
    \pgfmathsetmacro{\sbh}{#4/2}
    \pgfmathsetmacro{\sbxa}{#1-\sbh}\pgfmathsetmacro{\sbxb}{#1+\sbh}
    \pgfmathsetmacro{\sbya}{#2-\sbh}\pgfmathsetmacro{\sbyb}{#2+\sbh}
    \pgfmathsetmacro{\sbza}{#3-\sbh}\pgfmathsetmacro{\sbzb}{#3+\sbh}
    \coordinate (c000) at (\sbxa,\sbya,\sbza); \coordinate (c100) at (\sbxb,\sbya,\sbza);
    \coordinate (c010) at (\sbxa,\sbyb,\sbza); \coordinate (c110) at (\sbxb,\sbyb,\sbza);
    \coordinate (c001) at (\sbxa,\sbya,\sbzb); \coordinate (c101) at (\sbxb,\sbya,\sbzb);
    \coordinate (c011) at (\sbxa,\sbyb,\sbzb); \coordinate (c111) at (\sbxb,\sbyb,\sbzb);
    \foreach \pass in {0,1} {
      \drawface{\pass}{c100}{c110}{c111}{c101}   
      \drawface{\pass}{c000}{c001}{c011}{c010}   
      \drawface{\pass}{c010}{c011}{c111}{c110}   
      \drawface{\pass}{c000}{c100}{c101}{c001}   
      \drawface{\pass}{c001}{c101}{c111}{c011}   
      \drawface{\pass}{c000}{c010}{c110}{c100}   
    }
  \end{scope}}

\newcommand{\Dd}[1]{max((#1)*(#1)+0.4*(#1)*(#1)*(#1)-0.4,0)}
\newcommand{\xp}[1]{((#1)+sqrt(\Dd{#1}))/2}      
\newcommand{\xm}[1]{((#1)-sqrt(\Dd{#1}))/2}      

\begin{document}

\makeatletter
\addtolength{\oddsidemargin}{0.4in}
\addtolength{\textwidth}{-0.4in}
\setlength{\columnwidth}{\textwidth}\setlength{\linewidth}{\textwidth}\hsize=\textwidth
\AddToHookNext{shipout/after}{%
  \global\advance\oddsidemargin by -0.4in
  \global\advance\textwidth by 0.4in
  \global\columnwidth=\textwidth \global\linewidth=\textwidth \global\hsize=\textwidth}
\makeatother

\maketitle

\setcounter{tocdepth}{1}   


\etocsettocstyle{\noindent\small\textsc{Contents:}\ }{\par\medskip}
\etocsetstyle{section}
  {\gdef\etocsavedprefix{}}
  {}
  {\etocsavedprefix\ \etocname\ %
   \gdef\etocsavedprefix{\ \raisebox{-2pt}{\ico}\ }}
  {}

  \tableofcontents

\setcounter{section}{-1}

\section{At the helm of geometry}

\begingroup
\renewcommand{\thefootnote}{}
\footnotetext{I am grateful to Jim Bryan, Spencer Tamagni, Felix Thimm, and Richard
  Thomas
  for very helpful comments on preliminary versions of this  text.}
\endgroup

\subsection{}

It is easy to draw a parallel between exploring geometry and
geographical exploration. Geography and geometry share
the Greek root \textgreek{γεω}, which means ``earth'' or ``land''.
In the narrative below, we will meet charts, atlases, maps,
coordinates, orientation, et cetera. And, in geometry,  there are still lots of
uncharted territories. Planetary scientists of today
look at faraway worlds to  better understand our terrestrial
home. The geometers of today study spaces that may appear 
equally remote, but yet directly related to our terrestrial science
and technology.

The goal of these notes is to offer a \emph{popular} account of
some of the work of John Pardon, 2026 Fields Medalist. Popular means
that our starting point --- Euclidean geometry --- is something the
reader may either remember from school, or may be studying
now. Building up our understanding and intuition on those foundations,
we will be working our way towards a couple of Pardon's
theorems.

On our way from Euclid to Pardon, we cross paths with many giants
of mathematical past. Mathematics is the work of many people over
many centuries, all adding to our body of knowledge. No
wonder the path traversed by geometry is spectacularly long! Of
course, we will
have to skip over many important parts without a glance.

Mathematics is fueled by both curiosity and taste for
detailed, logical understanding. I tried to provide enough
material in these notes to keep both of those engines running.
I invite the reader to stop and think, ideally with a pencil and
paper, any time there is a step or a side excursion that feels
worth deeper understanding.

\subsection{}

It is impossible not to be impressed by John Pardon's almost
superhuman abilities. As if all of his mathematical accomplishments
were not enough, he is also a master of many other extremely demanding
and challenging subjects: cello, Chinese language, $\dots$
It is great to have someone like him at the helm of geometry
today.

Having said that, one difference between the style of these notes and the
dominant style of popular mathematics reports is the following.  
Our focus is on the subject matter, and some examples of
John Pardon's amazing contributions to it. We do not substitute details of biographies of great mathematicians for actual mathematics.
This has been my intentional style in these and earlier
notes, no matter how much fun it is for humans to
learn about other humans' personal lives. It is best to leave that to
professionals, and many accounts have already appeared \cites{Quanta,Simons,Yin}.
With this, let's embark on our journey.

\section{Spaces, in plural} 

\subsection{}
The word ``geometry'' is of ancient Greek origin, but its roots go
much further. In the case of the ancient Greeks, they go to Egypt and Mesopotamia, where practical skills related
to measuring the Earth (the literal meaning of ``geometry'')
were known and practiced for millennia. Among many pressing
reasons for developing this knowledge was the need to re-measure
the land and the individual plots after annual floods.

For example, if you want to make
a right angle, it is very helpful to know that it appears in the
triangle with sides 3,4,5. Some other properties of triangles,
such as a formula for their area, were already discovered in
Egypt and Mesopotamia. 

The Greeks have put geometry at the very center of both their
physical and spiritual world, turning it into an example of logical
perfection, to be followed by all other areas of human knowledge.
The author of these notes was taught many different properties
of triangles in middle school. All of them, in
one form or another, must already exist in  Euclid's \emph{Elements}.
I believe 
that the study of triangles, both in the eyes of ancient Greeks and in
the eyes of my teachers, was meant to be more than a collection
of practical skills. It was meant to  teach us how to think
clearly and logically. Teach us how to see the world through
a theory. Speaking of which, the word ``theory'', and the related word
  ``theorem'' come from
  Greek \textgreek{θεωρεῖν} (theōreîn),
  which means ``to look at, to contemplate''.  The word ``theater'' is
  of related origin.

\subsection{}

Euclid's geometry concerns geometric figures, such as triangles, that
one can really see, construct, and manipulate in space. Here 
``space'' may be referring to the flat 2-space $\R^2$ that idealizes the
surface of the Earth or the plane of the page. It may also be
referring to the 3-space $\R^3$ of our everyday experience.
However, it is possible to
\emph{contemplate} (and manipulate) without literally \emph{looking}, and one can
explore much richer geometric settings than those of $\R^2$ and $\R^3$.

There is really nothing transcending normal human abilities or
entering the realm of science fiction about this proposal. On the
contrary, the need to contemplate the geometry of many different
kinds of spaces is a very practical one. One immediately
encounters it when one tries to organize experimental or
statistical data, which is inherently multidimensional.  Researchers try to develop their geometric intuition
about high-dimensional data by looking at different plots,
each of which is capturing some 2-dimensional
aspect of the whole multidimensional picture.

Similarly, professional mathematicians try to build up their
understanding of high-dimensional phenomena by taking
various low-dimensional slices and projections. They are also
developing powerful and abstract computational tools that let them
handle geometric questions more efficiently and reliably than
what can be achieved through visualization.

\subsection{}\label{s_Coordinates} 

A basic tool to handle geometric questions is to
use \textbf{coordinates}. Mathematicians use the symbol $\R$ to
denote the set of all real numbers\footnote{Before the 1960s, real
  numbers were generally denoted by boldface $\mathbf{R}$, which
  people wrote as $\R$ on a blackboard. Later, this convenient symbol
  was adopted in print. In \TeX\ it is typeset by
\texttt{\textbackslash mathbb\{R\}}.}. By its definition, the mathematical
object $\R^2$ is the set of ordered pairs $\bx=(x_1,x_2)$, where
each $x_i$ is a real number. To map
this abstract $\R^2$ to the plane of the page, we can choose a point of
origin on the
page and two nonzero noncollinear vectors $\bv_1$, $\bv_2$
drawn from that origin. We then send $\bx$ to $x_1 \bv_1 + x_2
\bv_2$, see \eqref{eq:58}. This gives every point of the page its unique address,
its unique coordinates $(x_1,x_2)$.
\begin{equation}
  \label{eq:58}
 \raisebox{-2cm}{\begin{tikzpicture}[scale=0.7]
  \draw[-{Latex[length=2mm,width=1mm]}] (0,0) --(4,0);
  \draw[-{Latex[length=2mm,width=1mm]}] (0,0) --(0,3);
  \draw[dotted] (0,2)--(3,2)--(3,0);
  \draw[dotted] (1,0)--(1,2) (2,0)--(2,2) (0,1)--(3,1);
  \node at (3,2) {$\bullet$};
  \node[below right] at (3,2) {$(x_1,x_2)$};
  \draw[->] (3.2,2.2) to[bend left=20] (9+1.7,4.5-0.5); 
  \begin{scope}[shift={(2,-0.6)}] 
    \draw[-{Latex[length=2mm,width=2mm]},very thick] (7,0) --(8,0.5);
    \draw[-{Latex[length=2mm,width=2mm]},very thick] (7,0)
    --(6.5,1.5); \draw[dotted] (6.5,1.5)--(6,3) (8,0.5)--(7,3.5 )
    (9,1)--(8,4) (10,1.5)--(9,4.5); \draw[dotted] (8,0.5)-- (10,1.5)
    (6.5,1.5)--(9.5,3) (6,3)--(9,4.5); \node at (9,4.5)
    {$\bullet$}; \node[below right] at (9,4.5)
    {$x_1 \bv_1 + x_2
      \bv_2$}; \node[below right] at (8,0.5)
    {$\bv_1$}; \node[below left] at (6.5,1.5) {$\bv_2$};
  \end{scope}
  \end{tikzpicture}}
\end{equation}
This is really convenient, for instance for typesetting 
\eqref{eq:58} itself. It is very important to realize, however, that this
convenience is \emph{ours}. In other words, the coordinates are something that we are free to introduce and change to suit
our goals, but which is no more intrinsic  to the
plane than our street numbers are intrinsic to the surface of the
Earth. 

The analogy with street numbers illustrates three further
points about the coordinates. First, coordinates can be \emph{local}: they
may only describe some part of the space by some subset of $\R^2$.
Second, we can \emph{change} coordinates, that is,
translate between different coordinate systems describing the same region in space. For example,
one may make a different choice of the vectors $\bv_1$ and $\bv_2$
in \eqref{eq:58} or
use GPS coordinates instead of street numbers. Third, the
translation between different coordinates
need not be given by linear functions, as is the case
for the GPS/street numbers conversion.

\subsection{}

Everything we said about $\R^2$ may be repeated for $\R^3$ and
then for $\R^n$, the set of $n$-tuples of real numbers. This is
our first example of an $n$-dimensional space. An $n$-tuple of
real numbers may, for example, represent a record in some data set,
such as a survey of distant galaxies or a soil microbial census.
For each galaxy or bacterium, some $n$-tuple of numbers is measured,
making the whole data set into a collection of points of $\R^n$.
Finding out geometric properties of this collection is often very closely
tied to understanding and interpreting the data.

People at times
equate mathematics with computation and, of course, seeing the world
through the lens of mathematics is typically associated with serious
computations. Still,
mathematics, and especially geometry, also has a qualitative
side. While geometers may rely on coordinates for computations, their
aim is to uncover truths that do not depend on a particular
choice of coordinates. Only those they consider really geometric.
Those also often represent the most fundamental theoretical 
insights into data and observations.

\subsection{}

As our first example of a space that isn't just the coordinate space,
let us consider
  \begin{equation}
\cM_\triangle  = \Big\{ \textup{triangles $\triangle \subset
  \R^2$}\Big\}\label{eq:2} \,. 
\end{equation}
In other words, $\cM_\triangle$ is the space of all triangles. To say
it thrice, a triangle $\triangle$ in the plane is a point in the space
$\cM_\triangle$. Real life applications may require spaces that
describe possible states of some very complex physical or biological
system. Mathematicians, however, always like to crystallize their
ideas by focusing on simplest interesting examples first. So, instead of
galaxies, we start with just triangles.
\begin{equation}
  \label{eq:59}
  \raisebox{-1cm}{\begin{tikzpicture}[scale=0.35]
    \draw (0,0)--(5,1)--(1.5,4)--cycle;
    \node[below left] at (0.3,0.3) {$\boldsymbol{a}$};
    \node[right] at (4.8,1) {$\boldsymbol{b}$};
    \node[above] at (1.5,4) {$\boldsymbol{c}$};
    \node[scale=5,  transform shape] at (-2,2.4) {$\checkmark$};
    \begin{scope}[xshift=12cm]
    \draw (0,0)--(5,4);
    \node[below left] at (0.3,0.3) {$\boldsymbol{a}$};
    \node[right] at (5,4) {$\boldsymbol{b}$};
    \fill[black] (2.5,2) circle[radius=5pt];
    \node[below right] at (2.5,2) {$\boldsymbol{c}$};
    \node[scale=5,  transform shape] at (-2,2.4) {\ding{55}}; 
    \end{scope}
  \end{tikzpicture}}
\end{equation}
Let $\triangle\boldsymbol{a}\boldsymbol{b}\boldsymbol{c}$ be a
triangle with vertices  $\boldsymbol{a}$, $\boldsymbol{b}$, and
$\boldsymbol{c}$. The vertices, of course, uniquely specify the
triangle and each vertex $\boldsymbol{a} = (a_1,a_2) \in \R^2$ is
described by two numbers. It thus must be clear that the
dimension of $\cM_\triangle$ equals 6. Do the coordinates
of vertices provide global coordinates on $\cM_\triangle$? The
answer is no and, in fact, it is no for two reasons.

First, the vertices of a triangle must not lie on a single line. To construct
$\cM_\triangle$, we may start with $\R^6=\{(\boldsymbol{a},\boldsymbol{b},
\boldsymbol{c})\}$ and first remove collinear triples. Readers
familiar with \href{https://en.wikipedia.org/wiki/Determinant}{determinants} will recognize
\[
  \det
  \begin{bmatrix}
    a_1 & b_1 & c_1 \\
    a_2 & b_2 & c_2 \\
    1 & 1 & 1 
  \end{bmatrix} \ne 0
\]
as the algebraic reformulation of this condition. 

Second, we have $\triangle\boldsymbol{b}\boldsymbol{a}\boldsymbol{c} =
\triangle\boldsymbol{a}\boldsymbol{b}\boldsymbol{c}$ and, in fact,
all $3!=6$ possible permutations of the vertices give the same triangle
in the plane. Mathematicians write this fact as follows
\begin{equation}
  \label{eq:4}
 \cM_\triangle  = \Big\{ (\boldsymbol{a},\boldsymbol{b},
\boldsymbol{c}) \in \R^6, \textup{noncollinear} \Big\} \Big/
\Big\{\textup{permutations of
  $\boldsymbol{a}$,$\boldsymbol{b}$,$\boldsymbol{c}$}\Big\}
\,,  
\end{equation}
where the quotient sign means that we identify points that differ by
a permutation of vertices. It makes good sense to use the quotient
sign here, for instance because every point in the quotient space
\eqref{eq:4} corresponds to 6 different points of $\R^6$. 

\subsection{}

For a professional mathematician, an equality like \eqref{eq:4}
requires further explanation. What does it mean that the two sides
are equal? More precisely, the two sides are equal \emph{as what}?
Computer scientists can certainly relate to such questions. Two
regions in computer memory may be totally identical in their content, but
totally different in their role and meaning.

Certainly, there is a 1-to-1 correspondence, also known as a
\emph{bijection}, between the two
\emph{sets} in \eqref{eq:4}. A bijection of sets, however, is
a rather weak notion. For instance, it is possible to construct a
bijection between  $\R^2$ and $\R$. In other words, if we want to
simply give
each point on the plane a unique address then just one real number is
enough. This may sound counter-intuitive until one realizes that a real
number, with its infinite decimal expansions, contains already a
huge amount of information\footnote{A typical bijection starts by taking a
  real number like $x=3.141592653\dots$ and separating it into odd and even
  digits, which outputs $(x_1,x_2)=(3.4525\dots,0.11963\dots)$ in our example. Actually, why is just doing this not enough to construct a bijection between $\R$ and $\R^2$?}.
This illustrates that even such basic
geometric notions as dimension are not preserved under a mere
bijection of sets.

\subsection{} 

A basic property of the bijection in \eqref{eq:4} is
\emph{continuity}. Continuity is a core mathematical notion, which
may be introduced as follows. Imagine using a computer mouse,
touchpad, or other computer pointing device. If the pointing device
is functioning properly, then small movements of our finger(s) will
correspond to small movements of the cursor, and very small movements will result in smaller movements still.

This is called continuity, see Appendix \ref{A1} for a more formal
discussion.
The key mathematical
concept related to continuity is that of an \emph{open set}.  A subset $U$ of
$\R^n$ is open if each point of $U$ has room to move
arbitrarily, as long as this movement is small. In
other words, together with each point $x\in U$, the set $U$ contains a
whole ball centered at $x$ with some sufficiently small radius. For
example, the numerator in \eqref{eq:4} is an open subset of $\R^6$,
because 3 noncollinear points will remain noncollinear after
a sufficiently small change.

While
the definition of an open set refers to a ball of small radius, and a ball of a given 
radius is defined using some notion of a distance between two points,
the property of being open is not sensitive to how exactly we measure
distances. For instance, we can replace ``round'' balls by cubes in $\R^3$
without affecting the outcome.

It must be intuitively clear, and is not
difficult to formalize, what it means for a triangle to change
slightly. It then must be also clear that a small change of a triangle
is equivalent to a small change of its vertices, up to permutation.
In other words, the two sides of \eqref{eq:4} have the \emph{same
  open sets}. Bijections with this property are called
\emph{homeomorphisms}, and this is a much more restrictive notion.
In particular homeomorphic sets have the same dimension, and $\R^n$
is not\footnote{You can try proving
this yourself but beware that the usual proofs given in upper-level
college courses require the introduction of
some deep concepts and ideas. The statement itself goes back to
Brouwer's invariance of domain theorem \cite{Brouwer12}. In these
notes, there will be many statements of widely varying complexity
left for the reader to reflect on. This one is among the difficult
ones.}  homeomorphic to $\R^m$ for $n\ne m$.

\subsection{}

With the notion of an open set already introduced, we can make the
notion of a local chart on some $n$-dimensional
space $X$ more precise. Namely, a
local chart is a homeomorphism $\phi$ of an open set $U \subset X$ with an open subset $\phi(U) \subset \R^n$.
\begin{equation}
  \label{eq:60}
  \raisebox{-2cm}{\includegraphics[scale=0.6]{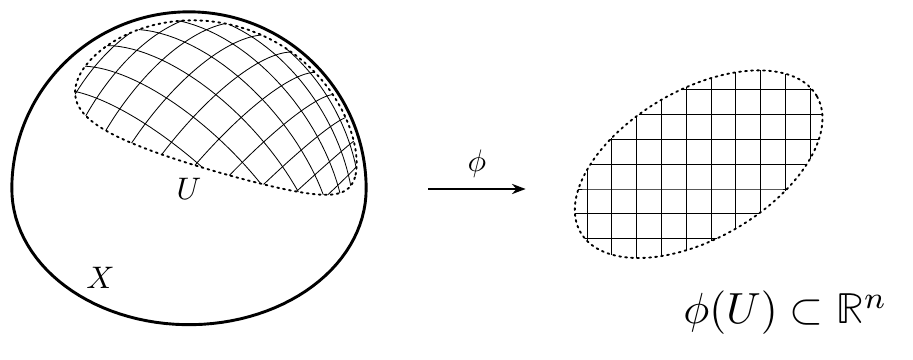}}
\end{equation}
If the domains of two charts
$\phi_i: U_i \to \R^n$ intersect
\begin{equation}
  \label{eq:60b}
  \raisebox{-2cm}{\includegraphics[scale=0.6]{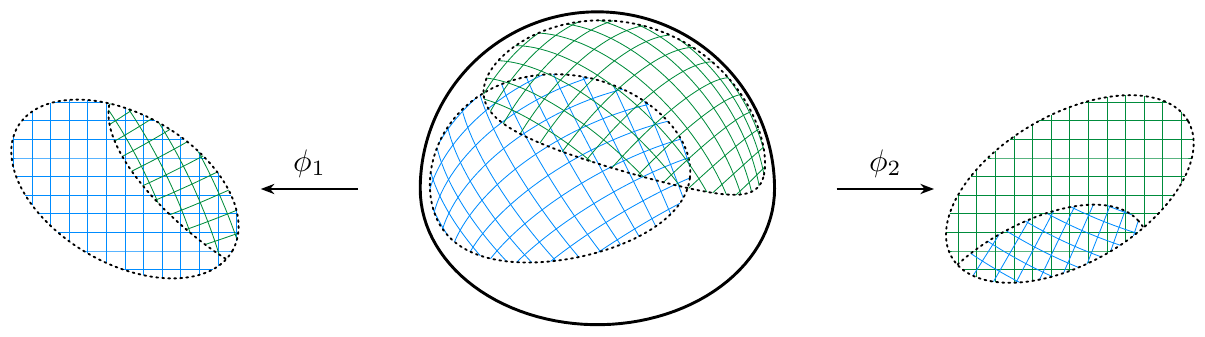}}
\end{equation}
then we have the composed change of
the coordinates map
\begin{equation}
  \label{eq:5}
  \R^n \supset
  \phi_1(U_1 \cap U_2) \xrightarrow{\quad\phi_1^{-1}\quad} U_1 \cap U_2
  \xrightarrow{\quad \phi_2\quad } \phi_2(U_1 \cap U_2) \subset \R^n \,. 
\end{equation}
In \eqref{eq:60b}, this is the map from the doubly shaded region on
the left to the doubly shaded region on the right. 
By construction, this is a continuous map from one subset of $\R^n$ to
another. Another name for these change-of-coordinate maps
is \emph{transition functions}. 

A collection of charts covering all of $X$ is called an
\emph{atlas}. This name obviously evokes the idea of
a world atlas, whose maps cover our entire planet. 
The quality of an atlas is judged by the quality of transition functions between its charts. If these can be chosen to be
smooth, that is, infinitely-differentiable functions then the atlas is called smooth,
and the space $X$ is called a smooth manifold\footnote{provided $X$ satisfies two further properties, meant to rule out certain
  unwanted behaviors, see Appendix \ref{A2}}. 

For the space of triangles in \eqref{eq:4}, the charts are given by
the location of vertices, and the change of coordinate maps are simply
permutations of coordinates. In particular, they are smooth and 
\eqref{eq:4} is an isomorphism of smooth manifolds, also known
as a \emph{diffeomorphism}.

\subsection{}\label{s_morph} 

This may be a good point to take a minute to discuss various
``$\dots$morphisms'' that pop up constantly when mathematicians
speak. We already met the homeomorphisms, which are one-to-one
correspondences between
two spaces that preserve the open sets. A homeomorphism is tautologically
continuous, but does not have to be differentiable even
once. The word ``homeomorphism''  comes from the 
  concatenation of the Greek words \textgreek{ὅμοιος}
(\emph{hómoios}, “similar”) and \textgreek{μορφή}
(\emph{morphḗ}, “form”), so two homeomorphic spaces are meant to have
the same shape, to the extent that shape is captured by the open sets.
An often repeated joke on this topic is that a bagel and a
coffee mug are homeomorphic, which is true as long as the coffee mug has
its handle intact, as the reader may check.
To tell the truth, using functions that are merely continuous one can distort
a bagel's shape in a much more dramatic way. 

Curiously, Poincar\'e, who introduced the term ``homeomorphism''
in his 1895 \emph{Analysis Situs} \cite{Poincare95} originally defined it so that both the map and its inverse have 
continuous derivatives\footnote{Poincar\'e writes: \emph{Je suppose que dans le
    domaine \(D\) les fonctions \(\psi_k\) sont finies, continues et
    uniformes, qu’elles ont des dérivées continues et que leur
    déterminant fonctionnel n’est jamais nul $\dots$  Si toutes ces
    conditions sont remplies, nous dirons que les deux variétés \(V\)
    et \(V'\) sont équivalentes au point de vue de l’Analysis situs,
    ou, pour abréger le langage, qu’elles sont homéomorphes,
    c’est-à-dire de forme pareille.}}. It was only later that the
differentiability condition was dropped and the term acquired its
modern meaning explained above.

A homeomorphism that is in addition smooth, that is, infinitely
differentiable together with its inverse, was then abbreviated to
a \emph{diffeomorphism}, which is a concatenation of a Latin word and a
Greek word. The first occurrence of this word in print seems to be the 1956 paper
by John Milnor on manifolds homeomorphic to the 7-sphere \cite{Milnor56}.

There are many other ``$\dots$morphisms'' in mathematics, for instance the
ubiquitous \emph{isomorphism}. This is what mathematicians call a bijection between
two sets that preserves whatever extra structures the set may
carry. This is derived from the Greek \textgreek{ἴσος}
(\emph{ísos},\ “equal”), and has entered mathematics through crystallography \cite{Mitscherlich19} and group theory. Groups, which we will meet below,
are very important objects in mathematics, and they come with
operations of multiplication and taking the inverse. An isomorphism of
two groups must preserve those operations.

Importantly, there can be an isomorphism of some $X$ with itself that
is not trivial, that is, not the identity map. Trivial or not, those
are called the \emph{automorphisms}, from
the Greek \textgreek{αὐτός} (\emph{autós}, “self”). These are also often
called \emph{symmetries} of $X$ and whatever extra structures $X$ may
carry. Some structures have lots of automorphisms, some have very
few. For instance, a smooth manifold $X$ has tons of diffeomorphisms
with itself.

So numerous are various ``$\dots$morphisms'' that mathematicians came
to call \emph{any} map $f:X \to Y$ preserving some structures a
\emph{morphism}. Importantly, a morphism need not be invertible, in
particular, need not be a bijection of sets. Since \textgreek{μορφή} means
``form'', this may sound like a funny choice of words. However,
natural languages develop in the same way as exemplified by how the word 
\textgreek{αὐτός}  now means a ``car'' in many countries. Some
particular cases of morphisms retain their historical names, for
instance a morphism of groups is usually called
\emph{homomorphism}, from \textgreek{ὁμός} (homós, “same, common”).

\subsection{}

Curiously the root \textgreek{μορφή} enters another mathematical word
of interest to us, namely \emph{holomorphic}. There is no fundamental
reason why the coordinates in Section \ref{s_Coordinates} must be real
numbers. All we really need from them is to input them into functions,
such as the transition functions. For example, the coordinates can be
complex numbers, that is, numbers of the form
\[
  z = x + i y
\]
where, by definition, $i^2=-1$. One can not only add, multiply, divide such
numbers, but also input them into many other functions. For example,
amazingly, 
\begin{equation}
  e^{\pi i } = -1\label{eq:99}
\end{equation}
as Euler discovered almost 300 years ago\footnote{
  Euler published his discovery in \cite{Euler1748}. See
  \cite{Sinkevich20} for more on the history of this formula,
  including its version known earlier to 
   \href{https://en.wikipedia.org/wiki/Roger_Cotes}{Roger Cotes}}, see Appendix \ref{A3}. 

One of the first things
students learn in complex analysis is that asking a function to be
differentiable as a function of a complex number is a much more 
restrictive condition than asking a function of a real variable to be
differentiable. \emph{Holomorphic} is one of the adjectives that
mathematicians use to denote complex differentiability.

The word
\textgreek{ὅλος} (hólos) means “whole, entire” and its concatenation
with \textgreek{μορφή}  here differs from how the terms above
were formed. Since one can divide complex numbers, one can form ratios
\[
  f(z) = \frac{p(z)}{q(z)}
\]
of two complex-differentiable functions. This would be called a
\emph{meromorphic} function, that is, a function that has a shape of
a fraction. A function that has only the numerator, and hence no
issues with its denominators vanishing, is like a whole number.
Holomorphic, in other words.

Complex manifold will appear on many pages of these notes. Their
charts are open subsets of $\C^n$ and their transition functions
are holomorphic functions.


\subsection{} 

While the space \eqref{eq:2} of all triangles gave us the opportunity
to introduce some basic notions of geometry and topology,
the author of these notes doubts that Euclid would consider this space
particularly interesting. Both classical geometers and geometry
teachers of today like to consider triangles up to some
equivalence relation. For example, they may consider two triangles
in $\R^2$ as the same if they are related by a \emph{motion} of the
plane, that is, by a combination of a rotation and a translation. Or,
they may consider two triangles as the same if they are related by
a \emph{congruence}, which means a motion and possibly a reflection.
Finally, two triangles will be called \emph{similar} if they are
related by combination of a congruence and a dilation of the plane.
Here dilation means that we scale the whole plane by a constant
factor.

To obtain the space of triangles up to motion,
congruence, or similarity, one should take the space \eqref{eq:4} and
perform a further identification of some of its points. The resulting
space will not be a manifold anymore but an \emph{orbifold}. What
it is, and how this identification procedure works, will be the
subject of our discussion below. Before proceeding to the next section,
a reader would be well advised to reflect on: (1) what is the
dimension of the space of triangles up to motion, congruence, and
similarity, (2) what are some natural coordinates on these spaces? 

\section{Quotients}

\subsection{} \label{seq1} 
From any set $X$, one can construct a new quotient
set $X/\sim$, with a quotient map
$$
\pi: X \to X/\sim\,,
$$
in which various points of $X$ are identified. 
We can simply declare some pairs of points $x,y\in X$ to be
equivalent, denoted by $x\sim y$, which, by construction, will mean
that $\pi(x) = \pi(y)$. The quotient in \eqref{eq:4} is an example of this
construction. In general, our choice of which points to identify is
limited by only two very  basic consistency requirements. First, if $x\sim y$ then, of
course, we should also have $y\sim x$. Second, $x\sim y$ and $y\sim z$
should imply $x\sim z$. Nothing else is required, as the reader
may easily check\footnote{These two properties of the equivalence
  relation $\sim$ are referred to as \emph{symmetry} and
  \emph{transitivity}. A devoted formalist may also add the
  tautology $x\sim x$, called \emph{reflexivity}, to this list.}. 

For example, in the case of the triangles, we may declare two triangles $\triangle_1 \sim
\triangle_2$ to be equivalent, if they are related by a motion,
a congruence, or a similarity, and the two properties above are easily
verified.

\subsection{} \label{seq2} 

One says that a set $X$ has a \emph{topology}, or is a
\emph{topological space}, if some subsets of $X$ were declared open.
See Appendix \ref{A1} for more on this. If $X$ has a topology then $X/\sim$
inherits it. This is defined so that a small
variation of $x$ results in a small variation of $\pi(x)$. In other
words, it is defined so that the quotient map $\pi$ is
continuous.

Which
subsets of $U \subset X/\sim$ are open by this definition? A moment
of reflection will convince the reader that $U$ is open if and only if
its
\emph{preimage}
$$
\pi^{-1}(U) = \{x\in X, \pi(x) \in U\} \subset X
$$
is open in $X$.

For example, if $X$ is covered by local charts $U_i$, we can write
\[
  X =\left. \bigsqcup U_i \right/ \sim
\]
where the symbol $\bigsqcup$ means the disjoint, or
non-overlapping, union and the equivalence relation $\sim$ is given by
the transition functions between the charts. This glues the
topological space $X$
from the charts $U_i$ in a manner similar to how in the old times
globe-making relied on gluing printed paper maps together.

\subsection{}

A random topological space can be quite bizarre and look
nothing like the examples we encountered so far, 
or will ever encounter on these pages. 

Most mathematicians do enjoy the challenge of complexity and are happy
when they can say something interesting about  mathematical
objects that may appear really intricate,
or indeed bizarre, to the outsiders.
This appetite for complexity and generality, however, needs to be
balanced against our actual ability to say something of interest as
well as our ability to put this knowledge to practical use. 

Smooth manifolds
are perhaps the nicest topological spaces --- they naturally occur in
very diverse applications and enjoy a long list of useful properties.
They have been intensively studied in mathematics for many years and
from many different angles. As a result,
they have become a part of the
standard research toolkit in many fields of knowledge.

In a moment, however, we will see that, for instance, the
space of triangles up to
congruence \emph{is not} a smooth manifold. What kind of
space is it? Let us discover together.

\subsection{}
It is easier to start with triangles up to similarity. The answer was
known in antiquity, although it must be noted that Euclid's
definition of similarity is different from ours. Definition 1 in Book
VI of the \emph{Elements} defines two polygons to be similar if their
corresponding angles are equal and their corresponding sides are
proportional. The reader should check
that is equivalent to our definition. Euclid then proves (Book VI,
Proposition 4) that for
triangles the equality of angles alone is sufficient. It may be
a good idea for the reader to think about a proof. 

Thus, triangles up to similarity are parametrized by triples of
nonzero angles $\alpha$, $\beta$, $\gamma$, that sum up to $\pi$ or
$180^\circ$ which, importantly, should be taken up to a \emph{permutation}.
Formally,
\begin{equation}
  \label{eq:10}
   \cM_\triangle \Big/ \textup{similarity} =
 \{ \alpha >0, \beta>0, \gamma>0, \alpha + \beta + \gamma = \pi
  \} \Big/  \textup{permutations} \,. 
\end{equation}
The numerator in the RHS of \eqref{eq:10} is naturally identified with
the interior of an equilateral triangle with vertices in $(\pi,0,0)$,
$(0,\pi,0)$, and $(0,0,\pi)$, see \eqref{eq:61}.
\begin{equation}
  \label{eq:61}
  \raisebox{-2cm}{
    \begin{tikzpicture}[scale=0.9]
      \begin{scope}[x={(1,0)}, z={(0,1)}, y={(-0.35,-0.35)}]
        \draw[dotted,fill=green!10] (2,0,0) -- (0,2,0) -- (0,0,2) --
        cycle; \node[above right] at (2,0,0)
        {$\pi$}; \node[left] at (0,2,0)
        {$\pi$}; \node[left] at (0,0,2)
        {$\pi$}; \draw[->] (0,0,0) -- (3,0,0)
        node[right]{$\alpha$}; \draw[->] (0,0,0) -- (0,4,0)
        node[above]{$\beta$}; \draw[->] (0,0,0) -- (0,0,3)
        node[right]{$\gamma$}; \node[scale=0.7, transform shape] (A)
        at (2/3,2/3,2/3) {$\bullet$};
      \end{scope}
      \begin{scope}[xshift=3cm, yshift=2cm, x={(1,0)}, y={(0,1)}]
        \draw[->] (-0.5,0) to[bend right=30] (A); \draw[thick]
        (90:0.5) -- (210:0.5) -- (330:0.5) -- cycle;
      \end{scope}
    \end{tikzpicture}
  }
\end{equation}
Indeed, triples of
positive numbers $(\alpha,\beta,\gamma)$ correspond to the
interior of the positive octant in \eqref{eq:10}, while the equation
$\alpha + \beta + \gamma = \pi$ is a plane cutting that octant in
a triangle. The permutations of
the three coordinates in \eqref{eq:61} act by either a rotation of
this triangle by a multiple of $2\pi/3$ or a reflection in one of its
axes of symmetry.

At first, this looks very similar to what we had in \eqref{eq:4}, but
a closer inspection reveals an important difference. In the numerator
in \eqref{eq:4} we explicitly remove all triples $(\boldsymbol{a},\boldsymbol{b},
\boldsymbol{c})$ that have equal entries. As a result, all 6
permutations of such a triple are distinct. This is not the case now,
as equal angles are certainly allowed. For example, all 3 angles can be
equal, signaling an equilateral triangle. The corresponding
triple $(\frac{\pi}{3}, \frac{\pi}{3}, \frac{\pi}{3})$ is fixed by all
permutations. This is the point in the middle of \eqref{eq:61}.
We can also have an isosceles triangle, which means two of its angles are equal. In this case, only 3 permutations of the angles
are distinct.
\definecolor{clr2}{RGB}{0,140,255}
\begin{equation}
  \label{eq:61b}
  \raisebox{-2cm}{
    \begin{tikzpicture}[scale=0.9]
      \begin{scope}[x={(1,0)}, z={(0,1)}, y={(-0.35,-0.35)}]
        \draw[dotted,fill=green!10] (2,0,0) -- (0,2,0) -- (0,0,2) --
        cycle;
        \draw[->] (0,0,0) -- (3,0,0)
        node[right]{$\alpha$}; \draw[->] (0,0,0) -- (0,4,0)
        node[above]{$\beta$}; \draw[->] (0,0,0) -- (0,0,3)
        node[right]{$\gamma$}; 
        \fill[clr2!15] (1,1,0)--(2/3,2/3,2/3)--(2,0,0)--cycle;
        \draw[clr2] (1,1,0)--(2/3,2/3,2/3)--(2,0,0);
        \node[scale=0.7, transform shape] (A)
        at (2/3,2/3,2/3) {$\bullet$};
        \node[scale=0.7, transform shape] (B)
        at (4/3,1/3,1/3) {$\bullet$};
        \node[scale=0.7, transform shape] (C)
        at (8/9,8/9,2/9) {$\bullet$};
      \end{scope}
      \begin{scope}[xshift=2cm, yshift=2.1cm, x={(1,0)}, y={(0,1)}]
        \draw[->] (-0.5,0) to[bend right=30] (A); \draw[thick]
        (90:0.5) -- (210:0.5) -- (330:0.5) -- cycle;
        \draw[thin,dashed] (90+180:0.4)--(90:0.7);
        \draw[thin,dashed] (210+180:0.4)--(210:0.7);
        \draw[thin,dashed] (330+180:0.4)--(330:0.7);
      \end{scope}
      \begin{scope}[xshift=4cm, yshift=1cm, x={(1,0)}, y={(0,1)},scale=0.5]
        \coordinate (AA) at (0,1);                   
        \coordinate (BB) at ({-sqrt(3)},0);          
        \coordinate (CC) at ({sqrt(3)},0);           
        \draw[thick] (AA) -- (BB) -- (CC) -- cycle;
        \draw[thin,dashed] (0,-0.5)--(0,1.5);
        \draw[->] (-1.3 ,0.5) to[bend right=30] (B); 
      \end{scope}
      \begin{scope}[xshift=-2cm, yshift=0.5cm, x={(1,0)}, y={(0,1)},scale=0.5]
        \def\h{3}                                   
  \coordinate (AAA) at (0,\h);                  
  \coordinate (BBB) at ({-\h*tan(10)},0);       
  \coordinate (CCC) at ({ \h*tan(10)},0);       
  \draw[thick] (AAA) -- (BBB) -- (CCC) -- cycle;
  \draw[thin,dashed] (0,-0.5)--(0,\h+.5);
   \draw[->] (1 ,-0.2) to[bend right=30] (C); 
      \end{scope}
    \end{tikzpicture}
  }
\end{equation}
Actually, from our current perspective, there are two different
kinds of  isosceles triangles, even though there seem to be
no standard names in Euclidean geometry to distinguish them.
The two equal sides
may be longer than the third side (called the base), or shorter than
the base. Perhaps it may be appropriate to call them tall and wide,
respectively. The three points in \eqref{eq:61b} correspond to the similarity classes of the tall triangle, the equilateral triangle, and the wide triangle. 

While the permutations of a triple $(\alpha, \beta, \gamma)$ may
form a set with 6, 3, or 1 element, exactly one of them satisfies
\begin{equation}
\alpha \ge \beta \ge \gamma\label{eq:14}
\end{equation}
which is the shaded region in \eqref{eq:61b}. This region, reproduced
in \eqref{eq:61c}, 
may thus be, provisionally, identified with the quotient in 
\eqref{eq:10}. Note that a triangle being at the vertex or the
edge of the quotient has to do with the triangle having some
symmetries, as the illustration in \eqref{eq:61b} is already suggesting. 
\definecolor{clr2}{RGB}{0,140,255}
\begin{equation}
  \label{eq:61c}
  \raisebox{-2cm}{
    \begin{tikzpicture}[scale=0.9]
      \begin{scope}[y={({-cos(30)*1cm},{-sin(30)*1cm})},
              x={({ cos(30)*1cm},{-sin(30)*1cm})},
              z={(0cm,1cm)}]
        \draw[->] (0,0,0) -- (2.5,0,0)
        node[right]{$\alpha$}; \draw[->] (0,0,0) -- (0,2.5,0)
        node[above]{$\beta$}; \draw[->] (0,0,0) -- (0,0,2.5)
        node[right]{$\gamma$};   
        \fill[clr2!15] (1,1,0)--(2/3,2/3,2/3)--(2,0,0)--cycle;
         \draw[dotted,] (1,1,0) -- (2,0,0);
        \draw[clr2] (1,1,0)--(2/3,2/3,2/3)--(2,0,0);
        \node[scale=0.7, transform shape] (A)
        at (2/3,2/3,2/3) {$\bullet$};
        \node[scale=0.7, transform shape] (B)
        at (4/3,1/3,1/3) {$\bullet$};
        \node[scale=0.7, transform shape] (C)
        at (8/9,8/9,2/9) {$\bullet$};
      \end{scope}
      \begin{scope}[xshift=2cm, yshift=1.5cm, x={(1,0)}, y={(0,1)}]
        \draw[->] (-0.5,0) to[bend right=30] (A); \draw[thick]
        (90:0.5) -- (210:0.5) -- (330:0.5) -- cycle;
        \draw[thin,dashed] (90+180:0.4)--(90:0.7);
        \draw[thin,dashed] (210+180:0.4)--(210:0.7);
        \draw[thin,dashed] (330+180:0.4)--(330:0.7);
      \end{scope}
      \begin{scope}[xshift=4cm, yshift=0.5cm, x={(1,0)}, y={(0,1)},scale=0.5]
        \coordinate (AA) at (0,1);                   
        \coordinate (BB) at ({-sqrt(3)},0);          
        \coordinate (CC) at ({sqrt(3)},0);           
        \draw[thick] (AA) -- (BB) -- (CC) -- cycle;
        \draw[thin,dashed] (0,-0.5)--(0,1.5);
        \draw[->] (-1.3 ,0.5) to[bend right=30] (B); 
      \end{scope}
      \begin{scope}[xshift=-2cm, yshift=0.5cm, x={(1,0)}, y={(0,1)},scale=0.5]
        \def\h{3}                                   
  \coordinate (AAA) at (0,\h);                  
  \coordinate (BBB) at ({-\h*tan(10)},0);       
  \coordinate (CCC) at ({ \h*tan(10)},0);       
  \draw[thick] (AAA) -- (BBB) -- (CCC) -- cycle;
  \draw[thin,dashed] (0,-0.5)--(0,\h+.5);
   \draw[->] (1 ,-0.2) to[bend right=30] (C); 
      \end{scope}
    \end{tikzpicture}
  }
\end{equation}
Also note that the dotted base in \eqref{eq:61c} is not included,
as it corresponds to $\gamma =0$. I invite the reader to visualize how
triangles are degenerating as we approach different missing points of
the base.

Geometers love spaces and love studying geometric figures that
parametrizes some other geometric figures. In \eqref{eq:61c} we have
a triangle of triangles; much more complex geometries of
geometries will appear as we progress. 

\subsection{}

To get the classification of triangles up to congruence from the
classification up to similarity, we need to undo the quotient by
the scaling action. Rescaling any triangle gives an extra degree of
freedom parametrized by $\R_{>0}$, that is, by positive real numbers,
and we just put this degree of freedom back.

This can be easily visualized as replacing the slice $\alpha + \beta +
\gamma = \pi$ by the whole positive octant. For example, instead
of plotting the three angles one can plot angles times the perimeter
of the triangle, or the 3 sides of the triangle. Therefore
\begin{align}
\notag 
  \cM_\triangle \Big/ \textup{congruence}  &=
                                           \textup{positive octant
                                           $\R_{>0}^3$} \, \Big/ \, 
                                           \textup{permutations}\\
  &=\textup{the region in \eqref{eq:61c}}
  \times \R_{>0} \,.    \label{eq:11}
\end{align}

\subsection{}
Finally we come to triangles up to motion. Motion does not allow
reflections and thus preserves the \emph{cyclic} ordering of the
vertices of the triangle. In other words, not all permutations of the
vertices are allowed, only the cyclic ones, as in
\eqref{eq:13} below. We
conclude
\begin{equation}
  \label{eq:12}
  \cM_\triangle \Big/ \textup{motion}  =
                                           \textup{positive octant
                                           $\R_{>0}^3$} \, \Big/ \, 
                                           \textup{cyclic
                                             permutations}\,. 
\end{equation}
To better understand the nature of this quotient, let us examine
the analog of Figure \eqref{eq:61c}.
The three cyclic permutations
\begin{equation}
(\alpha, \beta, \gamma), (\beta, \gamma, \alpha), (\gamma, \alpha,
\beta)\label{eq:13}
\end{equation}
are either all distinct or all equal, the latter possibility
corresponding to equilateral triangles.
Since we allowed cyclic permutations only, we may not be able to
achieve the ordering as in \eqref{eq:14}. All we can achieve, in
general, is to put the smallest number last, that is,
\begin{equation}
  \label{eq:15}
  \alpha, \beta  \ge \gamma 
\end{equation}
which corresponds to the shaded region in Figure \eqref{eq:61d}
below 
\definecolor{clr2}{RGB}{0,140,255}
\begin{equation}
  \label{eq:61d}
  \raisebox{-2cm}{
    \begin{tikzpicture}[scale=0.9]
      \begin{scope}[y={({-cos(30)*1cm},{-sin(30)*1cm})},
              x={({ cos(30)*1cm},{-sin(30)*1cm})},
              z={(0cm,1cm)}]
        \draw[->] (0,0,0) -- (2.5,0,0)
        node[right]{$\alpha$}; \draw[->] (0,0,0) -- (0,2.5,0)
        node[above]{$\beta$}; \draw[->] (0,0,0) -- (0,0,2.5)
        node[right]{$\gamma$};   
        \fill[clr2!15] (0,2,0)--(2/3,2/3,2/3)--(2,0,0)--cycle;
         \draw[dotted,] (0,2,0) -- (2,0,0);
        \node[scale=0.7, transform shape] (A)
        at (2/3,2/3,2/3) {$\bullet$};
        \node[scale=0.7, transform shape] (B)
        at (4/3,1/3,1/3) {$\bullet$};
        \node[scale=0.7, transform shape] (C)
        at (1/3,4/3,1/3) {$\bullet$};
      \end{scope}
      \begin{scope}[xshift=2cm, yshift=1.5cm, x={(1,0)}, y={(0,1)}]
        \draw[->] (-0.5,0) to[bend right=30] (A); \draw[thick]
        (90:0.5) -- (210:0.5) -- (330:0.5) -- cycle;
        \draw[thin,dashed] (90+180:0.4)--(90:0.7);
        \draw[thin,dashed] (210+180:0.4)--(210:0.7);
        \draw[thin,dashed] (330+180:0.4)--(330:0.7);
      \end{scope}
      \begin{scope}[xshift=4cm, yshift=0.5cm, x={(1,0)}, y={(0,1)},scale=0.5]
        \coordinate (AA) at (0,1);                   
        \coordinate (BB) at ({-sqrt(3)},0);          
        \coordinate (CC) at ({sqrt(3)},0);           
        \draw[thick] (AA) -- (BB) -- (CC) -- cycle;
        \draw[thin,dashed] (0,-0.5)--(0,1.5);
        \draw[->] (-1.3 ,0.5) to[bend right=30] (B); 
      \end{scope}
      \begin{scope}[xshift=-2cm, yshift=0.5cm, x={(1,0)},
        y={(0,1)},scale=0.5, rotate=150]
        \coordinate (AA) at (0,1);                   
        \coordinate (BB) at ({-sqrt(3)},0);          
        \coordinate (CC) at ({sqrt(3)},0);           
        \draw[thick] (AA) -- (BB) -- (CC) -- cycle;
        \draw[thin,dashed] (0,-0.5)--(0,1.5);
        \draw[->] (-1.3 ,0.5) to[bend right=30] (C); 
      \end{scope}
    \end{tikzpicture}
  }
\end{equation}
Moreover, the
triangles on 
the two boundaries of the shaded region are related by a rotation,
meaning that they should be
identified. One can imagine cutting the shaded region out of the
page and gluing the two sides with scotch tape. The result will
look  like \eqref{eq:62} and this (times the $\R_{>0}$ scale
factor as before) is our provisional description of triangles up
to motion.
\begin{equation}
  \label{eq:62}
  \raisebox{-2cm}{\includegraphics[scale=0.4]{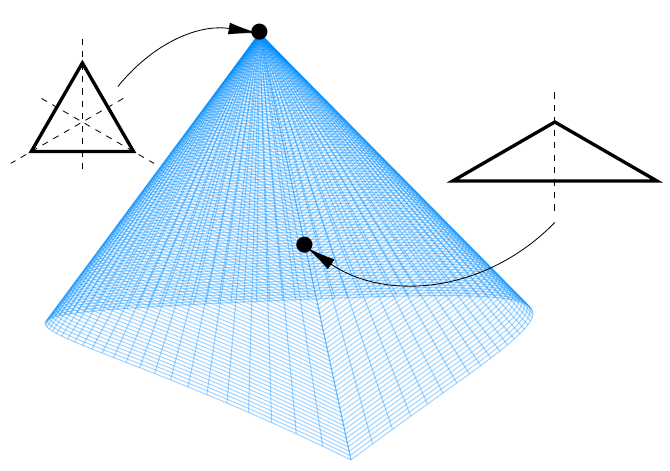}}
\end{equation}
\section{Groups}

\subsection{}

Above we emphasized that Figures \eqref{eq:61c} and \eqref{eq:61d}  are
only provisional descriptions of the space of triangles up to
similarity or up to motion. Now the time has come to add the missing
details. 

Quotients by permutations, motion, congruence, or similarity
are quotients by an equivalence relation of a special kind. These
are quotients by an \emph{action} of a \emph{group}. 
The notion of a group is a very important one in mathematics. 
It generalizes the two following properties of permutations, motions, isometries,
etc. Namely
\begin{enumerate}
\item[(1)] Each of these transformations can be \emph{inverted}, or
undone. Indeed, if we permute a set of objects then we can permute
them back. Similarly, for any planar motion there is an inverse
motion.
\item[(2)]Two permutations, or two motions, etc. can be composed, that is,
applied in succession, and the result is a transformation of the same
kind. 
\end{enumerate}
The composition of a transformation with its inverse is a
special transformation that does absolutely nothing. It is called the
\emph{identity} 
transformation. Sometimes, mathematicians may come across as
people who enjoy giving fancy names to trivialities.  While there
may be some truth to this, trivialities
are nonetheless important, as trivial as they are.
People use different
symbols to denote the identity transformation, we will write
$\mathbb{1}$ to denote it, adding its domain to the
notation as in $\mathbb{1}_X$  when needed for clarity. 

We write $g(x)$ for the result of applying
$g$ to $x$ and we write $g_1 g_2$ for the composition of
$g_1$ and $g_2$. Here the composition means that we apply first
$g_2$ and then $g_1$, that is
\begin{equation}
  g_1 g_2 (x) = g_1 (g_2(x)) \,.\label{eq:6}
  \end{equation}
The inverse of $g$ is denoted by $g^{-1}$ and it satisfies
\begin{equation}
  g g^{-1} (x) = g^{-1} g (x) = \mathbb{1}(x) = x \label{eq:7}
  \end{equation}
for any $x$. 

\subsection{}
While our notation $g_1 g_2$ for composition looks like multiplication
of numbers, it should be emphatically stressed that, in general,
\[
  g_1 g_2 \ne g_2 g_1 \,.
\]
Indeed, the reader should just try examples of compositions in
different orders for permutations (starting with permutations of 3
objects) and also for planar motions.

\subsection{}

An \emph{abstract} group $G$ is just a set with a distinguished
element $\mathbb{1}_G$, the operation of taking the inverse $g\mapsto
g^{-1}$, and the product operation $(g_1,g_2) \mapsto g_1 g_2$. This
should satisfy the algebraic relations abstracting those satisfied by the identity
transformation, the inverse transformation, and the composition
of two transformations, respectively. See Appendix \ref{A4} for more.

It has proved to be an extremely fruitful point of view to separate the
abstract structure of a group $G$ from its concrete realization by
transformations of some set $X$. One says that an abstract group $G$
\emph{acts} on $X$ if the result $g(x)$ of applying $g$ to $x$ is
defined for all $g\in G$, $x\in X$ and satisfies \eqref{eq:6} and
\eqref{eq:7}.

This way, one and same group $G$ can act on many
different $X$. And conversely, many different groups $G$ can act on
one and the same $X$.

To continue with seeming trivialities, there is always the trivial
action of any group $G$ on any space $X$. Predictably, it does
nothing, meaning that $g(x) = x$ for all $g$ and $x$. While this
may sound like a waste of time,  complications will
arise below from the fact that \emph{some} nontrivial elements of $G$
may act trivially on $X$.

\subsection{}\label{s_names_groups} 

Certain groups play an especially important role in mathematics and
have received special names and notations. The group of all permutations of $n$ objects is among them. Mathematicians call these groups the \emph{symmetric groups} and denote them by $S(n)$ or
a similar combination of the letter S, for ``symmetric'' and the number
$n$. The group $S(n)$ is a finite group with $n!$ elements. For a
finite group, one calls its number of elements the \emph{order} of the
group. 

Other commonly appearing groups are formed by $n\times n$ invertible
matrices. The matrix entries can be real, or complex, or be elements
in some general ring $R$. If we take all invertible matrices
this is called the \emph{general linear} group and denoted something
like $GL(n,R)$. Linear means that we consider \emph{linear}
transformations and general means that we impose no restriction other
than invertibility. Special classes of matrices, such as
orthogonal, unitary, etc. form interesting subgroups of $GL(n,R)$ that
bear the corresponding names. For example, rotations of $\R^n$ form
a group denoted $SO(n,\R)$, where O stands for ``orthogonal'' and
S stands for ``special''. Special means that the determinant of the
matrix is equal to $1$. If we drop the $S$ from $SO(n,\R)$
then we allow orthogonal transformations with determinant $-1$, for example, reflections in a
hyperplane. 

\subsection{}
Any time a group $G$ acts on $X$ one can take the quotient $X/\sim$,
in which 
\begin{equation}
x \sim y  \quad \Leftrightarrow \quad g(x) = y\,,\textup{ for
  some $g\in G$}\,.\label{eq:8}
\end{equation}
In other words, $x,y\in X$ are identified in $X/\sim$ if and only if
$x$ can be taken to $y$ by the action of $G$. 
The symmetry and transitivity of the equivalence relation \eqref{eq:8}
follow
at once from the existence of inverse and composition.

While this is a perfectly sensible construction, the symbol $X/G$ will
have a different and richer meaning to us. To explain it, let us
start with an analogy with division of numbers. After all, if $X$ and
$G$ are finite sets then presumably we should have
\[
  \left| X/G \right| = |X| / |G|\,, 
\]
where $|X|$ denotes the cardinality of the set $X$, that is, the
number of its elements. What does $15/9$ mean?  There is no integer number $x$ such that
$9x =15$, in other words, $9$ does \emph{not} divide $15$ in the world
$\mathbb{Z}$ 
of integer numbers. The fraction $15/9$ belongs to the world $\mathbb{Q}$
of rational
numbers, which have a numerator and denominator, and obey the rules that
imply, for instance, that $\tfrac 53 = \tfrac {10}6 = \tfrac {15}{9} =\dots$.

When we were forming the quotient \eqref{eq:4}, every triangle
corresponded to 6 different points in the numerator, and in this sense the
space in the numerator was really divisible by the permutation group
in the denominator. A formal way to phrase this is the following. For any
$g\ne \mathbb{1}$ and any $x$ we had $g(x) \ne x$. In other words,
if $g(x) =x$ for \emph{some} $x$, then necessarily $g=\mathbb{1}$.
Mathematicians call such group actions \emph{free}.

The case when
a group $G$
acts freely on some space $X$ may be compared with the case when
the denominator of a rational number divides the numerator and
so the fraction is in fact an integer. If the action is free then the
quotient $X/G$ will be no different from the quotient $X/\sim$ by
the equivalence \eqref{eq:8}. This is the case for the quotient
\eqref{eq:4}, for instance. 

\subsection{}

On the opposite extreme of a free action is the trivial action. In
particular, any group $G$ can act, necessarily trivially,
on a one-point space $X=\pt$.

The quotients $\pt/G$ may be compared to the fractions
$\frac{1}{2},\frac{1}{3},
\frac{1}{4},\dots$. These fractions are all different, but related in
a multitude of ways, such as $\left.\frac{1}{2}\right/2=
\frac{1}{4}$. While some very deep things can be said about the nature of the
quotient $\pt/G$, for our present purposes it is enough to
treat $\pt/G$ as a fractional point, whose properties will become
clearer to us as we proceed.

If $G$ acts trivially on a general topological space $X$, then
$X/G$ is just a bunch of fractional points $\pt/G$, one for each
point of $X$, which fit together in exactly the same way (that is,
form exactly the same open sets) as the points of $X$ did.

\subsection{}
Let us now think about a general action, which is neither trivial nor
free, taking the quotient in \eqref{eq:10} as an example.
Given a point $x$, let $G(x)$ denote all points of the form
$g(x)$, where $g\in G$. This is called the \emph{orbit} of the point
$x$.
\begin{equation}
  \label{eq:61o}
  \raisebox{-2cm}{
    \begin{tikzpicture}[scale=1.2]
      \begin{scope}[x={(1,0)}, z={(0,1)}, y={(-0.35,-0.35)}]
        \draw[dotted,fill=green!10] (2,0,0) -- (0,2,0) -- (0,0,2) --
        cycle; \draw[->] (0,0,0) -- (2.2,0,0)
        node[right]{$\alpha$}; \draw[->] (0,0,0) -- (0,2.6,0)
        node[above]{$\beta$}; \draw[->] (0,0,0) -- (0,0,2.2)
        node[right]{$\gamma$}; \node[scale=1, transform shape] (A)
        at (2/3,2/3,2/3) {$\star$};
        \node[scale=0.6, transform shape]  at (1,2/3,1/3) {$\bullet$};
        \node[scale=0.6, transform shape]  at (1,1/3,2/3) {$\bullet$};
         \node[scale=0.6, transform shape]  at (1/3,2/3,1)
         {$\bullet$};
          \node[scale=0.6, transform shape]  at (2/3,1/3,1)
          {$\bullet$};
          \node[scale=0.6, transform shape]  at (2/3,1,1/3)
          {$\bullet$};
          \node[scale=0.6, transform shape]  at (1/3,1,2/3)
          {$\bullet$};
          \node[scale=0.6, transform shape]  at (3/2,1/4,1/4)
          {$\circ$};
          \node[scale=0.6, transform shape]  at (1/4,3/2,1/4)
          {$\circ$};
          \node[scale=0.6, transform shape]  at (1/4,1/4,3/2)
          {$\circ$};
          \node[scale=0.6, transform shape]  at (0.1,0.95,0.95)
          {$\ast$};
          \node[scale=0.6, transform shape]  at (0.95,0.1,0.95)
          {$\ast$};
          \node[scale=0.6, transform shape]  at (0.95,0.95,0.1)
          {$\ast$};
      \end{scope}
    \end{tikzpicture}
  }
\end{equation}
The reference here, obviously, is to the orbits of planets around
the sun, and indeed the orbits in \eqref{eq:61o} bear some
resemblance to those, the role of the sun being played by
the trivial orbit of the central point $\star$. In \eqref{eq:61o}, we
marked four different orbits with the symbols
$\{\star, \bullet, \ast, \circ\}$. Which one
of them corresponds to a tall isosceles triangle? Which one corresponds to a triangle with no symmetries?


Orbits are exactly equivalence classes in \eqref{eq:8}, that is, 
two points $x,y\in X$ are identified in $X/\sim$ if and only if
they belong to the same orbit. In other words, 
orbits are the points, whole or fractional, of the quotient
$X/G$.

In \eqref{eq:61o}, the central point $\star$ is fixed by all
6 permutations, that is, the whole group $S(3)$ 
acts trivially on it. It thus makes sense that it gives a fractional
point of the size $1/S(3)$ in the quotient $X/G$. Indeed, looking 
at the vertex in Figure \eqref{eq:61c}, it must be clear that it should count
as $\frac{1}{6}$ of a whole point, for instance, because the total
angle around the vertex is $\frac{\pi}{3}$. There are different groups
with 6 elements\footnote{In fact, exactly two different groups, as the
  reader may want to prove.} and $1/S(3)$  is a more precise description of this
fractional point.

Similarly, points corresponding to
isosceles triangles count as $\frac 12$ of a point. It must be clear
to the reader that there is only one group with two elements,
namely $S(2)$. A triple of the form
$(\alpha,\alpha,\gamma)$
with $\alpha \ne \gamma$ is fixed by precisely the permutations
$S(2)$ of two equal elements. 

Finally, the vertex of the cone in \eqref{eq:62} should clearly count
as $\frac 13$ of a point. There is only one group of order $3$ (or 
of any prime order $p$, for that matter) and it can be identified
with cyclic permutations of $3$, or $p$, objects. Such groups
are called \emph{cyclic} groups and they can be of any order, not
necessarily prime\footnote{It seems there is no universal notation
  for cyclic group, other than the infinite cyclic group. The latter
  is the  group $\Z$ of integer numbers with the group operation being
  addition. It may be a little silly to call it cyclic, since the
  shift along its ``cycle''
  $$
  \dots \mapsto -3 \mapsto -2 \mapsto -1 \mapsto 0 \mapsto 1
  \mapsto 2 \mapsto 3 \mapsto \dots
  $$
  never cycles back to the starting point. A finite cyclic group of
  order $n$ is naturally the quotient of $\Z$, in which the
  cyclic shift comes back to the identity after $n$ steps.
  We will thus denote the cyclic group of order $n$ by $\Z/n$. The
  notation $C_n$ will also appear when we consider the action of this group by rotations by multiples of $2\pi/n$.}.

In \eqref{e:quo},  we redo Figures \eqref{eq:61o} and \eqref{eq:62}  with the correct
labeling of fractional points. For our goals in these notes, these
will serve as the true quotients of triangles by similarity or congruence.
\begin{equation}
  \label{e:quo}
  \raisebox{-2cm}{
    \begin{tikzpicture}[scale=0.9]
      \begin{scope}[y={({-cos(30)*1cm},{-sin(30)*1cm})},
              x={({ cos(30)*1cm},{-sin(30)*1cm})},
              z={(0cm,1cm)}]
        \draw[->] (0,0,0) -- (2.5,0,0)
        node[right]{$\alpha$}; \draw[->] (0,0,0) -- (0,2.5,0)
        node[above]{$\beta$}; \draw[->] (0,0,0) -- (0,0,2.5)
        node[right]{$\gamma$};   
        \fill[clr2!15] (1,1,0)--(2/3,2/3,2/3)--(2,0,0)--cycle;
         \draw[dotted,] (1,1,0) -- (2,0,0);
        \draw[clr2] (1,1,0)--(2/3,2/3,2/3)--(2,0,0);
        \node[scale=0.7, transform shape] (A)
        at (2/3,2/3,2/3) {$\bullet$};
        \node[scale=0.7, transform shape] (B)
        at (4/3,1/3,1/3) {$\bullet$};
        \node[scale=0.7, transform shape] (C)
        at (8/9,8/9,2/9) {$\bullet$};
      \end{scope}
      \begin{scope}[xshift=2cm, yshift=1.5cm, x={(1,0)}, y={(0,1)}]
        \draw[->] (-0.7,0) to[bend right=30] (A);
        \node[scale=1, transform shape]  at (0,0) {$1/S(3)$}; 
      \end{scope}
      \begin{scope}[xshift=3cm, yshift=0.5cm, x={(1,0)}, y={(0,1)},scale=1]
        \node[scale=1, transform shape]  at (0,0) {$1/2$}; 
        \draw[->] (-0.33 ,0) to[bend right=30] (B); 
      \end{scope}
      \begin{scope}[xshift=-2cm, yshift=0.5cm, x={(1,0)}, y={(0,1)},scale=1]
       \node[scale=1, transform shape]  at (0,0) {$1/2$}; 
   \draw[->] (0,-0.33) to[bend right=30] (C); 
      \end{scope}
    \end{tikzpicture}
  }
 \qquad \raisebox{-2cm}{\includegraphics[scale=0.45]{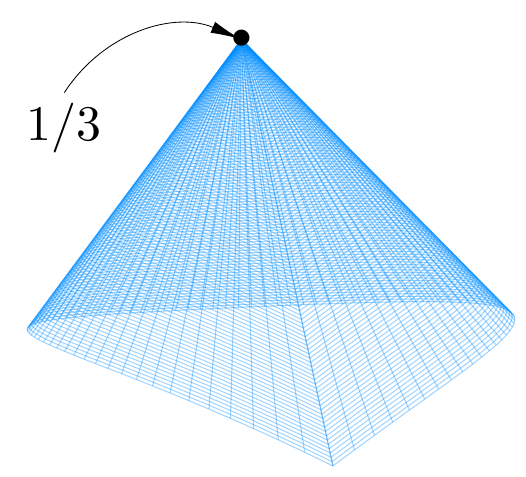}}
\end{equation}

\subsection{}
More systematically, how fractional each point of $X/G$ is
depends on the \emph{stabilizer} of the point $x\in X$.
By definition, this is the subgroup $G_x\subset G$ that fixes the
point $x$, that is
$$
G_x = \{ g\in G, g(x) = x\} \,. 
$$
The reader should check, in general or at least  in the running example, that
\begin{itemize}
\item[(1)] The stabilizers of all points in the same orbit can be
  identified as abstract groups, 
\item[(2)] The orbit $G(x)$ is in the natural bijection with the
  quotient $G/G_x$, where $G_x$ acts on $G$ by right multiplication. 
\end{itemize}
Naturally, we should count the orbit $G(x)$ as
\begin{equation}\label{eq:125}
  \frac{G(x)}{G} = \frac{G/G_x}{G} = \frac{1}{G_x} 
\end{equation}
of a point in the
quotient $X/G$. By (1) above, this is independent of the choice of a
point $x$ in the orbit $G(x)$.

\subsection{}
In the two previous subsections we met two examples of a quotient of
a group by a subgroup, where the subgroup acts by group multiplication on one side
(right, for concreteness). 
One was the quotient $G/G_x$ identified with the orbit of $x$
and the other was
$$
\Z/n
\overset{\textup{\tiny{def}}} = \Z/n \Z = \textup{cyclic group of order $n$}
\,.
$$
One should observe that such actions are always free and hence the
quotient never has fractional points. Indeed, in a group 
$$
y x = y  \, \Rightarrow \,  x = \mathbb{1} 
$$
which can be seen by multiplying both sides by $y^{-1}$.

\section{Moduli}

\subsection{}
Clearly, the quotient on the left in \eqref{e:quo}
 is not a smooth manifold, in
particular because it has a boundary. While the cone in \eqref{e:quo}
is, in principle, homeomorphic to $\R^2$, such homeomorphism
cannot be produced with smooth functions, is
geometrically unnatural, and
loses interesting information.

Both quotients in \eqref{e:quo} belong, however, to a larger class of
interesting spaces $X$, for
which we allow local charts of the form
\begin{equation}
  \label{eq:9}
  U \xrightarrow{\quad \phi \quad} \frac{\textup{open subset of $\R^n$}}{
    \textup{finite group $G$}} \,, 
\end{equation}
where $U$ is open in $X$ and the map $\phi$ is a homeomorphism. 
These are called \emph{orbifolds} and are ubiquitous in both pure and
applied mathematics, in particular in what can be called 
\emph{moduli} problems.

Our classification of triangles up to motion
etc.\ is a baby example of many important and hard classification
problems in mathematics.
The cone point in \eqref{e:quo} corresponds to equilateral triangles
and its fractional nature records the fact that an
equilateral triangle is fixed by a rotation by $2\pi/3$ about its
center. 
In a more general classification problem, an object $x$ may have
a finite group $G_x$ of \emph{symmetries}, and this means that
the point $x$ in the \emph{moduli space} of all possible objects being classified
is a fractional point $1/G_x$.

\subsection{}

The word \emph{moduli} in the context of classification problems has
an interesting history that merits a detour. In the course of this
detour we will meet some important classical orbifolds.

It begins with the elliptic curves, which trace their name to the elliptic
integrals, which, in turn,  were so named because they first appeared in the
computation of the arc-length of an ellipse. The integral\footnote{
which converges, 
because the integrand  is approximately $x^{-3/2} \, dx$ for large $x$}
\begin{equation}
F(w,\lambda) = \int_w^\infty
\frac{dx}{\sqrt{x(x-1)(x-\lambda)}}\,, \label{eq:17}
\end{equation}
is classically known as the elliptic integral of the first kind. 
Legendre studied it in his 1792
\emph{Mémoire Sur Les Transcendantes Elliptiques} \cite{Legendre93} and
called\footnote{Integrals related to
\eqref{eq:17} appear in the computation of the arc-length of an
ellipse, which is the ellipse in the title of Legendre's memoir. In that context, $w$
determines the endpoint of the arc, while $\lambda$ determines
the eccentricity of the ellipse. Strictly speaking, Legendre called
the eccentricity of the ellipse the modulus of the integral.}
the parameter $\lambda$ the \emph{modulus} of the integral.
This is derived from Latin \emph{modus}, which means ``measure,
manner, way''. Perhaps Legendre's choice of words was reflecting   
the auxiliary role of $\lambda$, compared to the seemingly more important variable
$w$, which he was calling the amplitude.

In \eqref{eq:17},
all variables are, in principle, complex numbers and the path of the
integration is some path in the complex plane, see Appendix \ref{A3}. The square root
in \eqref{eq:17} has two possible values and one is free to choose
either of them. Thus, 
the path of the integration, 
and its endpoint $w$, really live on the algebraic curve $E_\lambda$ defined by
the equation
\begin{equation}
  y^2 = x(x-1)(x-\lambda)\,,\label{eq:16}
\end{equation}
plotted for $\lambda=2$ in blue in \eqref{eq:El1} below
\begin{equation}
  \label{eq:El1}
  \raisebox{-2cm}{\includegraphics[scale=0.5]{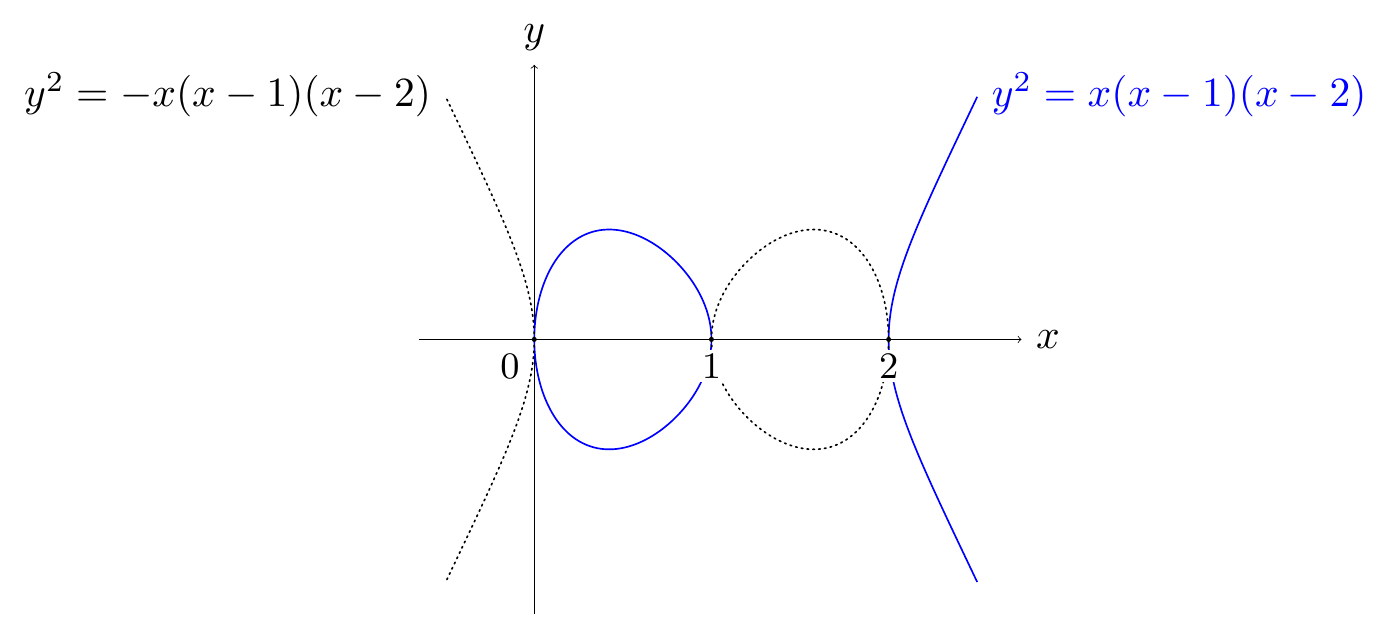}}
\end{equation}
What is the dotted curve in \eqref{eq:El1}? For $x<0$ or $1 < x< 2$,
we have  $x(x-1)(x-\lambda)<0$. Thus, for those values of $x$ the
values
\begin{equation}
y = \pm i \sqrt{x(x-1)(\lambda-x)}\label{eq:56}
\end{equation}
are purely imaginary. Their imaginary part is the dotted line
\eqref{eq:El1}.

The properties of the integral \eqref{eq:17} are closely tied to
the geometric and algebraic properties of the curve \eqref{eq:16}, 
which is the Legendre form of the general \emph{elliptic curve} --- a central object
in many areas of mathematics.

\subsection{}
To help the reader visualize the curve $E_\lambda$ for complex $x$ and 
$y$, here is the side and the top view of the plot of the real part
$\Re y$ for $x$ in the complex plane.
\begin{equation}
  \label{eq:64}
  \begin{matrix}
      \textup{side} \\
      \textup{view} 
    \end{matrix}
  \raisebox{-2cm}{
    \includegraphics[height=130pt]{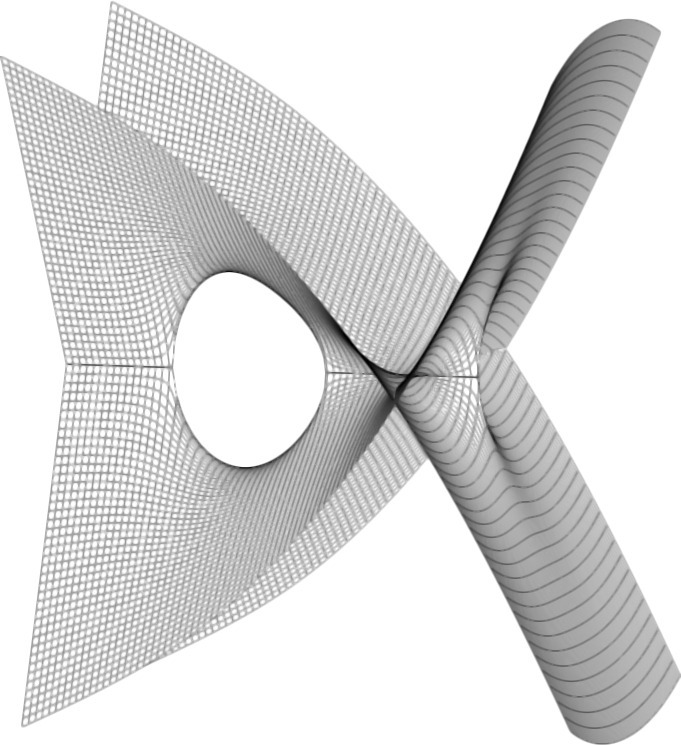} }
  \Re y \quad 
  \raisebox{-2cm}{\includegraphics[height=130pt]{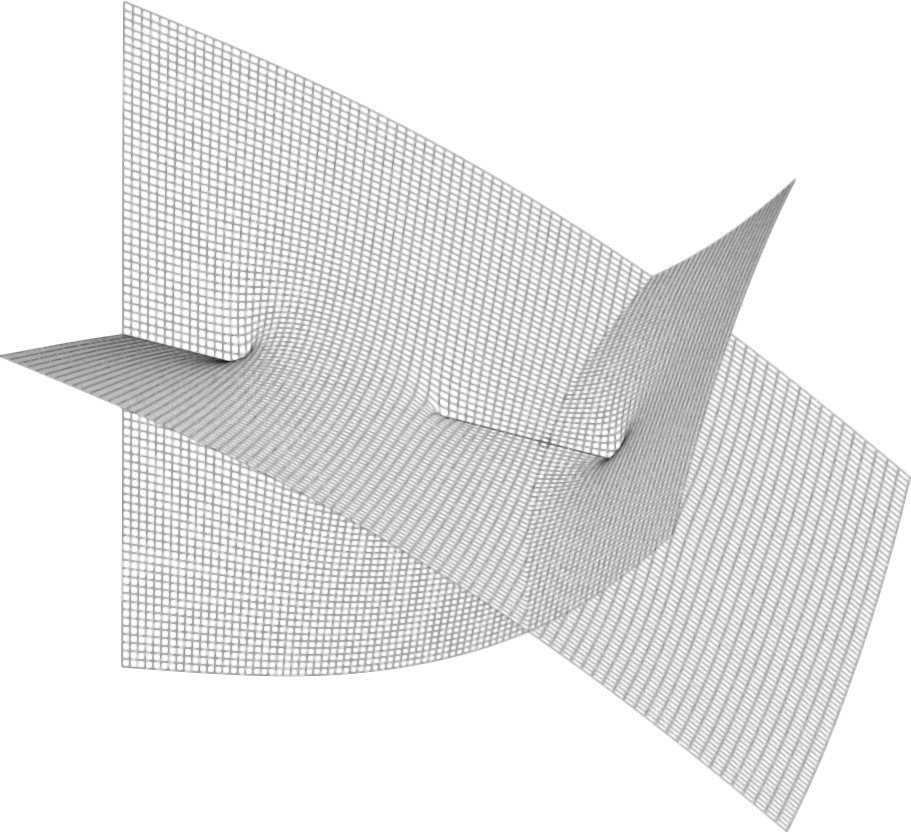}}
  \quad 
  \begin{matrix}
      \textup{top} \\
      \textup{view} 
    \end{matrix}
\end{equation}
Observe how for real $x$ this becomes the blue plot in
\eqref{eq:El1}, or rather the union of the blue plot with two intervals
of the horizontal line $\Re y =0$. The self-intersection of the graph
in \eqref{eq:64} occurs precisely when $\Re y =0$, which means that
$y$ is purely imaginary and given by \eqref{eq:56}. So,  when we take
both the real and imaginary part $\Im y$ into account\footnote{The
  graphs of $\Re y$ and $\Im y$ are related to each other in exactly
  the same way as the blue and dotted plots in \eqref{eq:El1}.}, there
will be no self-intersection in the graph of $y$, except for the
points $x=0,1,2$ at which $y$ will \emph{branch} as a function of
$x$. As we go around these branch points in the complex $x$-plane,
the sign of the square root flips, and this will take us from one sheet
of the graph in \eqref{eq:64} to the other. 

Also note that $E_\lambda$ is a \emph{smooth} complex curve. Away
from the branchpoints, we can take $x$ as a local coordinate. At the
branch point, $y$ can serve as one. 

\subsection{}\label{s_E_infinity}

To make the following discussion mathematically precise,
we need to
add the point $\infty$, which already appears in \eqref{eq:17}, to the
curve \eqref{eq:16}. 
A particularly nice way to do it is to introduce the \emph{projective
  plane} $\bP^2$. This will contain the 2-plane with coordinates
$(x,y)$ and additional points at infinity. 
By definition\footnote{This definition below works
for any field, but we will stick to complex numbers for concreteness.}, the complex 
projective plane is the quotient
\begin{equation}
  \label{eq:20}
  \C\bP^2 = \left.\left(\C^3 \, \setminus \, 0 \right) \right/ \Ct
\end{equation}
of the complex 3-space $\C^3$ minus the origin by the
free action of the group $\Ct$ of nonzero complex numbers. The 
coordinates $(x_0,x_1,x_2)$ on $\C^3$ induce what are called the
\emph{homogeneous} coordinates $[x_0:x_1:x_2]$ on the projective
plane. These cannot all vanish simultaneously and are identified
\[
  [x_0:x_1:x_2] \sim [t x_0:t x_1:t x_2]\,, \quad t \in \Ct\,, 
\]
when proportional, as suggested by the colon signs between them.
When $x_0\ne 0$, we can fix the overall proportionality by requiring
that $x_0=1$. Equivalently, the open set where $x_0\ne 0$ has
coordinates
\begin{equation}
  x = \frac{x_1}{x_0} \,, \quad y = \frac{x_2}{x_0}\,, \quad x_0 \ne
  0\,, \label{eq:21}
\end{equation}
which identify this open set with $\C^2$. Since at least one of the
$x_i$'s must be nonzero, all of $\C\bP^2$ is covered by 3 charts like
this and a good exercise for the reader is to work out the transition
function between these charts.

Substituting \eqref{eq:21} into \eqref{eq:16} and clearing the
denominators we get the equation
\begin{equation}
  \label{eq:22}
  x_0 x_2^2 = x_1 (x_1 - x_0) (x_1 - \lambda x_0)
\end{equation}
which defines a complex curve in $\C\bP^2$. Note that homogeneous
equations between homogeneous coordinates make sense, as they are
unchanged by an overall rescaling. In the chart $x_0\ne 0$ this reduces
back to \eqref{eq:16}, and it has exactly one point not in this chart, namely
$[0:0:1]$. This is the point at infinity that we wanted to add to
\eqref{eq:16}. 

\subsection{}

The classification of elliptic curves  is one of
those true gems of classical mathematics. Two complex curves $E_\lambda$ are
isomorphic if and only if the two values
of $\lambda$ differ by the action of $S(3)$, where
\[
  \textup{$S(3)$-orbit of $\lambda$} =
  \left\{
\lambda,
1-\lambda,
\frac1\lambda,
\frac1{1-\lambda},
\frac{\lambda}{\lambda-1},
\frac{\lambda-1}{\lambda} \right\} \,.
\]
This is the group of transformations of the form
\[
  x \mapsto \frac{ax+b}{cx +d}
\]
that preserves (and permutes) the set $\{0,1,\infty\}$. The reader may
want to determine which points $\lambda$ have nontrivial stabilizers.
We will meet those special points in a different guise in a moment. 

\subsection{}

Contrary to the notation,  the function
$F(w,\lambda)$ depends not only on variables $w$ and $\lambda$, but
also on the path of the integration implicit in
\eqref{eq:17}. Changing the path of the integration adds to the
result an element of following \emph{lattice }\footnote{Why are the
  integrals in \eqref{eq:18} multiplied by two?}
\begin{equation}
  \label{eq:18}
  \Lambda = \left\{2\Z \int_0^1
  \frac{dx}{\sqrt{x(x-1)(x-\lambda)}} + 2\Z
\int_1^\lambda 
  \frac{dx}{\sqrt{x(x-1)(x-\lambda)}} \right\}\subset \C \cong
\R^2\,. 
\end{equation}
By definition, a lattice in $\R^n$ is a subgroup of the additive group of
$\R^n$ generated by $n$ linearly independent vectors, see the left half of \eqref{eq:63} for
an example in $\R^2$. The lattice \eqref{eq:18} is the measure
of how ill-defined $F$ is as function of $(w,\lambda)$ alone. Note, by
the way, that while each of two integrals in \eqref{eq:18} depends on
the choice of an integration path, the whole lattice spanned by them does
not. 
\begin{equation}
  \label{eq:63}
    \raisebox{-2cm}{\begin{tikzpicture}
       \newcommand{\coordgrid}[2]{%
  \draw[#1] (-2,-2) grid (2,2);
  \foreach \i in {-2,...,2}
    \foreach \j in {-2,...,2}
      \node[circle, fill=#2, inner sep=1.2pt] at (\i,\j) {};
}
  \definecolor{clr1}{RGB}{0,140,60}
  \definecolor{clr2}{RGB}{0,140,255}
  \definecolor{clr3}{RGB}{0,102,230}
   \definecolor{clr4}{RGB}{0,204,230}
  \begin{scope}[scale=0.9, cm={1.3,0.2,0.1,1,(0,0)}]   
    \fill[gray!10] (0,0)--(1,0)--(1,1)--(0,1)--cycle;
    \draw[clr4,thick] (0,0)--(1,0) (0,1)--(1,1);
    \draw[clr3,thick] (0,0)--(0,1) (1,0)--(1,1);
    \coordgrid{clr1}{clr2};
    \foreach \i in {-2,...,1}
       \foreach \j in {-2,...,1}
           \node at (0.7+\i,0.2+\j) {$\cdot$};
    \node[below right] at (0,0) {$0$};
    \node[below right] (A) at (2,-2) {$\Lambda \subset \C$}; 
  \end{scope}
  \node at (7,0) {\includegraphics[scale=0.17]{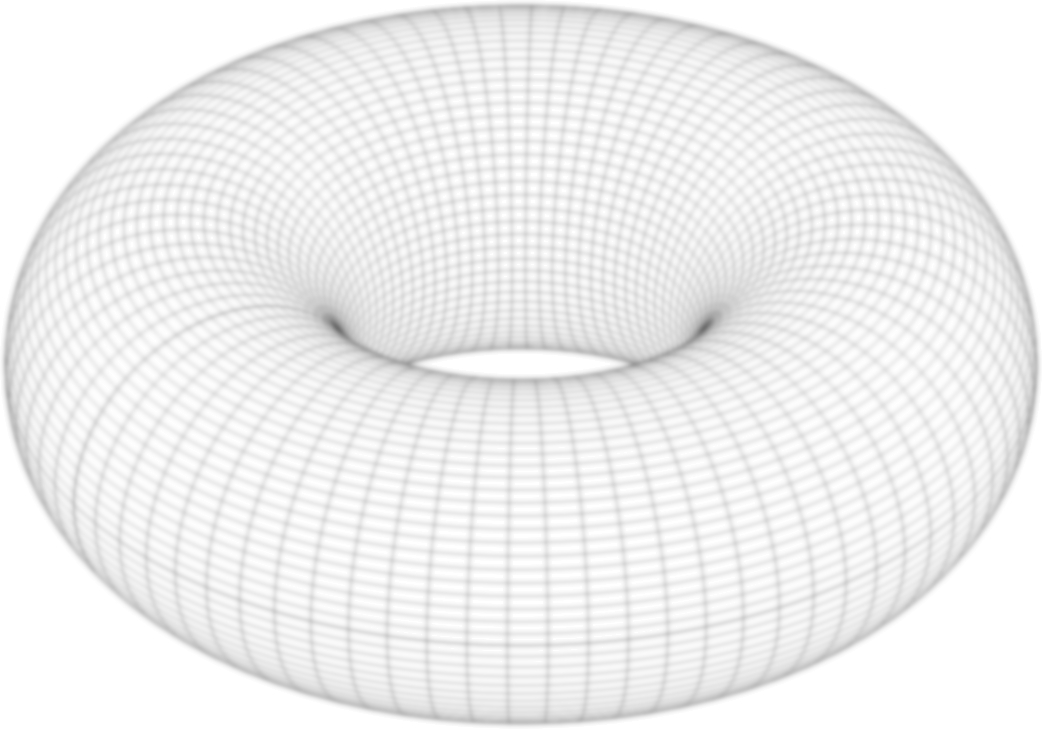}};
  \node[below right] at (8,-1.4) {$\C/\Lambda$};
  \draw[->] (0.5,0.5) to [bend left=25] (5.5,0.5); 
\end{tikzpicture}}
\end{equation}
To turn
this bug into a feature, let us take the quotient of target $\C$ of
the map $F$ by the lattice $\Lambda$. 
The $\Lambda$-orbit of a point $z\in \C$ is formed by all shifts of $z$ by
vectors in $\Lambda$. For $z$ generic, exactly one of these
shifts will be in a fundamental parallelogram\footnote{in fact,
  any parallelogram meeting $\Lambda$ only in its vertices can
  serve as a fundamental parallelogram}, shaded in
\eqref{eq:63}. Points on the sides of the fundamental parallelogram
need to be identified with points on the opposite side, as in
\eqref{eq:glue} 
\begin{equation}
  \label{eq:glue}
  \raisebox{-1cm}{
    \includegraphics[height=70pt]{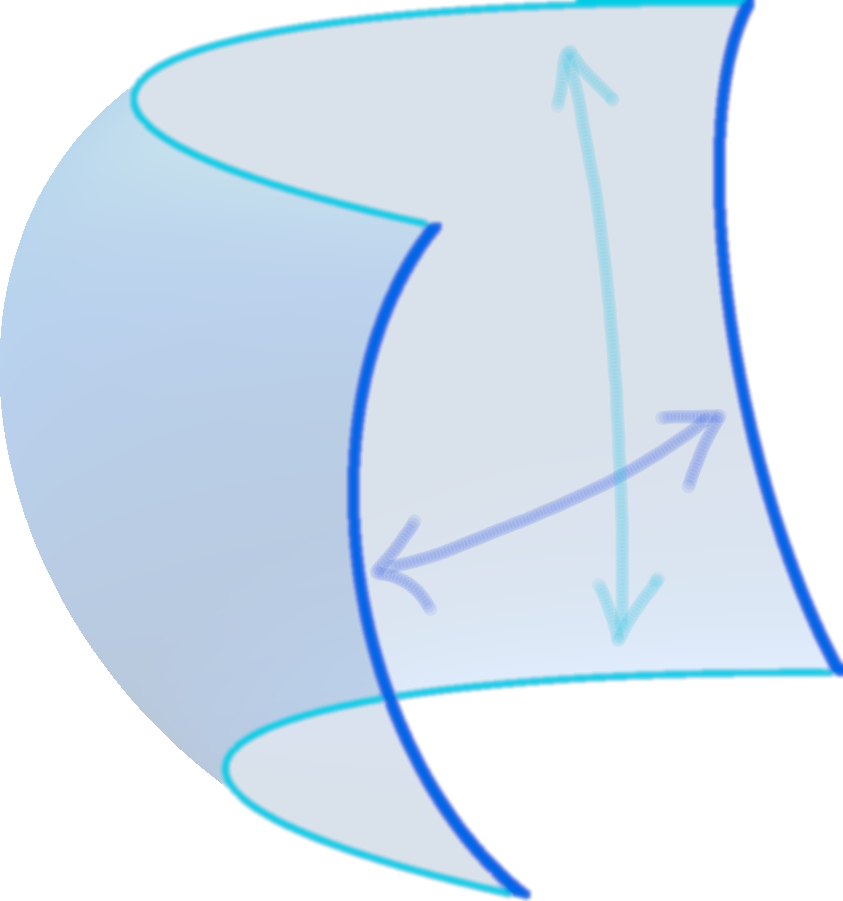} 
  \qquad 
  \includegraphics[height=70pt]{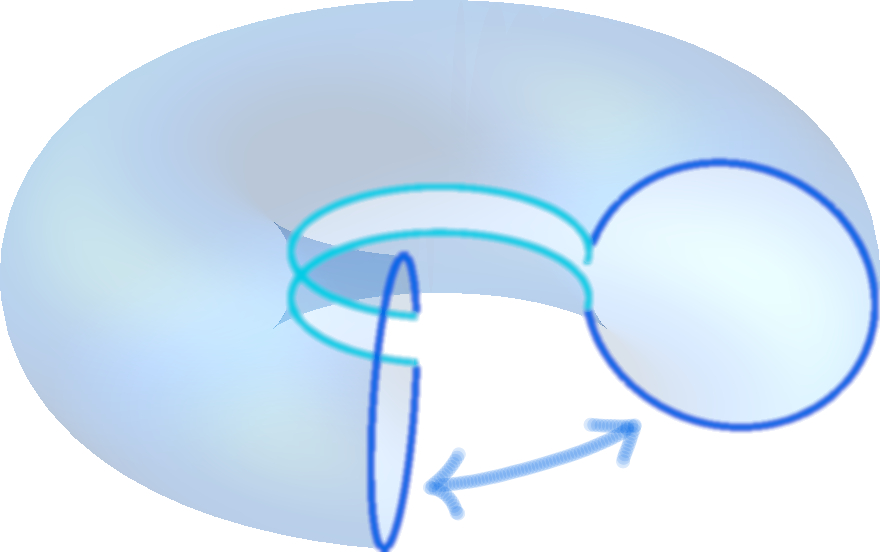} 
}
\end{equation}
After this identification, 
the quotient $\C/\Lambda$ becomes a manifold that looks like a surface of a
bagel. Mathematicians call this shape a \emph{torus}. It has dimension
$1$ as a complex manifold and dimension $2$ as a real manifold.

Since quotienting out by $\Lambda$ eliminates the indeterminacy,
the $F$ gives a well-defined map 
\begin{equation}
  \label{eq:19}
  \xymatrix{
    E_\lambda \owns w \ar@{|->}[rr]&& F(w,\lambda) \in  \C/\Lambda \,, 
    }
\end{equation}
which takes the point at infinity of $E_\lambda$ to the origin in
$\C/\Lambda$. 
Most remarkably, this map is an isomorphism of complex manifolds! It
is really an amazing statement, and \cite{Clemens} is a wonderfully accessible place to learn about it and its generalization. 
Can you see the torus in the plot \eqref{eq:64}?

\subsection{}\label{s_lattices} 

The identification \eqref{eq:19} relates the classification of complex
elliptic curves to the classification of lattices $\Lambda 
\subset \R^2$. Indeed, a reader familiar with complex
analysis will have no difficulty proving that \emph{any} map 
\[
  f: \C/\Lambda \to \C/\Lambda' 
\]
of complex manifolds must have constant derivative. Hence, $f$ comes from an affine linear map 
\[
  z \mapsto a z +b 
\]
of the complex plane to itself, where $a$ is such that $a\Lambda
\subset \Lambda'$. Thus
\[
\C/\Lambda \cong \C/\Lambda' \quad \Leftrightarrow \quad \Lambda' = a \Lambda\,,
\]
where $a \Lambda$ is the result of multiplying all elements of
$\Lambda$ by a nonzero complex number $a$.

The multiplication $\Lambda \mapsto a \Lambda$ 
acts as a similarity transformation of $\R^2 \cong \C$. Namely, it
stretches by the factor of $|a|$ and rotates by the argument of $a$.
The orbifold classifying lattices up to scale and rotation looks like
this
\begin{equation}
  \label{eq:66}
  \raisebox{-2cm}{\includegraphics[scale=0.4]{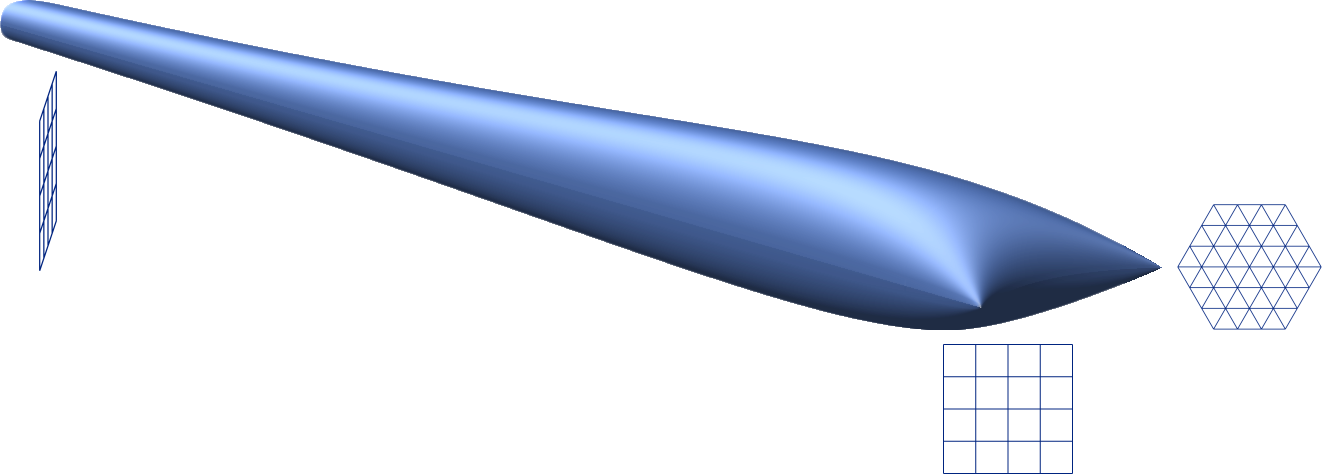}}
\end{equation}
which is \href{https://arxiv.org/pdf/2207.03871#page=40}{Figure 170}
in \cite{magic}. 
Its two conical points correspond to special
lattices --- the square one and the hexagonal one. Those are the two
lattices that are preserved by a nontrivial rotation.

It may sound silly at first, but the following important point needs to
be made here. \emph{Every} lattice
is preserved by the rotation by $\pi$, that is, by $\Lambda\mapsto -
\Lambda$. For the curve $E_\lambda$ this is the map $(x,y)\mapsto
(x,-y)$, which is a nontrivial automorphism preserving the point at infinity. Thus \emph{every} point
$\lambda$ should count as a fractional point. Orbifolds with this
property are said to be \emph{not effective}. This technical point will be
of some importance to us below.

\subsection{}
Before we leave the world of the elliptic curves, a quick remark on
yet another way to phrase this classification problem. The equation
\eqref{eq:22} is homogeneous of degree 3, or a \emph{cubic}. One
may study cubic equations
\[
  P(x_0,x_1,x_2)=0
\]
up to \emph{projective} transformations, which
means arbitrary invertible linear transformations of the variables
$x_i$.

A silly example of a cubic equation is a product of 3 equations of
degree 1. It defines a union of 3 lines $\{L_1,L_2,L_3\}$, and the
classification of such triples is closely related to the
classification of triangles from earlier pages. The reader should check that any
configuration of 3 lines not intersecting at one point can be taken to
\begin{equation}
  x_0 x_1 x_2 = 0\label{eq:23}
 \end{equation}
by a projective transformation. Also note that \eqref{eq:23} is preserved by
permutations of the coordinates as well as by scaling individual
coordinates. Since rescaling individual coordinates involves
arbitrary nonzero complex numbers, 
the stabilizer of 3 lines inside projective transformations is
\emph{not} a finite group and the quotient of all cubic curves by
projective transformations is \emph{not} an orbifold.

However, if we restrict to cubic curves that are smooth, that is, to
the curves for which $P$ and the partial derivatives $\frac{\partial
  P}{\partial x_i}$ do not vanish simultaneously, then on this set the
group of projective transformations acts with finite stabilizers and
the quotient is closely related to the orbifold that classifies the
curves $E_\lambda$. The difference lies in the fact that $E_\lambda$
has a distinguished point at $\infty$. A smooth complex cubic curve
has 9 flexes\footnote{A point $p$ of a plane curve $C$ defined by $\{P=0\}$ is called a
  \emph{flex} if $P$ has a zero of order $\ge 3$ at $p$ when restricted to the tangent line to 
  $C$ at $p$.  For example, in the
  coordinates $u=x_0/x_2$ and $v=x_1/x_2$ the equation \eqref{eq:22}
  becomes $P=u-v(v-u)(v-\lambda u)$ and on the tangent line $u=0$ we
  get $P(0,v) = - v^3$. } and any one of them can serve as the infinity point of
$E_\lambda$, whence the group of projective automorphisms of a general smooth cubic without
a chosen flex point is a group of order $18$.

\subsection{}
Topologists say that the torus in Figure \eqref{eq:63} is a surface of genus $1$
because it has one handle or one hole. They say that a surface with
$g$ handles or $g$ holes has genus $g$, see \eqref{eq:g3} for the case
$g=3$.
\begin{equation}
  \label{eq:g3}
  \raisebox{-1.2cm}{\includegraphics[height=80pt]{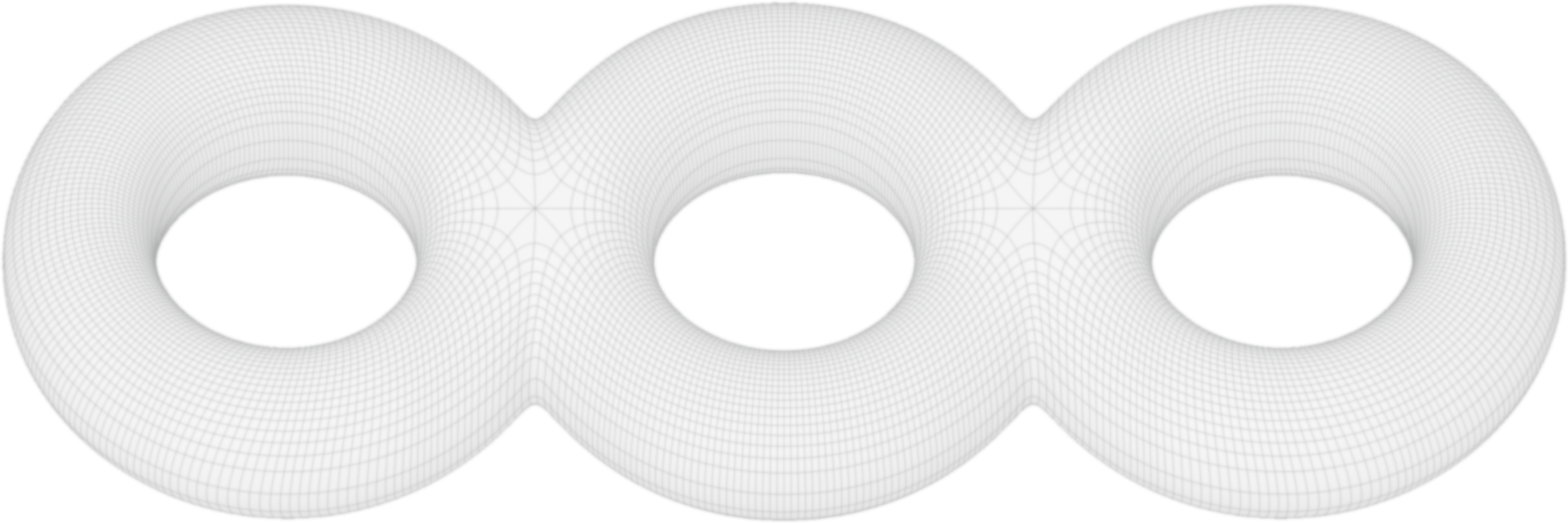}}
\end{equation}
The genus of an algebraic
curve can be defined purely algebraically and for a smooth complex
curve it coincides with the topological genus of the corresponding
1-dimensional complex manifold.

Elliptic curves are curves of genus $1$ or, to be more precise,
curves of genus $1$ with a choice of a point, which is the point at
infinity for the curves $E_\lambda$. Mathematicians denote the
orbifold classifying them by $\cM_{1,1}$. Riemann was the first to
consider the orbifold $\cM_{g,n}$ \cite{Riemann57,DM69} that classifies smooth algebraic
curves of genus $g$, also known as Riemann surfaces in the case of
complex curves, with $n$ distinct marked points. Riemann determined
that
\begin{equation}
  \label{eq:24}
  \dim \cM_{g,n} = 3g - 3 + n \,, 
\end{equation}
where the dimension\footnote{The cases $(g,n) \in
  \{(0,0),(0,1),(0,2),(1,0)\}$ are special, because in those instances
  the objects being classified have infinite groups of automorphisms,
  thus they are \emph{not}
  orbifolds. In the dimension counts \eqref{eq:24}, one subtracts the
  dimensions of the groups of automorphisms, whence these numbers come
  out negative or zero. For example, there is only one smooth complex algebraic
  curve of genus $0$, namely the projective line $\C\bP^1$ or the
  Riemann sphere. It has a 3-dimensional group of projective
  automorphisms making for $\dim \cM_{0,0} = -3$.}
is the complex dimension when we talk about
complex curves. Since the coordinate on $\cM_{1,1}$ was called the
modulus, Riemann called the coordinates on $\cM_{g,n}$ the
\emph{moduli}, which is the Latin plural of the word modulus.
This is how $\cM_{g,n}$ became the \emph{moduli space} of Riemann surfaces. 

The spaces $\cM_{g,n}$ are truly fascinating orbifolds, whose importance in mathematics
goes far, far beyond what can be reasonably sketched in these
introductory notes. Fortunately, excellent books like \cite{ACG:II,HM} have been written
about it.

\section{From Salmon to Witten}\label{sSW} 

\subsection{}
Starting with the moduli space $\cM_{g,n}$ of Riemann surfaces, the
term moduli space, or moduli for short, came to denote the orbifolds,
as well as more general spaces, that appear as answers to many
different classification problems.

Of particular interest to us in these notes will be the moduli spaces $\cM_{g,n}(X)$
where $X$ can be a smooth complex manifold, or a smooth complex algebraic
variety. It can even be a smooth symplectic manifold. These moduli spaces classify a Riemann
surface $C$ of genus $g$ with $n$ distinct marked points and
a map $f:C\to X$ of complex manifolds, or algebraic
varieties\footnote{If $X$ is a symplectic manifold, then the map $f$
  is required to be \emph{pseudoholomorphic}, which means it solves
  a generalization of the Cauchy-Riemann equations \eqref{eq:CR}.}. In
contrast to $\cM_{g,n}$, these are \emph{not} smooth
orbifolds. Their local charts look like a quotient of a singular space
by a finite group. This creates a whole new layer of technical issues
in their analysis, which will be blissfully ignored in these notes.

The spaces $\cM_{g,n}(X)$ are a tool for both formulating and answering
questions about algebraic curves in $X$. Such questions may be of
both very classical and very modern flavor. Back in 1849, Cayley and
Salmon corresponded about lines on a smooth cubic surface, that is, a smooth
surface in $\C\bP^3$ defined by an equation of degree 3 in
4 homogeneous coordinates. It was found out that every smooth cubic surface
contains exactly 27 lines. I do hope such numbers ignite the reader's
curiosity, as I don't know an elementary way to do
these computations. The reader can find two very different derivations
in \cite{3264, Hartshorne}. The argument presented in
Hartshorne is based on understanding the intrinsic geometry of a 
cubic surface and of the curves on it that become lines in the
ambient projective space. The argument in Eisenbud-Harris examines the
moduli space of lines\footnote{Also known as the Grassmann variety
  $\Gr(2,4)$} in $\C\bP^3$ and the equations that say that a line lies
on a given cubic surface. See also \cite{FT} for an accessible modern
exposition of Cayley's argument. 

Between 1849 and now, people came to realize that there are infinitely
many interesting questions about curves in $X$ of such and such degree
and genus and satisfying such and such geometric conditions,
(e.g.\ passing through some given points in $X$). A further influx of
interest and tools into such questions came from a very unexpected
direction --- supersymmetric string theory.

\subsection{}

The main character in string theory is the fundamental string that takes on the
role that a point particle has played throughout the physics
history\footnote{String theory and quantum field theory are not easy subjects, but to those
  readers who really want to learn more about them I recommend \cite{IAS,ClayMS}.}.
A closed string is akin to an elastic thread that can move
in space, split in two, or merge with another string. The
full history of these splits and mergers, from the infinite past to
the infinite future, forms a surface as in \eqref{eq:string}
\begin{equation}
  \label{eq:string}
  \raisebox{-1cm}{
    \includegraphics[height=70pt]{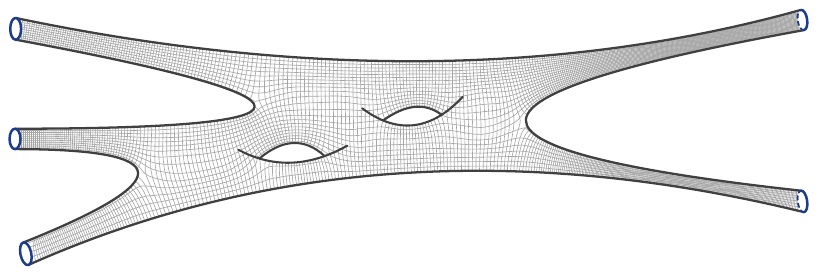}
}
\end{equation}
People
call it the worldsheet of the string. Adding a point for each infinite
end, this becomes an orientable surface of a certain genus (here, $g=2$),
and with some number of distinct marked points (here $n=5$).

The outside physical world, as seen by the string, is captured by \emph{some}
Quantum Field Theory taking place in two space-time dimensions of the string
worldsheet. The words \emph{field theory} mean that there are certain 
degrees of freedom assigned to every point of the worldsheet (such as
its position in the physical spacetime) and in \emph{quantum} theory all
these fields fluctuate. In superstring theory, this QFT is supersymmetric, which
means a certain match between the bosons and the fermions in its cast
of characters. Even without string theory, there are many reasons to
study QFTs in two and three space-time dimensions, not the least of which is that the world of our devices and materials is
increasingly becoming 2-dimensional. Supersymmetry makes for dramatic
cancellations in many field-theoretic computations and provides a link
with rich, beautiful,
and finite-dimensional mathematics.

There is an important additional feature required in string theory. 
The string is in motion and hence there is no preferred
fixed coordinate system on the string worldsheet. Even its topology,
which means the number of holes and marked points, is not fixed. In other
words, the 2d space time itself also fluctuates. This is what is
called the 2d quantum gravity.

Differential equations are our standard way to
describe natural phenomena and, in mathematical physics, they are
typically of second order, that is, they
contain two derivatives of the unknown function. For instance,
Newton's $F=ma$ determines the acceleration $a$, which is the second
derivative of position with respect to time. The classical vibration of a
string is described by the wave equation
$$
\left(\frac{\partial^2}{\partial t^2} - \frac{\partial^2}{\partial x^2}\right) u(x,t) = 0
$$
which contains two derivatives
in time and two derivatives in the coordinate $x$ along the string. If
time is made imaginary --- a very useful mathematical trick --- this
becomes the Laplace equation
$$
\left(\frac{\partial^2}{\partial x^2}+\frac{\partial^2}{\partial y^2}\right) u(x,y) =
0\,, 
$$
which describes, in linear approximation, all sorts of equilibrium phenomena in 2d. For example, this is the linear
approximation to the \emph{minimal surface} equation, which
characterizes graphs $z=u(x,y)$ that locally minimize their area in
$\R^3$, like a soap film spanning a given contour. 

A characteristic feature of a supersymmetric state is that it is
determined by a first order differential equation. For example, any holomorphic, that is, complex-differentiable, function $u$ of the complex
argument $z=x+iy$ satisfies the Cauchy-Riemann equations
\begin{equation}
\left(\frac{\partial}{\partial x}+i \frac{\partial}{\partial y}\right) u(x,y) =
0\,. \label{eq:CR}
\end{equation}
The factorization
\begin{equation}
  \label{eq:121}
  \frac{\partial^2}{\partial x^2}+\frac{\partial^2}{\partial y^2} =
  \left(\frac{\partial}{\partial x}-i \frac{\partial}{\partial y}\right) \left(\frac{\partial}{\partial x}+i \frac{\partial}{\partial y}\right)
\end{equation}
makes the real and the imaginary part of a holomorphic function $u$ each solve the Laplace
equation. For a nonlinear generalization, if a complex manifold $X$
has a K\"ahler metric then the image of any holomorphic map $f: C\to X$ is
a minimal surface in $X$. In this way, the moduli spaces
$\cM_{g,n}(X)$ are linked to the supersymmetric configurations in a string
theory in 
which $X$ parametrizes possible values of some bosonic fields living
on the string's worldsheet.

In a QFT, fields fluctuate and every possible configuration of them
makes, in principle, a contribution. In other
words, any QFT answer is, in absence of cancellation, an
infinite-dimensional integral. Supersymmetry provides the desired
cancellation and, formally, reduces the infinite-dimensional
integral to an infinite sum of finite-dimensional integrals over
supersymmetric field configurations. Indeed, 
each term in
\begin{equation}
  \label{eq:25}
  \cM_{g,n}(X) = \bigsqcup_{d} \cM_{g,n}(X,d)
\end{equation}
is finite-dimensional, where the $d$th term in the right-hand side of
\eqref{eq:25} stands for maps $f: C\to X$ of
degree $d$. Readers unfamiliar with the general notion of the degree
may think of the map $f$ as given by a tuple of polynomials $f_i(x)$ in one
variable, in which case $d=\max \deg f_i$.  

\subsection{}\label{s_virclass} 

Finite-dimensionality of $\cM_{g,n}(X,d)$ alone does not make the
relevant 
integrals well-defined and a lot of work is going
into putting them on firm mathematical foundations. Actually, both
the integrand and the domain of the integration require
work. The former has to do with what is known as \emph{virtual
  classes}
and,
already in his graduate work, John Pardon made very fundamental
contributions \cite{JP1} to setting up this machinery in the most general case.

The latter has to do with adding to $\cM_{g,n}(X,d)$ some points
at infinity, similarly to how we added the point at infinity to the curve
$E_\lambda$ in Section \ref{s_E_infinity}. The result should be
a \emph{compact} orbifold $\cMb_{g,n}(X,d)$. The meaning
of the word
\href{https://en.wikipedia.org/wiki/Compact_space}{compact}
is that every infinite sequence of points has
to have an accumulation point, a point to which some subsequence of
the original sequence converges. 

Consider, for instance, the
space $\cM_{1,0}(\bP^2,3)$. An open set of $\cM_{1,0}(\bP^2,3)$
may be described as smooth cubics $C\subset \bP^2$, the map $f:C\to \bP^2$ being the inclusion\footnote{what other points are there in $\cM_{1,0}(\bP^2,3)$?}.
However, as the equation of the cubic changes, it may become
a union of three lines
\begin{equation}
  \label{eq:65}
  \raisebox{-2cm}{\includegraphics[scale=0.6]{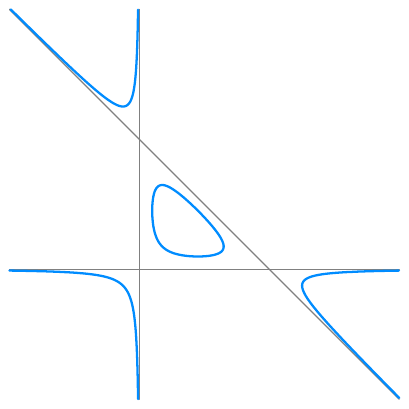}} \qquad
  xy(1-x-y) = c\,, \quad c\in \{\varepsilon, 0\} \,, 
\end{equation}
which is the kind of a cubic curve we already met in \eqref{eq:23}. 
This is no longer
smooth. It has points that look like a union $xy=0$ of two transverse
lines. Such a singularity is called a \emph{node} in algebraic
geometry. The curve \eqref{eq:23} is something we must include in
$\cMb_{1,0}(\bP^2,3)$, so we will allow curves $C$ with nodes in addition
to the smooth ones. Our earlier objection to the curve \eqref{eq:23}
was that it had an infinite group of projective automorphisms in
$\bP^2$, and therefore also an infinite group of automorphisms as an
abstract algebraic curve. But now we consider it together with a map 
$f$ into a fixed $\bP^2$, and we \emph{do not} identify $f$'s
related by any group action in their target. As a point of
$\cMb_{1,0}(\bP^2,3)$, a triple of distinct
lines has no automorphisms.

In general,
$\cMb_{g,n}(X,d)$ classifies nodal curves $C$ of genus $g$, with $n$
distinct marked points and a map $f:C\to X$ of degree $d$, subject to
the condition that this whole data has a finite automorphism group.
The reader may want to examine the content of the
space $\cMb_{1,0}(\bP^2,3)$ and, in particular, find out what happens
in it to the cuspidal\footnote{A cusp is a singularity of the
  form $y^2=x^3$. Its parametrization by $(x,y)=
  (t^2,t^3)$ does \emph{not} define an element of
  $\cMb_{1,0}(\bP^2,3)$ because the source of this parametrization is
a smooth curve of genus $0$, not $1$. }  cubics. It is a special case
of a famous theorem of Gromov \cite{Gromov85} that $\cMb_{g,n}(X,d)$
is compact for any compact $X$. In algebraic
geometry, people call $\cMb_{g,n}(X,d)$ Kontsevich's moduli space
of stable maps, see \cite{FP} for an accessible account. 

The reason we care about compactness is that the integrals we want to
compute have a topological meaning and enumerative interpretation
on a compact moduli space. It will be only a slight oversimplification
to say that they compute the number of complex curves in $X$ of
given degree and genus satisfying such and such geometric
conditions. Of course, such statements need many refinements before
they become mathematical truths, and one of these refinements must already be clear to the reader. When we count curves, that is, 
points of $\cMb_{g,n}(X,d)$, we should count fractional points with
fractional weight. That is, each solution contributes $1/|G|$, where
$G$ is its group of automorphisms. 

\subsection{}

Once the integration over $\cMb_{g,n}(X,d)$ is set up, we can
start generating and organizing the data. After \cite{KM94}, this is called 
\emph{Gromov-Witten theory}, in recognition of Gromov's and Witten's trailblazing
contributions. It must be said here that there is a difference in
how the word \emph{theory} is used in mathematics and physics. In
physics, it often denotes a framework in which \emph{some} answers,
often approximate, may be obtained computationally
and compared with an experiment. In particular, quantum field theories 
mentioned above, are like this. To be sure, people working in
QFT develop very powerful and sophisticated tools to approximate, or otherwise understand their infinite-dimensional
integrals. But they can speak of a theory as soon as an integral is
written down, before any answers are obtained or any conclusions
drawn.

Actually, some people in mathematics may also feel content with
just defining the integrals and calling it a theory. But those who
want to actually compute will quickly discover that these
computations are extremely hard and can essentially never be done directly, except in some very low degrees and genera.

Miraculously, however, the totality of this GW data forms a 
fascinating structure, exhibiting many deep and unexpected properties
--- many of which were anticipated by our colleagues in the physics
wing of the subject. To see these structures, one needs to put the
individual numbers into a generating function, that is, string
these numbers together as coefficients into a sum of an infinite series. 

Even for $X=\pt$, Witten's amazing insight \cite{WittenDM} was that, summing over all
genera and all possible numbers of marked points, one gets a solution of the KdV hierarchy
--- an integrable system of differential equations in infinitely many
variables. It has its origin in the theory of shallow water waves 
and was observed earlier in matrix
models of 2d quantum gravity \cite{BK90,DS90,GM90}\footnote{Many proofs of Witten's
  conjecture were proposed, starting with \cite{Kon}. For a textbook
  exposition, I recommend \cite{ACG:II}. The original papers \cite{KL,Mir,OP:matrix,Zvonkine} should
  also be accessible to anyone who can read \cite{ACG:II}.}. 
The case when $X$ is a complex curve
is even more directly related to the mathematics of integrable soliton
equations. A marvelous place to learn about that mathematics is the
book \cite{solitons}, while \cite{Cavalieri2018} offers a very accessible introduction into
how these structures appear in Gromov-Witten theory \cites{OP1,OP2,OP3}.

There is a general formula
\begin{equation}
  \label{eq:26}
  \textup{vir dim} \, \cMb_{g,n}(X,d) = (3 - \dim X) (g-1) + n +
  \int_d  c_1(X)  \,,
\end{equation}
for the virtual or expected (complex) dimension of the moduli space
$\cMb_{g,n}(X,d)$. In \eqref{eq:26}, we interpret the degree $d$ as a
class represented by $f(C)$ in the homology group $H_2(X,\Z)$ and
pair it with 1st Chern class of $X$. It is clear from this formula
that the GW theory of $X$ behaves very differently for
targets of dimension $<3$ and $>3$. The borderline, critical case
$\dim X =
3$ is distinguished by curves of all genera contributing equally to
any given enumerative problem. It will be our focus in Section \ref{s_GWDT}
below.

\section{Orbifolds}

\subsection{}
While John Pardon's initial interest in orbifolds was stimulated by the
needs of Gromov-Witten theory, this interest evolved into a
separate and logically independent thread of his research. It may be
a good plan for us also to spend more
time familiarizing ourselves with orbifolds  in these introductory
notes. 

Let's go back to the definition, by which orbifolds have local charts
of the form 
\begin{equation}
  \label{eq:9a}
  U \xrightarrow{\quad \phi \quad} \frac{\textup{open subset of $\R^n$}}{
    \textup{finite group $G$}} \,.
\end{equation}
The first question about this definition is: what shall we assume
beyond continuity about the group action on the charts and about the transition functions
between the charts? We will call an orbifold \emph{smooth} if the group
action and the transition functions are smooth, that is, infinitely
differentiable. Otherwise, we will talk about a \emph{topological}
orbifold. 

Pardon's theorem that will be discussed in Section \ref{s_enough} below \emph{does} apply to
topological orbifolds. The reader should be warned, however, that the
geometric intuition developed below for smooth orbifolds would fail
dramatically for their topological cousins.

For example, let $G$ in \eqref{eq:9a} be the simplest nontrivial group
$S(2) \cong \Z/2$. The interesting part in the quotient is formed by
fractional points, that is, by points fixed by the nontrivial element
$g\in G$. Let $x$ be such a point. If the action of $g$ is smooth, then
one can find coordinates around $x$ in which
$$
g\cdot (x_1,\dots,x_k,x_{k+1},\dots,x_n) =
(-x_1,\dots,-x_k,x_{k+1},\dots,x_n)\,. 
$$
Thus $g$-fixed points form a smooth submanifold defined by
$\{x_1=\dots=x_k =0\}$ in these coordinates, and it will remain a
smooth submanifold in any other coordinates.

However, if the action of $g$ is only assumed to be continuous then
its fixed locus may look really wild. For example, in 1952 Bing \cite{Bing52} published
an example of $S(2)$-action on the 3-dimensional sphere $S^3$ for
which the fixed locus is the very peculiar 
\href{https://en.wikipedia.org/wiki/Alexander_horned_sphere}{Alexander
  horned sphere}, a certain fractal embedding of $S^2$ in
$\R^3$. Talking about it here would certainly make for a very interesting
detour, especially since John Pardon proved in \cite{JP2} that any
continuous finite
group action on a smooth 3-manifold can be uniformly approximated
by smooth actions of the same group\footnote{This property fails for
  smooth manifolds of dimension 4 and higher.}.  The precise
statement of Pardon's theorem is\footnote{Here and below we quote the
  theorems as stated in the most recent arXiv version of the
  papers. I think it is good to see the actual statements of the
  theorems, even though they may refer to objects or notions that
  were not included in our popular narrative.}
\begin{Theorem}[Pardon \cite{JP2}, Theorem 1.1]
  Every continuous action $\varphi\colon G\curvearrowright M$ of a finite group
  on a smooth three-manifold is a uniform limit of smooth actions
  $\tilde\varphi\colon G\curvearrowright M$. If $\varphi$ is smooth over
  $\mathrm{Nbd}\,K$ for $K\subseteq M$ closed and $\varphi(G)$-invariant,
  then we may take $\tilde\varphi=\varphi$ over $\mathrm{Nbd}\,K$.
\end{Theorem}
\noindent 
The really hard part here is that the group relations are preserved by
smoothing. 

We, however, opt for suggesting the introduction to \cite{JP2} for more
on the history of this problem, 
popular accounts like \cite{FT} to those who want to learn about
the Alexander horned sphere, and turn our attention to smooth orbifolds instead.

\subsection{}
Smooth orbifolds were introduced by Ichiro Satake in the 1950s under the
name of V-manifolds \cite{Satake56}. Satake extended the apparatus of
differential geometry to them, including curvature, the Gauss-Bonnet formula \cite{Satake57}, etc.

Orbifolds played a key role in Thurston's vision of the
3-dimensional geometry and their new name, and broader definition,
date back to Thurston's work in the late 1970s.
Thurston writes: \emph{This terminology should not be blamed on me. It was obtained by a democratic process in my
course of 1976-77. An orbifold is something with many folds; unfortunately, the word “manifold”
already has a different definition. I tried “foldamani,” which was quickly displaced by the suggestion
of “manifolded.” After two months of patiently saying “no, not a
manifold, a manifoldead,” we held
a vote and ``orbifold'' won},  see his notes on
\href{https://people.math.osu.edu/davis.12/courses/8800/Thurston13.pdf}{The
  Geometry and Topology of Three-Manifolds} \cite{Thurston}. 

\subsection{}
Let $x$ be a point of a smooth orbifold in the domain of a coordinate
chart like \eqref{eq:9a}. Shrinking the chart $U$ to contain just one 
element of the orbit of $x$, we may assume $G=G_x$. Let $(x_1,\dots,x_n)$ be
the coordinates centered at $x$, that is, let the origin $(0,\dots,0)$
of this
coordinate system be fixed by $G$. In these coordinates, we have
\begin{equation}
  \label{eq:27}
  g \left( \left[
      \begin{matrix}
        x_1\\
        \vdots\\
        x_n
      \end{matrix}
    \right]
  \right) = 
  \left[
      \begin{matrix}
        & \vdots \\
        \hdots & \frac{\partial g_i}{\partial x_j} & \hdots \\
        & \vdots
      \end{matrix} 
    \right] \, \left[
      \begin{matrix}
        x_1\\
        \vdots\\
        x_n
      \end{matrix}
    \right] + \textup{term of degree $\ge 2$} \,, 
\end{equation}
where we have a product of a matrix and a vector. People
call the square matrix of partial derivatives in \eqref{eq:27}
the action of $g$ on the \emph{tangent space} to the point $x$.

It is
a basic result in differential geometry that, by a further change of
coordinates, terms of degree $\ge 2$ in \eqref{eq:27} may be eliminated \cite{Bochner45}\footnote{The usual proof uses a
  $G$-invariant Riemannian metric, which can be produced by averaging some
  Riemannian metric over $G$. This invariant metric may be chosen to
  have the form \eqref{eq:28} in the tangent space to $x$.}. Thus locally a smooth orbifold
looks like a quotient of $\R^n$ by a finite group $G$ of matrices.
Further, these matrices can be chosen to preserve the Euclidean length
of the vector 
\begin{equation}
  \label{eq:28}
  \|x\|^2 = \sum x_i^2 \,, 
\end{equation}
and thus be combinations of rotations and reflections, like in our
earlier discussion of classification of triangles. We recall from
Section \ref{s_names_groups} that the group of rotations of
$\R^n$ is denoted by $SO(n,\R)$, while the larger group $O(n,\R)$
also allows all reflections\footnote{The reflection about the origin in
  $\R^2$ is the same as rotation by $\pi$, and so reflections flipping
  the sign of an
  even number of coordinates are already in $SO(n,\R)$.}.  

\subsection{}\label{s_Rep}

The local
structure of smooth $n$-dimensional orbifolds is thus captured by a group
homomorphism\footnote{That is, a map of groups, see Section
  \ref{s_morph} and Appendix \ref{A4}.}
\begin{equation}
  \label{eq:29}
\rho: G \to O(n, \R)\,. 
\end{equation}
Traditionally, such a homomorphism is called a
\emph{representation} of $G$. Indeed, it represents elements of $G$ by
matrices. If $\rho$ lands into the subgroup  $SO(n,\R)$ then $G$ 
preserves the orientation of $\R^n$. Such orbifolds are called
locally orientable.

There is a simple operation on representations \eqref{eq:29} called
\emph{direct sum} and denoted $\rho_1 \oplus \rho_2$. What it does
is the following. If $\rho=\rho_1 \oplus \rho_2$ then, in some basis, 
\[
  \rho(g) = \textup{a block-diagonal matrix}
  \begin{bmatrix}
    \rho_1(g) & 0 \\
    0 & \rho_2(g) 
  \end{bmatrix} \,. 
\] 
Any representation breaks uniquely into a direct sum of irreducible
representations, that is, representations that are not direct sum of
representations of smaller dimension. Thus, the classification
of all possible $\rho$ in \eqref{eq:29} is largely reduced to the groups that
act irreducibly.

\subsection{}

Beware that the representation $\rho$ may have a \emph{kernel}, that is, there could be a
subgroup $K \subset G$ that does not reveal itself by acting on
coordinates. Such orbifolds are called \emph{ineffective}, and we have
already met one in Section \ref{s_lattices}.

In principle, one can be systematic about classifying all possible
representations $\rho$. Classification of all finite groups is a
monumental achievement of the mathematics of the 20th century and the
study of finite groups goes hand-in-hand with the
classification of their representations. It is hard to imagine, however, that
approaching orbifolds from this angle would shed a lot of light on
their geometry\footnote{In the classification of finite groups and
  their representations, the emphasis is always on the finite simple
  groups, the classification of which is that monumental result 
  mentioned above. But highly nontrivial groups may be built even
  as iterated extensions of the cyclic group $\Z/2$, and figuring out
  their representations concretely drowns in inductive complexity.}.

For small $n$, on the other hand, there is a good understanding of all
possible subgroups of $O(n,\R)$, from which we can work out what 
smooth orbifolds of small dimension look like locally. As a start,
we may note that $O(1,\R) = \{\pm 1\} \cong S(2)$ is by itself a finite
group. 

\subsection{}

Irreducible subgroups of $O(2,\R)$ go hand-in-hand with regular
$m$-gons in the plane, which means an equilateral triangle, square,
and a regular pentagon for $m=3,4,5$.
\begin{equation}
\raisebox{-1.7cm}{\begin{tikzpicture}[
  polygon/.style={draw=black,thick,fill=green!3},
  axis/.style={blue,dashed,thin}
]
\begin{scope}[xshift=0cm]
  \draw[polygon] (90:1.25) -- (210:1.25) -- (330:1.25) -- cycle;
  \foreach \a in {90,210,330}
    \draw[axis] (\a:1.50) -- ({\a+180}:1.05);
\end{scope}
\begin{scope}[xshift=3.8cm]
  \draw[polygon] (-1,-1) rectangle (1,1);
  \foreach \a in {0,45,90,135}
    \draw[axis] (\a:1.65) -- ({\a+180}:1.65);
\end{scope}
\begin{scope}[xshift=7.6cm]
  \draw[polygon] (90:1.25) -- (162:1.25) -- (234:1.25)
    -- (306:1.25) -- (378:1.25) -- cycle;
  \foreach \a in {90,162,234,306,378}
    \draw[axis] (\a:1.50) -- ({\a+180}:1.50);
\end{scope}
\end{tikzpicture}}\label{eq:31}
\end{equation}
The full group of symmetries of a regular $m$-gon is denoted $D_m$ and
called the dihedral group. It contains reflections in $m$ different
axes of symmetry, as well as rotations by $2\pi k/m$,
where $k \in \Z/m$. Both $D_m$ and its subgroup $C_m\cong \Z/m$ of rotations act
irreducibly. Perhaps the reader should do the easy check that   there are no other irreducible
subgroups?

For $m=3$, we have $D_3\cong S(3)$ and the corresponding orbifolds
$\R^2/D_3$ and $\R^2/C_3$ are
precisely the orbifolds we met in Figure \eqref{e:quo} in our classification
of triangles. For general $m$, the picture is very similar.
\begin{equation}
  \raisebox{-1.8cm} {
    \begin{tikzpicture}
      [
      axis/.style={blue,dashed,thin}
      ]
      \fill[fill=green!10] (234:0)--(234+180:1.50) --
      (378:1.50)--cycle;
      \draw[draw=black, thin] (90:1.25) --
      (162:1.25) -- (234:1.25) -- (306:1.25) -- (378:1.25) -- cycle;
      \foreach \a in {90,162,306} \draw[axis] (\a:1.50) --
      ({\a+180}:1.50); \foreach \a in {234,378} \draw[draw=black,very
      thick] (\a:1.50) -- ({\a+180}:1.50); \node[above] at
      (234+180:1.50) {$s_2$}; \node[right] at (378:1.50) {$s_1$};
    \end{tikzpicture}
 }
\label{eq:31b}
\end{equation}
The group
$D_m$ falls into a very special category of groups \emph{generated by
  reflections}. Indeed, if we compose the reflections $s_1$ and $s_2$ in two adjacent
axes of symmetry then the result is a rotation by $2\pi/m$. From which
it must be clear that all possible symmetries can be written as
$s_1 s_2 s_1 \cdots$ or $s_2 s_1 s_2 \cdots$. In fact, such words in
the generators $s_i$ can be matched one-to-one to all possible wedges
formed by the reflection axes in \eqref{eq:31}. The $D_m$-orbit of
every point of $\R^2$ contains a unique point in the shaded wedge in
Figure \eqref{eq:31b}. We conclude that
\begin{equation}
  \label{eq:33}
  \R^2/D_m = \raisebox{-1cm} {
    \begin{tikzpicture}
      \fill[fill=green!10] (234:0)--(234+180:1.50) --
      (378:1.50)--cycle;
      \draw[draw=black,very
      thick] (234+180:1.50) --(234:0)--(378:1.50); 
      \node[above] at
      (234+180:1.50) {$\frac 12$}; \node[right] at (378:1.50)
      {$\frac12$};
      \node[below left] at (45:0.2)  {$\frac1{D_m}$};
    \end{tikzpicture} 
 }
\end{equation}
In words, \eqref{eq:33} is a wedge between two lines of half-points,
with a point of the form $\frac{1}{D_m}$ at the vertex of the wedge.
Similarly
\begin{equation}
  \label{eq:34}
  \R^2/C_m = \textup{cone with a $\frac{1}{C_m}$ point at the vertex}
  \,. 
\end{equation}
The total angle at the vertex of the cone \eqref{eq:34}
is $2\pi/m$.

Globally, a smooth effective 2-dimensional orbifold may be pictured
something like this
\begin{equation}
  \label{eq:78}
  \raisebox{-2cm}{\begin{tikzpicture}
      \node  at (0,0) {\includegraphics[height=100pt]{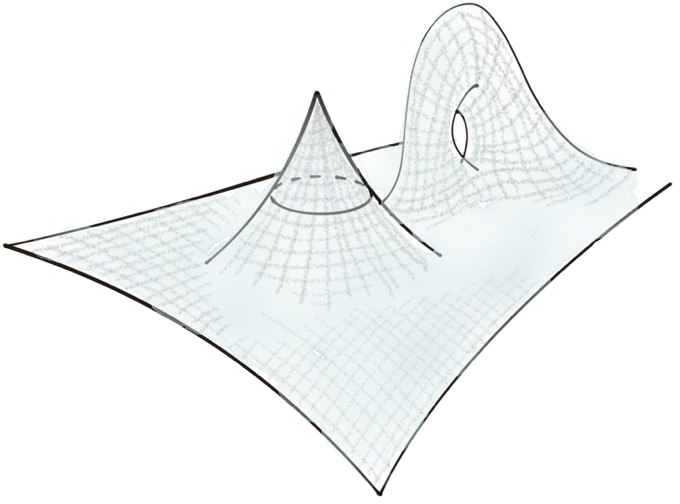}};
      \node (A) at (-2.4,0) {};
      \node (B) at (0.2,-1.7) {};
      \node (C) at (-0.2,1.08) {};
      \draw[->] (-4,0.5) to [bend right=25] (A);
      \node[above] at (-4,0.5) {$1/D_4$};
      \draw[->] (-2,-1.2) to [bend right=20] (B);
      \node[above] at (-2,-1.2) {$1/D_3$};
      \node[above] at (-2,0.5) {$1/C_3$};
      \draw[->] (-1.5,1) to [bend left=20] (C);
      \node (D) at (1,-0.7) {};
      \draw[->] (2,-0.7)--(D);
      \node[right] at (2,-0.7) {$1/O(1,\R)$}; 
  \end{tikzpicture}
  }
\end{equation}

\subsection{}

In dimension 3, finite subgroups of $O(3,\R)$ are again related to
regular polytopes --- the Platonic solids. Here are the tetrahedron,
the  cube, and the icosahedron. 
\begin{equation}
\raisebox{-1.2cm}{ 
\begin{tikzpicture}
\node[inner sep=0pt] at (0,0) {
\begin{tikzpicture}[x=1cm,y=1cm,line cap=round,line join=round,
  visible/.style={draw=black,line width=.65pt},
  hidden/.style={draw=black!55,line width=.45pt,dash pattern=on 2pt off 2pt}]
\coordinate (v0) at (-0.00000,-1.27500);
\coordinate (v1) at (1.32621,-0.51616);
\coordinate (v2) at (-1.32621,-0.51616);
\coordinate (v3) at (-0.00000,1.27500);
\draw[hidden] (v1)--(v2);
\draw[visible] (v0)--(v1) (v0)--(v2) (v0)--(v3) (v1)--(v3) (v2)--(v3);
\end{tikzpicture}
};
\node[inner sep=0pt] at (3.8,0) {
\begin{tikzpicture}[x=1cm,y=1cm,line cap=round,line join=round,
  visible/.style={draw=black,line width=.65pt},
  hidden/.style={draw=black!55,line width=.45pt,dash pattern=on 2pt off 2pt}]
\coordinate (v0) at (0.26519,-0.19870);
\coordinate (v1) at (0.26519,1.27500);
\coordinate (v2) at (1.14917,-0.86104);
\coordinate (v3) at (1.14917,0.61266);
\coordinate (v4) at (-1.14917,-0.61266);
\coordinate (v5) at (-1.14917,0.86104);
\coordinate (v6) at (-0.26519,-1.27500);
\coordinate (v7) at (-0.26519,0.19870);
\draw[hidden] (v0)--(v1) (v0)--(v2) (v0)--(v4);
\draw[visible] (v1)--(v3) (v1)--(v5) (v2)--(v3) (v2)--(v6) (v3)--(v7) (v4)--(v5) (v4)--(v6) (v5)--(v7) (v6)--(v7);
\end{tikzpicture}
};
\node[inner sep=0pt] at (7.6,0) {
\begin{tikzpicture}[x=1cm,y=1cm,line cap=round,line join=round,
  visible/.style={draw=black,line width=.65pt},
  hidden/.style={draw=black!55,line width=.45pt,dash pattern=on 2pt off 2pt}]
\coordinate (v0) at (0.00000,-1.27500);
\coordinate (v1) at (0.00000,0.45616);
\coordinate (v2) at (0.00000,-0.45616);
\coordinate (v3) at (0.00000,1.27500);
\coordinate (v4) at (-0.67365,-0.66246);
\coordinate (v5) at (-0.67365,0.66246);
\coordinate (v6) at (0.67365,-0.66246);
\coordinate (v7) at (0.67365,0.66246);
\coordinate (v8) at (-1.08999,-0.53496);
\coordinate (v9) at (1.08999,-0.53496);
\coordinate (v10) at (-1.08999,0.53496);
\coordinate (v11) at (1.08999,0.53496);
\draw[hidden] (v0)--(v2) (v2)--(v5) (v2)--(v7) (v2)--(v8) (v2)--(v9) (v3)--(v5) (v3)--(v7) (v5)--(v7) (v5)--(v8) (v5)--(v10) (v7)--(v9) (v7)--(v11);
\draw[visible] (v0)--(v4) (v0)--(v6) (v0)--(v8) (v0)--(v9) (v1)--(v3) (v1)--(v4) (v1)--(v6) (v1)--(v10) (v1)--(v11) (v3)--(v10) (v3)--(v11) (v4)--(v6) (v4)--(v8) (v4)--(v10) (v6)--(v9) (v6)--(v11) (v8)--(v10) (v9)--(v11);
\end{tikzpicture}
};
\end{tikzpicture}\label{eq:32}
}
\end{equation}
The reader may recall that there are two further Platonic solids ---
the octahedron and the dodecahedron. This is true, but the octahedron
shares its symmetry group with the cube, and the same is true for the 
dodecahedron and icosahedron\footnote{These pairs of Platonic solids
  are \href{https://en.wikipedia.org/wiki/Dual_polyhedron}{dual},
  while the tetrahedron is its own dual.}. 

For the tetrahedron,
its full group of symmetries $G_{\tetrahedron}$ is isomorphic to the symmetric group
$S(4)$. This is because 
an arbitrary symmetry is uniquely characterized by how it permutes
the vertices. The subgroup
\[
A(4) = G_{\tetrahedron} \cap SO(3,\R) = \{\textup{even permutations in
  $S(4)$}\}\,,
\]
which is called the \emph{alternating} group, also acts irreducibly.
See Appendix \ref{A4} for an explanation of even and odd permutations. 

For the cube,
its full group of symmetries $G_{\whitecube}$ is again related to
the symmetric group $S(4)$, now via its action on the 4 diagonals of
the cube 
\[ 
  \begin{tikzpicture}
    [
  x={(0.94cm,0.17cm)},
  y={(-0.34cm,0.47cm)},
  z={(0cm,0.87cm)},
  scale=2.2
]
  \coordinate (A) at (0,0,0);
  \coordinate (B) at (1,0,0);
  \coordinate (C) at (1,1,0);
  \coordinate (D) at (0,1,0);
  \coordinate (E) at (0,0,1);
  \coordinate (F) at (1,0,1);
  \coordinate (G) at (1,1,1);
  \coordinate (H) at (0,1,1);

  \draw[gray, thin]
    (A)--(B)--(C)--(D)--cycle
    (E)--(F)--(G)--(H)--cycle
    (A)--(E) (B)--(F) (C)--(G) (D)--(H);

  \draw[blue!70!green!30!black, thick]   (A)--(G);
  \draw[draw={rgb,255:red,0;green,255;blue,200}, thick]    (B)--(H);
  \draw[green!50!black, thick]  (C)--(E);
  \draw[draw={rgb,255:red,0;green,150;blue,255},thick] (D)--(F);

  \foreach \v in {A,B,C,D,E,F,G,H}
    \fill[gray!70!black] (\v) circle[radius=0.7pt];
  \end{tikzpicture}
\]
The only symmetry that leaves all the diagonals in place is the
central symmetry $x\mapsto
-x$ and, as a result we have
\begin{equation}
  \label{eq:30}
   G_{\whitecube} \cong S(4) \times \Z/2
 \end{equation}
 where the $\Z/2$ factor is generated by the central symmetry. The
 $S(4)$-factor in \eqref{eq:30} preserves a tetrahedron that can be
 inscribed into a cube as follows
 \begin{equation}
   \label{eq:35}
   \raisebox{-1.8cm}{\begin{tikzpicture}
 [
  x={(1cm,-0.35cm)},
  y={(0.75cm,0.55cm)},
  z={(0cm,1cm)},
  scale=2
]
  \coordinate (A) at (0,0,0);
  \coordinate (B) at (1,0,0);
  \coordinate (C) at (1,1,0);
  \coordinate (D) at (0,1,0);
  \coordinate (E) at (0,0,1);
  \coordinate (F) at (1,0,1);
  \coordinate (G) at (1,1,1);
  \coordinate (H) at (0,1,1);

  \fill[green!12] (A)--(C)--(F)--cycle;
  \fill[green!20] (A)--(F)--(H)--cycle;
  \fill[green!8]  (C)--(F)--(H)--cycle;

  \draw[gray, thin]
    (A)--(B)--(C)--(D)--cycle
    (E)--(F)--(G)--(H)--cycle
    (A)--(E) (B)--(F) (C)--(G) (D)--(H);

    \draw[black, thick]
    (A)--(C)--(F)--cycle
    (A)--(H) (C)--(H) (F)--(H);
  \foreach \v in {A,C,F,H}
  \fill[black] (\v) circle[radius=0.7pt];
\end{tikzpicture}}
 \end{equation}
 The icosahedron is also a centrally-symmetric body and hence has a $\Z/2$-factor in its symmetry group. It should be an interesting
 exercise for the reader to check that
 \begin{equation}
   \label{eq:36}
   G_{\ico} \cong A(5) \times \Z/2 \,, 
 \end{equation}
but to visualize the orbifold $\R^3/G_{\ico}$ it may be better to use the
fact that this group, as well as the groups $G_{\tetrahedron}$ and
$G_{\whitecube}$ are again generated by reflections.

\subsection{}

Each facet
of a Platonic solid, like the top facet of the cube in \eqref{eq:37} 
  \begin{equation}
  \raisebox{-2cm}{\begin{tikzpicture}
    [
  x={(0.94cm,0.17cm)},
  y={(-0.34cm,0.47cm)},
  z={(0cm,0.87cm)},
  scale=2.2
]
  \coordinate (A) at (0,0,0);
  \coordinate (B) at (1,0,0);
  \coordinate (C) at (1,1,0);
  \coordinate (D) at (0,1,0);
  \coordinate (E) at (0,0,1);
  \coordinate (F) at (1,0,1);
  \coordinate (G) at (1,1,1);
  \coordinate (H) at (0,1,1);
  \coordinate (I) at (0.5,0.5,1);
  \coordinate (J) at (0,0.5,1);
   \coordinate (O) at (0.5,0.5,0.5);
  \draw[gray, thin]
    (A)--(B)--(C)--(D)--cycle
    (E)--(F)--(G)--(H)--cycle
    (A)--(E) (B)--(F) (C)--(G) (D)--(H);
\fill[green!10]
(E)--(I)--(J)--cycle;
\draw[black, thick]
(E)--(I)--(J)--cycle
(E)--(O)--(I);
\draw[thin,dashed]
(J)--(O);
\node[right] at (O) {$0$}; 


  \end{tikzpicture}}\label{eq:37}
\end{equation}
is a regular $m$-gon for some $m$. Take the triangle formed by two
adjacent axes of symmetry of this $m$-gon and the boundary of the
facet, like in \eqref{eq:37}. The reflections $s_1, s_2, s_3$ in the
planes that pass through the origin and the sides of this triangle
preserve the solid and generate its group of symmetries.

Let $G\subset O(3,\R)$ be \emph{some}, not yet specified, finite
subgroup generated by three reflections $s_1,s_2,s_3$. Denote the angle
between the $i$th and $j$th reflection hyperplane by $\pi/m_{ij}$, where,
for now, 
$m_{ij}\in [2,\infty)$. It is easier to see those angles in the spherical
triangle cut out by the hyperplanes, as in \eqref{eq:38}.
\begin{equation}
\raisebox{-3cm} {
\begin{tikzpicture}[
  x={(-0.70710678cm,-0.40824829cm)},
  y={(0.70710678cm,-0.40824829cm)},
  z={(0cm,0.81649658cm)},
  edge/.style={black,thick},
  ray/.style={black,thick},
  line join=round, line cap=round
]
\pgfmathsetmacro{\R}{3}
\pgfmathsetmacro{\a}{acos(cos(36)/sin(60))}
\pgfmathsetmacro{\b}{acos(cos(60)/sin(36))}
\pgfmathsetmacro{\Ax}{sin(\b)}
\pgfmathsetmacro{\Az}{cos(\b)}
\pgfmathsetmacro{\By}{sin(\a)}
\pgfmathsetmacro{\Bz}{cos(\a)}
\tikzset{declare function={
  normAB(\t)=sqrt(((1-\t)*\Ax)^2+(\t*\By)^2+
                   ((1-\t)*\Az+\t*\Bz)^2);
}}
\coordinate (O) at (0,0,0);
\coordinate (A) at ({\R*\Ax},0,{\R*\Az});
\coordinate (B) at (0,{\R*\By},{\R*\Bz});
\coordinate (C) at (0,0,\R);
\begin{scope}[x={(1cm,0cm)},y={(0cm,1cm)}]
  \draw[black,thin] (\R,0)
    arc[start angle=0,end angle=180,radius=\R cm];
\end{scope}
\draw[black,dashed,thin]
  plot[domain=135:315,samples=81,variable=\t]
    ({\R*cos(\t)},{\R*sin(\t)},0);
\draw[black,thin]
  plot[domain=-45:135,samples=81,variable=\t]
    ({\R*cos(\t)},{\R*sin(\t)},0);
\fill[green!15] (O) -- (A)
  -- plot[domain=\b:0,samples=61,variable=\t]
    ({\R*sin(\t)},0,{\R*cos(\t)})
  -- plot[domain=0:\a,samples=61,variable=\t]
    (0,{\R*sin(\t)},{\R*cos(\t)})
  -- (O) -- cycle;
\pgfmathsetmacro{\tMid}{\Ax/(\Ax+\By)}
\coordinate (D) at
  ({\R*(1-\tMid)*\Ax/normAB(\tMid)},
   {\R*\tMid*\By/normAB(\tMid)},
   {\R*((1-\tMid)*\Az+\tMid*\Bz)/normAB(\tMid)});
\draw[ray,dashed] (O) -- (D);
\draw[ray] (A) -- (O) -- (B);
\draw[edge] plot[domain=0:\b,samples=41,variable=\t]
  ({\R*sin(\t)},0,{\R*cos(\t)});
\draw[edge] plot[domain=0:\a,samples=41,variable=\t]
  (0,{\R*sin(\t)},{\R*cos(\t)});
\draw[edge] plot[domain=0:1,samples=61,variable=\t]
  ({\R*(1-\t)*\Ax/normAB(\t)},
   {\R*\t*\By/normAB(\t)},
   {\R*((1-\t)*\Az+\t*\Bz)/normAB(\t)});
\node[fill=white, below left=0pt, inner sep=1pt] at (A) {  $\pi/m_{12}$};
\node[above right=1pt,inner sep=0pt] at (B) {$\pi/m_{13}$};
\node[above=2pt,inner sep=0pt] at (C) {$\pi/m_{23}$};
\fill (O) circle[radius=1.3pt];
\node[below=4pt] at (O) {$0$};
\end{tikzpicture}
}
\label{eq:38}
\end{equation}
The product $s_i s_j$ is a rotation by $2\pi/m_{ij}$. Therefore, if
this is a minimal rotation in a cyclic group of rotations, we must have $m_{ij} \in \Z$. On
the other hand, for a spherical triangle $\triangle$ in a sphere of
radius 1 we have
\begin{equation}
  \label{eq:39}
  \textup{Area}(\triangle) = \sum \frac{\pi}{m_{ij}} - \pi > 0 \,. 
\end{equation}
Recall that the elements of the group $D_m$, generated by $s_1$ and $s_2$ in
\eqref{eq:31b} were in a natural one-to-one correspondence with
the wedges between reflection axes in \eqref{eq:31}. Similarly, the
elements of $G$ are in a one-to-one correspondence with the
three-sided cones obtained by reflecting the cone \eqref{eq:38} in its
sides. Comparing \eqref{eq:39} with the area $4\pi$ of the whole
sphere, we conclude
\begin{equation}
  \label{eq:40}
  |G| = \frac{4}{\frac1{m_{12}} + \frac1{m_{13}} + \frac1{m_{23}} -1}
  \,. 
\end{equation}
For which triples of integers $m_{ij} \ge 2$ is this number finite and positive?
Solutions of the form $(2,2,m)$ lead to reducible groups. The
remaining cases are those already known to us
\begin{equation}
  \label{eq:41}
  \begin{tabular}{c|c|c}
    solid & $(m_{12},m_{13},m_{23}) $ & |G| \\
    \hline
    $\tetrahedron$  & $(2,3,3)$&  $24$\\
    $\whitecube$  & $(2,3,4)$ &  $48$ \\
    $\ico$  & $(2,3,5)$ &  $120$
  \end{tabular}
\end{equation}
A very similar argument leads to a classification of finite groups $W$
generated by reflections\footnote{When one speaks about groups
  generated by reflections one always means groups generated by
  reflections in subspaces of codimension $1$.} in all dimensions \cite{Coxeter34}. They turn out to be very rare and
sparse among finite subgroups of $O(n,\R)$, contrary to how they
dominate small dimensions.

The corresponding orbifolds $\R^n/W$ all look similar. They look like
simplicial 
cones, and the stabilizer of each point $x$ is a smaller reflection group
--- the group generated by reflections in the hyperplanes
that contain $x$. The group $W$ has a subgroup $W_+\subset SO(n,\R)$ formed by
products of an even number of reflections. To picture $\R^n/W_+$, 
take the cone in \eqref{eq:38}, take its reflection by $s_1$, glue two sides by
the reflection $s_1$, and glue the remaining pairs of sides by the rotations
$s_1 s_i$. In particular, forgetting the orbifold structure, we have
\begin{equation}
  \label{eq:42}
  S^{n-1} / W_+  \xrightarrow{\quad \textup{forget orbifold}\quad}  \textup{double
    of a simplex} = S^{n-1} 
\end{equation}
and forming the cone over this we get
\begin{equation}
  \label{eq:42b}
  \R^n / W_+  \xrightarrow{\quad \textup{forget orbifold}\quad}  \R^n
  \,. 
\end{equation}
Thus, in dimension $\le 3$, locally orientable orbifolds are topological
manifolds once we forget the orbifold structure. That is, locally they
are homeomorphic to $\R^n$. To see that, in general, this fails we must go
to $\R^4$.

\subsection{}
To see \eqref{eq:42} fail outside of reflection groups we don't need
to look far. Take the group $G = \{\pm 1\} \subset SO(4,\R)$, that is
the group of order $2$ generated by the central symmetry of $\R^4$.
We claim that
\begin{equation}
  \label{eq:44}
  S^3 / \{\pm 1\} = \R\bP^3\,, 
\end{equation}
where $\R\bP^3$ is the real projective space --- a cousin twice
removed of the complex projective plane $\C\bP^2$ we discussed in
Section \ref{s_E_infinity}. It is described by 4 homogeneous
coordinates $[x_0:x_1:x_2:x_3]$, which are now real numbers, up
to proportionality
\[
[x_0:x_1:x_2:x_3] \sim [t x_0: t x_1: t x_2:t x_3]\,, \quad t\in \R
\setminus \{0\}
\] 
We can normalize the coordinates so that  $\sum x_i^2=1$ and then the only remaining
proportionality is $t=\pm 1$, which is exactly what the quotient
\eqref{eq:44} does. It should be fun for the reader to check that
$\R\bP^3\not \cong S^3$, and hence $\R^4/\{\pm 1\} \not \cong \R^4$
even forgetting the orbifold structure.

\subsection{}
Curiously, as a manifold,  the group $SO(3,\R)$ is diffeomorphic to
$\R\bP^3$ and the relation \eqref{eq:44} may be upgraded to
\begin{equation}
  \label{eq:45}
  SO(3,\R) = SU(2)/\{\pm 1\} \,, 
\end{equation}
where $SU(2)$ is the group of $2\times 2$ unitary matrices with
determinant $1$ and $\{\pm 1\}$ is its subgroup of scalar matrices.
The reader will have fun checking that $SU(2) \cong S^3$ by finding
an explicit parametrization of all matrices in question. To get the
quotient \eqref{eq:45}, we may consider the action of $SU(2)$ on
$\R^3$ realized as the space of $2\times 2$ Hermitian matrices with
trace zero
\begin{equation}
  \label{eq:46}
  X \xrightarrow{\quad g \quad} g X g^{-1} \,, \quad X =
  \begin{bmatrix}
    x_1 & x_2 + ix_3 \\
    x_2 - ix_3& -x_1
  \end{bmatrix} \,. 
\end{equation}
This action preserves
\begin{equation}
  \label{eq:47}
  \det X = - \sum x_i^2 
\end{equation}
and hence defines a rotation of $\R^3$. This rotation is trivial if and only if $g X = X
g$ for all Hermitian matrices $X$. This easily implies it is trivial
only for $g=\pm 1$, proving an embedding $SU(2)/\{\pm 1\}
\hookrightarrow SO(3,\R)$. These, however, are compact manifolds of the
same dimension, which finishes the argument.

The equality \eqref{eq:45} is the key to classifying all finite
subgroups of $SO(4,\R)$, and this goes as follows. Since $SU(2)$ is a
group,  we can consider the operations of left \emph{and} right multiplication
by its elements. Each of those defines a rotation of $SU(2) = S^3$. A
rotation of $S^3$ is the same as a rotation of $\R^4$, whence a map
\footnote{To connect this map to the supersymmetry discussion from
  Section \ref{sSW}, consider the tangent space to $SO(4)$ at the
  identity of the group. It is called the Lie algebra of $SO(4)$ and
  is formed by skew-symmetric
  $4\times 4$ matrices. Under \eqref{eq:48} these break up into a
  direct sum of two copies of $3\times 3$  skew-symmetric  matrices.
  This decomposition is tied to the fact that instantons
  (4-dimensional connections solving 1st order anti-self-duality
  equations) are minimizers of the Yang-Mills action in 4d (which
  gives a 2nd order differential equation for its critical
  points). This is another example of supersymmetric configurations
  being described by 1st order equations. Because of
  this parallel, you may hear the elements of $\cMb_{g,n}(X)$ called
  string theory instantons. \label{instantons}}
\begin{equation}
  \label{eq:48}
  SU(2) \times SU(2) \to SO(4,\R) 
\end{equation}
Again, one easily checks that $(-1,-1)$ is the only nontrivial element
in the kernel
of \eqref{eq:48}, and that \eqref{eq:48} is a map of compact manifolds of the
same dimension. Via \eqref{eq:45}  and \eqref{eq:48}, one can convert
the knowledge of finite subgroups of $SO(3,\R)$ into information
about  finite subgroups of $SO(4,\R)$. This transfer, however, is
not mundane. For instance, in $\R^4$ there is an exceptional regular
polytope --- the
\href{https://en.wikipedia.org/wiki/120-cell}{120-cell}.

\subsection{}

To reiterate, the main new feature in dimension $4$ is that, even
forgetting the orbifold structure and requiring local orientability,
an orbifold may not look like a manifold. Local orientability means
$G\subset SO(4,\R)$ and, forgetting the orbifold structure, we have
\[
  \R^4 / G = \textup{cone over }M, \quad M=S^3/G\,. 
\]
Since $M$ is a 3-dimensional quotient, it is a manifold by what we
learned above. A key invariant of $M$ is its
\href{https://en.wikipedia.org/wiki/Fundamental_group}{fundamental
  group}, and it may be computed as follows
\begin{equation}
  \pi_1(M) = G/G_f\,. \label{eq:49}
\end{equation}
Here $G_f$ is the normal subgroup of $G$ generated by all elements fixing
\emph{some} point of $S^3$ \cite{Armstrong68}. The quotient \eqref{eq:49} is trivial for reflection groups and
other groups generated by elements having fixed points, but nontrivial
for all other groups starting with \eqref{eq:44}.

\section{Enough vector bundles on orbifolds}\label{s_enough} 

\subsection{}

We started this paper with the spaces of triangles up to similarity
etc., and those were naturally defined as quotients of a manifold
$\cM_\triangle$ by an action of the corresponding group of transformations of $\R^2$. In other words, we had a \emph{global
  quotient} of a smooth manifold by a group. The stabilizer of
each point was seen to be a finite group which made the quotient
an orbifold.

General orbifolds, and in particular the orbifolds appearing in the
Gromov-Witten theory, were defined by gluing local patches together
and, a priori, it is not clear at all whether or not they can be obtained as a
global quotient\footnote{Here and below when we talk about global
  quotients we mean quotients by a Lie group, that is, by a group
  which is also a manifold. The reader should check that some very simple smooth
  2-dimensional orbifolds may not be obtained as global quotients by a finite
  group.}. It is an important question, since having
a global description is certainly great for
answering global questions about moduli spaces. When $X$ is algebraic
then the moduli spaces $\cMb_{g,n}(X,d)$   are algebraic orbifolds,
and one can use results of \cite{EHKV, Totaro}, but for more
general targets $X$ in Gromov-Witten theory this argument does not
work. 

\subsection{}
For smooth \emph{effective} orbifolds, the global quotient presentation
was given by Satake \cite{Satake56} at the dawn of the subject. His argument works
like this. First consider a local picture
\begin{equation}
  \label{eq:50}
  X = G \, \big\backslash \, \R^n\,, \quad G \subset O(n,\R) \,,
\end{equation}
where we suddenly switched from writing the quotient as a division on the right to writing it on the left. This makes sense, since this is how
we multiply matrices and vectors, and will be convenient in
\eqref{eq:43}.

Thinking of quotient as fractions, we are free to multiply them by $\pt =
H/H$, where $H$ is any group. Using $H=O(n,\R)$, we can recast
\eqref{eq:50} in the form 
\begin{equation}
  \label{eq:43}
  X = G \, \big\backslash \, \left( \R^n \times O(n,\R)\right) \big/ O(n,\R)\,,  
\end{equation}
where $G$ acts on the $O(n,\R)$-factor by left multiplication, while
quotient on the right is the quotient by the right multiplication in
$O(n,\R)$. We can
rearrange \eqref{eq:43} as follows
\begin{align}
  \label{eq:43a}
  X &= X_{\textup{frame}}\big/ O(n,\R)\,,  \\
  X_{\textup{frame}} &= G
  \, \big\backslash \, \left( \R^n \times O(n,\R)\right)\,. \label{eq:43b}
\end{align}
The $G$-action in \eqref{eq:43b} is free, and thus
$X_{\textup{frame}}$ is a smooth manifold. What is its meaning?
A point of $X_{\textup{frame}}$ is a point of $x\in X$ plus an orthonormal
basis\footnote{also known as an orthonormal frame} of the tangent space to $x$, where the tangent spaces to $X$ are
the fibers of its tangent bundle
\begin{align}
  \label{eq:51}
  TX = G
  \, \big\backslash \, T \R^n \cong G
  \, \big\backslash \, \left( \R^n \times \R^n \right) \,. 
\end{align}
In this form, $X_{\textup{frame}}$ immediately globalizes for any
smooth orbifold $X$, and is clearly a smooth manifold. Given an
orthonormal basis, we can apply an orthogonal change of basis
transformation to obtain another one. This yields an action of
$O(n,\R)$ on $X_{\textup{frame}}$ for any $X$. Evidently,
\eqref{eq:43a} still holds and exhibits $X$ as a quotient of a smooth
manifold by $O(n,\R)$.

For ineffective smooth orbifolds this argument does not work, and
it remained unclear until John Pardon's work whether a global
quotient presentation exists or not. The experts' opinion on this was
divided. For partial results see \cite{HM04}, and for the conjecture of Henriques that every compact orbispace is a global quotient see the introduction of \cite{JP3}.

\subsection{}

If the orbifold $X$ is not smooth then it does not make sense
to talk about its tangent bundle. But it does make sense to talk about
other \emph{vector bundles} $V\to X$, where a vector bundle is
another orbifold with a map to $X$ that near a point $x\in X$ looks
like 
\begin{equation}
  \label{eq:52}
  \xymatrix{
    G_x  \, \big\backslash \,  \left(\R^n \times V_x \right)\ar[d]
    \quad \ar@{^{(}->}[rr]&&
    V \ar[d]\\
    G_x  \, \big\backslash \,  \R^n \quad \ar@{^{(}->}[rr]&& X
    }
\end{equation}
where $G_x$ acts on  $V_x$ by linear operators. The transition
functions for the orbifold $V$ are similarly assumed to be linear in
the fibers $V_x$. 

Using the terminology
from Section \ref{s_Rep}, $V_x$ is a representation of $G_x$. This
representation may be real or complex. For a real representation, we
may assume, as we already did in Section \ref{s_Rep}, that $G_x$ is
represented by orthogonal matrices. For complex representations,
the analogous role is played by the unitary matrices. We go with the
complex option and define, in parallel with 
\eqref{eq:43b}, 
\begin{equation}
  \label{eq:52U}
  \xymatrix{
    G_x  \, \big\backslash \,  \left(\R^n \times U(V_x) \right)\ar[d]
    \quad \ar@{^{(}->}[rr]&&
    X_{\textup{frame}} \ar[d]\\
    G_x  \, \big\backslash \,  \R^n \quad \ar@{^{(}->}[rr]&& X\,, 
    }
\end{equation}
where $U(V_x)$ denotes all unitary operators in $V_x$, for some choice
of an Hermitian metric on $V$.

As before, one can go between orthonormal frames by unitary changes
of basis and 
\[
  X = X_{\textup{frame}}\big/ U(r) \,,
\]
where $r=\dim V_x$ is the \emph{rank} of the vector bundle. The essential
remaining question is whether $X_{\textup{frame}}$ has fractional
points. It does not  if and only if $G_x\to U(V_x)$ is injective for all $x$.

\subsection{}

If $X$ is some random orbifold, then $G_x$ is some random finite
group, acting in the local charts by some continuous transformations.
Which representations of $G_x$ do we know? There is the trivial
representation sending every $g$ to $1 \in U(1)$, but this is hardly
useful. There is, however, something called the \emph{regular}
representation, constructed as follows.

Any group $G$ acts on itself by left multiplication. If the group
is finite we can make its elements $h$ be the basis vectors $e_h$ in
a linear space of dimension $|G|$, on which $G$ acts by
\begin{equation}
  \label{eq:53}
  g \cdot e_h = e_{gh} \,. 
\end{equation}
This is called the \emph{regular} representation. One gets the same
representation by acting on the right instead, or by acting on the linear
space of functions on $G$, et cetera. We will denote it $\Reg_G$. 

A basic property of this representation, which the reader should
check, is the following. Let $H \subset G$ be a subgroup, and restrict
$\Reg_G$ to $H$, that is, consider the linear space $\Reg_G$ as being
acted upon by $H$ only. Then
\begin{equation}
  \label{eq:54}
  \Reg_G \Big|_H = \underbrace{\Reg_H \oplus \cdots \oplus
    \Reg_H}_{\textup{$|G/H|$-times}}\,, 
\end{equation}
where the direct sum of representations is the operation discussed in
Section \ref{s_Rep}. One can also say that the restriction of the regular
representation to a subgroup is a multiple of the regular
representation.

This makes
\begin{equation}
  \label{eq:55}
  V_x = \textup{a multiple of the regular representation of $G_x$} 
\end{equation}
an ideal choice in \eqref{eq:52U}. These can be also characterized by
\[
\textup{trace}_{V_x} g_x = 0 \,, \quad \textup{for all} \quad g_x \ne
\mathbb{1}_{G_x}\,, 
g_x \in G_x \,.
\]
Among other things, the regular
representation has no kernel, which makes $X_{\textup{frame}}$
a space with no fractional points. However, can we really glue these local pieces, bearing
in mind that the transition functions have to be linear in the
fibers of $V$?

One obvious obstruction to producing a global bundle $V$ like this is 
the following. Take an infinite plane $\R^2$ and make the
points $(n,1)\in \R^2$, $n=1,2,3\dots$ to be conical $1/(\Z/n)$ points with
total angle $2\pi/n$.
\begin{equation}
  \label{eq:57}
  \raisebox{-1cm}{\includegraphics[scale=0.5]{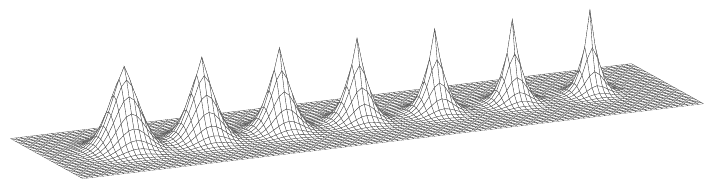}} \dots
\end{equation}
Since the regular representation of $\Z/n$ has dimension $n$, no
bundle of finite rank can restrict to a multiple of them all. So
one needs to assume that $|G_x|$ is bounded for all $x$ to have
any hope of finding the required bundle $V$.

\subsection{}
It is a theorem of John Pardon \cite{JP3}, or rather a special case of a more general result of his, that the required bundle $V$ exists on
any orbifold\footnote{which we always assume Hausdorff and second countable
  as in Appendix \ref{A2}}, as long as the orders $|G_x|$ of the
stabilizers are bounded.

While this may not be his hardest or most famous
theorem\footnote{Wait, however, for the next section}, it
exemplifies key qualities of Pardon's math. It is a very clear and
general result, giving the definitive answer to a very natural
question. It is not overwhelmingly complex. The whole paper,
with all preliminaries and consequences discussed, takes only 40 pages
--- almost a sonnet by the current standards. And it is something that
the reader, after working through the pages of these notes,
can hopefully easily relate to.

To explain, in broadest possible strokes, the main idea of the proof,
let us go back to  the orbifold in 
\eqref{eq:38}, reproduced below. It is a cone with a vertex, 3 edges,
3 facets, and one interior region. These strata can be also characterized by the fact that the corresponding groups $G_x$ for their generic
points are generated by
3, 2, 1, and, finally, zero reflections from among $\{s_1,s_2,s_3\}$.
Writing $\langle s_1, s_2\rangle$ for a group generated by reflections
$s_1$ and $s_2$, and $\langle \rangle=\{\mathbb{1}\}$ for the trivial
subgroup, we have a diagram of inclusions between these groups
\begin{equation}
  \raisebox{-1.8cm} {
  \begin{tikzpicture}[
  x={(-0.70710678cm,-0.40824829cm)},
  y={(0.70710678cm,-0.40824829cm)},
  z={(0cm,0.81649658cm)},
  edge/.style={black,thick},
  ray/.style={black,thick},
  line join=round, line cap=round
]
\pgfmathsetmacro{\R}{3}
\pgfmathsetmacro{\a}{acos(cos(36)/sin(60))}
\pgfmathsetmacro{\b}{acos(cos(60)/sin(36))}
\pgfmathsetmacro{\Ax}{sin(\b)}
\pgfmathsetmacro{\Az}{cos(\b)}
\pgfmathsetmacro{\By}{sin(\a)}
\pgfmathsetmacro{\Bz}{cos(\a)}
\tikzset{declare function={
  normAB(\t)=sqrt(((1-\t)*\Ax)^2+(\t*\By)^2+
                   ((1-\t)*\Az+\t*\Bz)^2);
}}
\coordinate (O) at (0,0,0);
\coordinate (A) at ({\R*\Ax},0,{\R*\Az});
\coordinate (B) at (0,{\R*\By},{\R*\Bz});
\coordinate (C) at (0,0,\R);
\pgfmathsetmacro{\tMid}{\Ax/(\Ax+\By)}
\draw[ray,color=clr2] (A) -- (O) -- (B) (O)--(C);
\draw[edge] plot[domain=0:\b,samples=41,variable=\t]
  ({\R*sin(\t)},0,{\R*cos(\t)});
\draw[edge] plot[domain=0:\a,samples=41,variable=\t]
  (0,{\R*sin(\t)},{\R*cos(\t)});
\draw[edge] plot[domain=0:1,samples=61,variable=\t]
  ({\R*(1-\t)*\Ax/normAB(\t)},
   {\R*\t*\By/normAB(\t)},
   {\R*((1-\t)*\Az+\t*\Bz)/normAB(\t)});
\node[below left=0pt, inner sep=1pt, text=clr2] at (A) {  $\langle s_1,s_2 \rangle$};
\node[below right=1pt,inner sep=0pt, text=clr2] at (B) {$\langle s_2,s_3 \rangle$};
\node[above=2pt,inner sep=0pt, text=clr2] at (C) {$\langle s_1,s_3 \rangle$};
\fill[clr1] (O) circle[color=green, radius=2pt];
\node[below=4pt, text=clr1] at (O) {$\langle s_1,s_2,s_3 \rangle$};

\pgfmathsetmacro{\nAB}{sqrt(\Ax^2+\By^2+(\Az+\Bz)^2)}
\pgfmathsetmacro{\nBC}{sqrt(\By^2+(\Bz+1)^2)}
\pgfmathsetmacro{\nAC}{sqrt(\Ax^2+(\Az+1)^2)}
\node[below] (MAB) at
  ({\R*\Ax/\nAB},{\R*\By/\nAB},{\R*(\Az+\Bz)/\nAB}) {$s_2$};
\node[right, inner sep=3pt] (MBC) at
  (0,{\R*\By/\nBC},{\R*(\Bz+1)/\nBC}) {$s_3$};
\node[above left, inner sep=-0.3 pt] (MAC) at
  ({\R*\Ax/\nAC},0,{\R*(\Az+1)/\nAC}) {$s_1$};
\end{tikzpicture}
}
  \label{eq:105}
  \raisebox{1.6cm}{\xymatrix@!C{
  &\langle s_1\rangle \ar[rd] \ar[r] &  \textcolor{clr2}{\langle s_1, s_2\rangle} \ar[rd] \\
\langle \rangle  \ar[ru] \ar[rd] \ar[r] &\langle s_2\rangle \ar[ru]
\ar[rd] &  \textcolor{clr2}{\langle s_1, s_3\rangle}\ar[r] & \textcolor{clr1}{\langle s_1, s_2, s_3\rangle}\\
&\langle s_3\rangle \ar[ru] \ar[r] &   \textcolor{clr2}{\langle s_2, s_3\rangle} \ar[ru]
}}
\end{equation}
which reproduces, with the reversion of inclusion, the attachment
relations between the corresponding strata. This is an example of
a \emph{group complex}, which exists in general,
and it is the right generalization of the
notion of a
\href{https://en.wikipedia.org/wiki/Simplicial_complex}{simplicial
  complex}
to the world of orbifolds.

Pardon's proof proceeds by inductively extending the bundle $V$ to
larger and larger cells in the group complex. At each step, there is an obstruction to
extending $V$,
which Pardon identifies concretely as the failure of certain
rational
\href{https://en.wikipedia.org/wiki/Chern_class}{characteristic
  classes}  of the bundle $V$ to be integral. Fortunately, by 
replacing $V$ by several copies of itself, one can
clear the denominators and proceed to the next inductive step.

The full statement of Pardon's theorem reads

\begin{Theorem}[Pardon \cite{JP3}, Theorem 1.1]\label{t2}
  Let $X$ be an orbispace, with isotropy groups of bounded order, whose
  coarse space $|X|$ is coarsely finite-dimensional (every open cover has a
  locally finite refinement with finite-dimensional nerve). Then there exists
  a complex vector bundle $V$ of rank $n>0$ over $X$, whose fiber over every
  $x\in X$ is isomorphic to a direct sum of copies of the regular
  representation of the isotropy group $G_x$. We may take $n=n(d,m)$ if
  $|X|$ is $d$-dimensional (every open cover has a locally finite refinement
  with nerve of dimension $\le d$) and has isotropy groups of order $\le m$.
\end{Theorem}

\begin{Corollary*}[{\cite[Corollary 1.2]{JP3}}]
  For $X$ as in the theorem, we have $X=P/U(n)$ for a space $P$.
\end{Corollary*}

\begin{Corollary*}[{\cite[Corollary 1.3]{JP3}}]
  Every paracompact smooth orbifold $X$ of dimension $\le d$ with isotropy
  groups of order $\le m$ is the quotient $X=P/U(n)$ of a smooth manifold $P$
  by a smooth action of the compact Lie group $U(n)$, where $n=n(d,m)$.
\end{Corollary*}

\section{Does GW equal DT?}\label{s_GWDT}

\subsection{}
In quantum field theory, particles are created, destroyed, and, more
generally, 
transformed as a result of their interactions. Each interaction exacts a
certain toll that enters as a factor, known as the \emph{coupling
constant}, in the quantum amplitude. For a real-life analogy,
imagine you have bank accounts in different currencies and
there is a certain percentage fee for each currency conversion.
Converting your US dollars into Japanese Yen would be akin to 
converting one kind of particle into another, and processes
involving $N$ conversions will be suppressed by
a factor of $u_{\$,¥}^N$, where $u_{\$,¥}$ is the fraction of
money retained after one conversion.
\begin{equation}
  \label{eq:string2}
  \raisebox{-2cm}{\includegraphics[height=100pt]{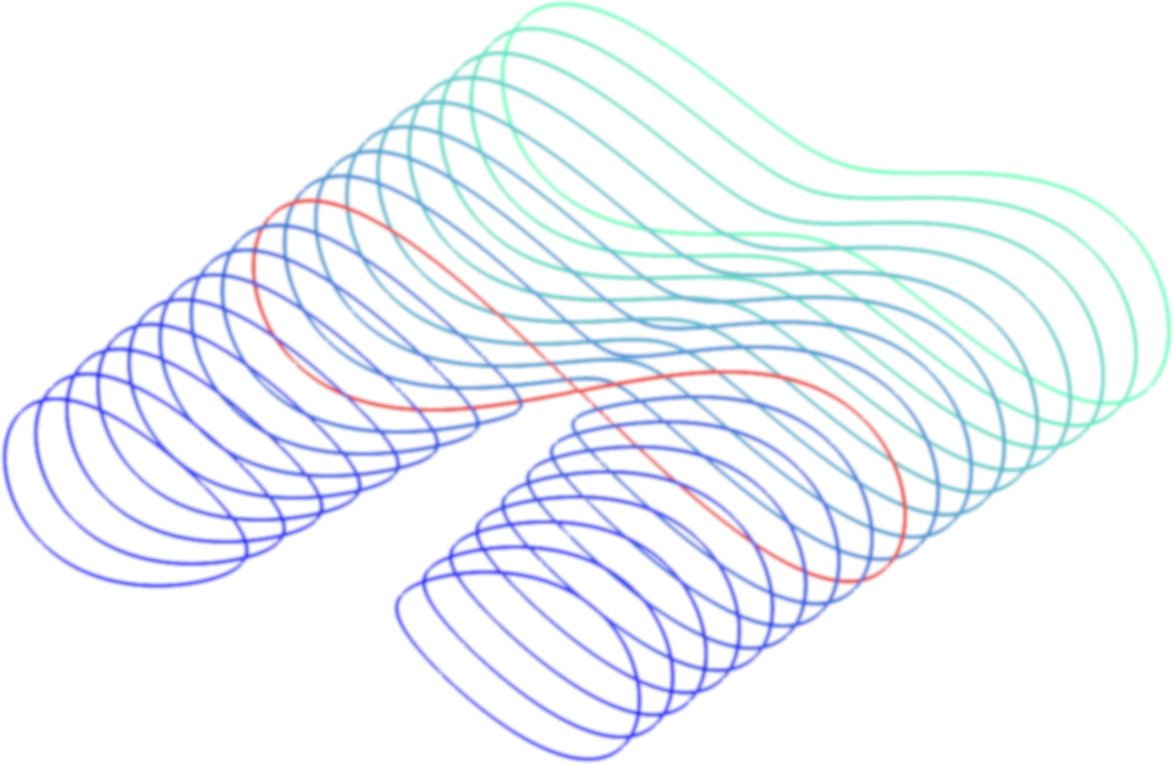}}
\end{equation}
Fundamental strings interact by splitting/merging as in
\eqref{eq:string2} 
 and there is a coupling constant $u$ that weights each such event. 
How many of these events are encoded by the worldsheet in
\eqref{eq:string}? This is a topological question that the reader
should be able to answer. The general answer is
\begin{equation}
  \label{eq:68}
  - \, \textup{Euler characteristic}\left(
    \raisebox{-0.5cm}{\includegraphics[height=30pt]{string.pdf}}
    \right) = 2g -2 +n \,, 
\end{equation}
where $g$ is the genus of the worldsheet and $n$ is the number of
incoming and outgoing strings. A birth or disappearance of a string
is encoded by the worldsheet which is a disk, meaning $(g,n)=(0,1)$,
which gives $-1$ in \eqref{eq:68}. When we make an algebraic
curve out of a string worldsheet, we cap off its infinite legs  with such
discs. This means we should weight the contribution of curves
of genus $g$ by $u^{2g-2}$.

\subsection{}

Now suppose that $\dim  X = 3$ and examine the dimension formula
\eqref{eq:26}. The genus term in this formula drops out, which means  the (virtual)
dimension of the moduli spaces $\cMb_{g,n}(X,d)$ is the same for
all genera.

When we set up an enumerative problem we fix
$\{X,d,n,g\}$ and some geometric conditions that we want
the curves to satisfy. For example, we may want the marked
points $\{p_1,\dots,p_n\} \subset C$ to map under $f$ to
given points $\{x_1,\dots,x_n\} \subset X$. For each $i$,
the condition $f(p_i) = x_i$ imposes $3$ equations on $f$, since $X$ is a
threefold. Therefore, to have an exact match between the number of
equations
and the 
number of unknowns, we need 
\[
 n +
 \int_d  c_1(X)  = 3n \,, 
\]
in this example. The important point is that the balance between the
number of equations and the number of unknowns does not
depend on the genus, neither in this instance, nor in general.
Since string theory wants us to sum over all genera anyway, we
can define
\begin{equation}
  \label{eq:67}
  \big\langle \, \cdots \, \big\rangle^\circ_{\GW,d,n} =
  (-iu)^{\int_d  c_1(X)} \sum_g u^{2g-2} \int_{\cMb_{g,n}(X,d)} (\,
  \cdots \,) \,, 
\end{equation}
where dots stand for whatever enumerative conditions\footnote{Another
  name for enumerative conditions hiding behind the dots in
  \eqref{eq:67} is \emph{insertions}. Indeed, they role is to be
  inserted in integrals like \eqref{eq:67}.} we want
to impose and the prefactor is introduced for later
convenience. 
To reiterate a key point, we can fix the same enumerative
condition for all genera and sum up the corresponding counts
with weights $u^{2g-2}$.

Classically, when people made a sequence of
numbers into the coefficients of a function of a new variable
(here, $u$), this was called forming a \emph{generating function}.
The use of angle brackets to denote the result of integrating
over all $g$ and
all elements of $\cMb_{g,n}(X,d)$ is a useful notation imported,
as far as I know, from statistical field theory.

The circle in
$\big\langle \, \cdots \, \big\rangle^\circ_{\GW,d,n}$ is there
to remind us  that the definition of
$\cMb_{g,n}(X,d)$, traditionally, allows for connected
domain curves only. If we drop this condition, we get
a different generating function $\big\langle \, \cdots \,
\big\rangle_{\GW,d,n}$
related to the previous one by a certain process of
inclusion-exclusion. The genus of a disconnected curve is
defined so that 
$2-2g$ always equals the
topological Euler characteristic, which is additive over
connected components. Note that this number can be
negative. 

\subsection{}
It was promised above that generating functions of GW counts
will exhibit some new and surprising features. We have
reached the point where we can state a few of them.

Assume for
simplicity that $\int_d  c_1(X)$ is even and that all
enumerative conditions in \eqref{eq:67} involve incidence
only\footnote{Such conditions are called \emph{primary}.
  For tangency and other more complicated conditions
   (called \emph{descendent}), a different power of $u$ 
   appears in the prefactor in \eqref{eq:67}.}. Then we 
have, at least conjecturally, 
\begin{equation}
  \label{eq:69}
   \big\langle \, \cdots \, \big\rangle^\circ_{\GW,d,n}  \textup{ is a
     rational function of $e^{iu}$!}
\end{equation}
Moreover, all poles of this rational function are at the roots
of unity in complex plane, that is, at rational multiples of $2\pi$ in
the variable $u$. Furthermore, this function is integral in the
following sense. Set 
\begin{equation}
  \label{eq:70}
     z = e^{iu}
   \end{equation}
   and expand \eqref{eq:69} into a power series in $z$. All
   coefficients of this series are conjectured, and often known, to
   be integers. When $\int_d  c_1(X)$ is odd, everything is the same,
   except the expansion goes in half-integer powers of $z$.

   As physics predictions, these statements trace their origin to
   the work of Gopakumar and Vafa \cite{GV98a,GV98b} from the late 1990s. They were motivated by
   the ideas of M-theory, a conjectural generalization of string
   theory. In M-theory, a \emph{membrane}, a vibrating surface, 
   replaces the fundamental string of string
   theory\footnote{As a result, the 2-dimensional worldsheet of
     the string is replaced by the 3-dimensional worldvolume of
     the membrane, etc. The reader may find the discussion of
     the relation between membrane counts, Gromov-Witten counts,
     and Donaldson-Thomas counts in \cite{Takagi} useful.}. Curiously,
   Richard Thomas' work \cite{ThCass}, from which the Donaldson-Thomas
   theory traces its history, appeared on the arXiv in the same
   year 1998 as the work of Gopakumar and Vafa. However, the precise
   relation between DT and GW theories was not realized
   until five years later.

   \subsection{}
   Gromov-Witten theory views curves in $X$ as parametrized by 
   a map $f:C\to X$, and identifies two such maps
   \begin{equation}
     \label{eq:71}
     \xymatrix{
       C \ar[d]_{\sim} \ar[rr]^f && X \\
       C' \ar[rru]_{f'} 
       }
     \end{equation}
     if they are related by a reparametrization of the domain.
     By contrast, Donaldson-Thomas theory sees curves in $X$ through
     the \emph{equations} that cut them out in $X$.
     
     Assume, as one
     needs to do in DT theory\footnote{\label{innocent} We will have to retract this
       innocent looking assumption later, and this will be a serious step.}, that $X$ is a 3-fold that can be embedded in some
     large projective space $\bP^N$. For a simple example, let us take
     $X=\bP^3$. Consider the smooth degree $3$ genus $0$ curve $C\subset
     X$ 
     parametrized by 
     \begin{equation}
     C =\{ [1:t:t^2:t^3], t \in \bP^1\} \,. \label{eq:twistedC}
       \end{equation}
       This is called a twisted cubic, and 3 different views of this
       curve can be seen in \eqref{eq:83}
       \begin{equation}
         \raisebox{-1.2 cm}{
         \begin{tikzpicture}
           \begin{scope} [xshift=0cm,yshift=0cm,x={(-0.1cm,-0.2cm)}, y={(1cm,0cm)}, z={(0cm,1cm)}]
              \foreach \a in {-1,1} {
    \foreach \b in {-1,1} {
      \draw (-1,\a,\b) -- (1,\a,\b);   
      \draw (\a,-1,\b) -- (\a,1,\b);   
      \draw (\a,\b,-1) -- (\a,\b,1);   
    }
  }
  \draw[thick, blue, smooth, samples=200, domain=-1:1, variable=\s]
    plot ({\s*\s}, {\s}, {\s*\s*\s});
  \end{scope}
   \begin{scope} [xshift=3cm,yshift=0cm,x={(-0.1cm,-0.2cm)}, y={(1cm,0cm)}, z={(0cm,1cm)}]
              \foreach \a in {-1,1} {
    \foreach \b in {-1,1} {
      \draw (-1,\a,\b) -- (1,\a,\b);   
      \draw (\a,-1,\b) -- (\a,1,\b);   
      \draw (\a,\b,-1) -- (\a,\b,1);   
    }
  }
  \draw[thick, blue, smooth, samples=200, domain=-1:1, variable=\s]
     plot ({\s*\s*\s}, {\s}, {\s*\s});
  \end{scope}
  \begin{scope} [xshift=6cm,yshift=0cm,x={(-0.1cm,-0.2cm)}, y={(1cm,0cm)}, z={(0cm,1cm)}]
              \foreach \a in {-1,1} {
    \foreach \b in {-1,1} {
      \draw (-1,\a,\b) -- (1,\a,\b);   
      \draw (\a,-1,\b) -- (\a,1,\b);   
      \draw (\a,\b,-1) -- (\a,\b,1);   
    }
  }
  \draw[thick, blue, smooth, samples=200, domain=-1:1, variable=\s]
   plot ({\s}, {\s*\s}, {\s*\s*\s});
           \end{scope}
  \end{tikzpicture}}
  \label{eq:83}
\end{equation}
The viewpoints in \eqref{eq:83}  are chosen close to one of the
coordinate axes, making the projections of $C$ resemble
the graphs of 
$y=x^3,x^2,x^{3/2}$.

The same
     curve $C$ can be defined by three equations $\{F_1=F_2=F_3=0\}$ in
     homogeneous coordinates $[x_0:x_1:x_2:x_3]$, where 
       \begin{equation}
     F_1 = x_0 x_2 - x_1^2\,, \quad F_2 = x_0 x_3  - x_1 x_2 \,,
     \quad F_3 = x_1 x_3 - x_2^2 \,.\label{eq:79}
   \end{equation}
This may sound strange at first, as one may expect that two
equations should suffice to define a curve in a 3-fold. However, such 
expectations are seldom correct. More invariantly, one may
consider the subset 
$$
I_C \subset \C[X] = \textup{homogeneous polynomials in $x_0,x_1,x_2,x_3$}
$$
formed by those polynomials that vanish on $C$. It is closed under
addition and also closed under multiplication by \emph{arbitrary} elements
of $\C[X]$. By definition, this makes it an \emph{ideal} in the
algebra 
$\C[X]$. The polynomials $F_i$ are the generators of this ideal, and
this set of generators is minimal\footnote{because they are all of the same
  degree and linearly independent}.

The numerical characteristics
\begin{equation}
  \label{eq:72}
  \dim C = 1 \,, \quad \deg C = 3 \,, \quad \textup{arithmetic genus}(C) = 0 \,, 
\end{equation}
may be reconstructed from the ideal $I_C$ as follows. Consider the
quotient algebra
\begin{equation}
\C[C] = \C[X]/I_C = \bigoplus_m  \C[C]_m\label{eq:73}
\end{equation}
which is called the homogeneous coordinate ring of $C$. Its elements
are restrictions to $C$ of homogeneous polynomials of some degree $m$ on the
ambient projective space. The decomposition according to $m$ is
stressed in \eqref{eq:73}. It is a special case of a general theorem
of Hilbert \cite{Hilbert1890} that the dimension of $\C[C]_m$ is a polynomial $p_C(m)$
for large enough $m$. This polynomial is called the Hilbert polynomial
and it takes the form
\begin{equation}
  \label{eq:74}
  p_C(m) = 3m+1 
\end{equation}
for the curve $C$. Perhaps the reader should verify this?

For arbitrary $Y\subset \bP^N$, one can define $\C[Y]$ and $p_Y(m)$ in the exact same way and
\begin{equation}
  \label{eq:76}
  p_Y(m) = \deg Y \frac{m^{\dim Y}}{(\dim Y)!} + \dots + (1+(-1)^{\dim
    Y}  \, \textup{arithmetic genus}\,(Y)) \,, 
\end{equation}
which the reader unfamiliar with arithmetic genus can use as 
its definition. 
In particular, from \eqref{eq:74} we read off \eqref{eq:72}. For a
smooth curve $C$, its arithmetic genus is the same as the geometric
genus discussed above, but for a singular curve the two notions
diverge. It is more convenient to have a special notation
\begin{equation}
  \label{eq:77}
  \chi(\cO_C) = p_C(0) 
\end{equation}
for the constant term of the Hilbert polynomial. It is often called
the holomorphic Euler characteristic.

\subsection{}

For any $X\subset \bP^N$ and any Hilbert polynomial $p(m)$, there is a
moduli space classifying ideals $I \subset \C[X]$ with this Hilbert
polynomial. This is the \emph{Hilbert scheme}, constructed by
Grothendieck. It belongs to the wider world of moduli of \emph{coherent
  sheaves} on algebraic varieties. The local structure of these
moduli spaces is described by a certain \emph{deformation theory},
which gets more and more complex as the dimension of $X$ increases.

If we want to deform an ideal $I \subset \C[X]$ it is
not enough to deform its generators $F_i$. In the example above, if
we change $F_1,F_2,F_3$ randomly among quadratic equations,
the new equations will cut out $8$ points in $\bP^3$, by Bezout's
theorem. We have
\begin{equation}
  \label{eq:81}
  F_1, F_2, F_3 = \textup{$2\times 2$ minors of }
  \begin{bmatrix}
    x_0 & x_1 & x_2 \\
    x_1 & x_2 & x_3 
  \end{bmatrix}
\end{equation}
and hence they satisfy two relations
\begin{equation}
  \label{eq:80}
  x_2 F_1 - x_1 F_2 + x_0 F_3 =0 \,, \quad x_3 F_1 - x_2 F_2 +x_1F_3 =
  0 \,, 
\end{equation}
obtained by expanding
\[
\det \begin{bmatrix}
    x_0 & x_1 & x_2 \\
    x_1 & x_2 & x_3 \\
    x_0 & x_1 & x_2
  \end{bmatrix} =
 \det \begin{bmatrix}
    x_0 & x_1 & x_2 \\
    x_1 & x_2 & x_3 \\
    x_1 & x_2 & x_3
  \end{bmatrix} = 0
\]
along the last row. As we deform the $F_i$'s, we must also deform the
relations \eqref{eq:80} among them\footnote{Since the relations are
  linear in $x_i$'s this forces the $F_i$'s to be minors of another matrix of linear functions, and eventually makes all small deformations of
  the twisted cubic $C$ to be the same twisted cubic 
 in different coordinates of $\bP^3$. In principle, one should be deforming
 not the minimal generators, but the generators of $\C[C]_{m}$ for
 $m\gg 0$. The conclusion for the twisted cubics, however, is the
 same.}. For general $X$ and
a general ideal $I \subset \C[X]$, there will be also relations among
relations, et cetera, up to the dimension of $X$. As all this data needs to
be deformed, deformation theory grows harder and harder with
$\dim X$.

The case $\dim X = 3$ is a certain sweet spot for this deformation
theory, as it makes for a near-duality between all potential deformations and the equations that
the actual deformations have to satisfy. As a result, the virtual
dimension 
\begin{equation}
  \label{eq:26DT}
  \textup{vir dim} \, \Hilb(X,d,\chi) = 
  \int_d  c_1(X)  
\end{equation}
of the Hilbert scheme of curves in $X$
(of degree $d$ and holomorphic Euler characteristic $\chi$) does not
depend on 
$\chi$ and is given by the same formula as in Gromov-Witten
theory\footnote{We do not need marked points in DT theory, as
  DT incidence conditions are introduced
  by a slightly different mechanism.}.

In \cite{ThCass}, Richard Thomas defined \emph{virtual fundamental classes}
on moduli of sheaves on 3-folds and, in particular, on their Hilbert
schemes. This is the equivalent of defining the integrand in
Gromov-Witten theory that we discussed in Section \ref{s_virclass}.
The study of the resulting integrals over moduli spaces of sheaves on 3-folds is
called Donaldson-Thomas theory.
Donaldson's
pioneering work introduced similar integration over moduli of bundles 
on K\"ahler surfaces and other instanton moduli
spaces\footnote{These are the same instantons as in the footnote
  \ref{instantons}.}.
He also sketched the original blueprints for higher-dimensional
generalizations, see \cite{DT98}. 

\subsection{}
What is the relation between Gromov-Witten and Donaldson-Thomas
integrals? Since they both count curves in $X$ and take analogous 
degree plus genus parameters, perhaps they are just equal?
As we will see in a minute, even the simplest GW and DT moduli
space differ dramatically in their content and geometry.
This can be seen very clearly already in our running example
\begin{equation}
  \label{eq:75}
  \textup{twisted cubics} \subset \Hilb(\bP^3,3,1) \,. 
\end{equation}
Twisted cubics form a single orbit\footnote{what is the stabilizer for
  this orbit?} under the action of the group $GL(4)$ acting by 
projective transformations of $\bP^3$. This group is not compact,
and distorting the coordinates more and more we can make a twisted
cubic degenerate. For example, it can break up into a conic and a line,
intersecting at one point. From the perspective of comparing with GW
theory, it doesn't sound too bad, as it is still a nodal curve of
degree $3$ and genus $0$. Problems appear when we push
the twisted cubic to lie in a plane, as in \eqref{eq:83b}
\begin{equation}
         \raisebox{-1.3 cm}{
            \begin{tikzpicture}[y={(1cm,0.4cm)}, x={(1cm,-0.4cm)},
              z={(0cm,1cm)}]
              \definecolor{clr1}{RGB}{0,140,60}; 
  \definecolor{clr2}{RGB}{0,140,255}; 
  \def\xmin{-1.481} \def\xmax{1.866}
  \def\ymin{-1.481} \def\ymax{1.866}
  \def\zmin{-0.1}   \def\zmax{0.8}

  \begin{scope}
     \foreach \y in {\ymin,\ymax} { \foreach \z in {\zmin,\zmax} {
        \draw (\xmin,\y,\z) --
        (\xmax,\y,\z); 
      } } \foreach \x in {\xmin,\xmax} { \foreach \z in {\zmin,\zmax}
      { \draw (\x,\ymin,\z) --
        (\x,\ymax,\z); 
      } } \foreach \x in {\xmin,\xmax} { \foreach \y in {\ymin,\ymax}
      { \draw (\x,\y,\zmin) --
        (\x,\y,\zmax); 
      } }
  
    \draw[thick, blue, smooth, samples=200, domain=-1:1, variable=\s]
    plot ({-5*(9*\s + 7)*(9*\s - 7)^2/1372}, {(5*(9*\s + 7)^2*(9*\s -
      7))/1372}, {(9*\s+7)/20}); \draw[thick, clr1, smooth,
    samples=200, domain=-2:2, variable=\s] plot ({0}, {0},
    {(9*\s+7)/20});
    \solidbox{0}{0}{0}{0.2}{blue}{green!20}; 
    \solidbox{0}{0}{0.7}{0.2}{blue}{green!20};
    \draw[thick, blue, smooth, samples=200, domain=-1:-0.793, variable=\s]
    plot ({-5*(9*\s + 7)*(9*\s - 7)^2/1372}, {(5*(9*\s + 7)^2*(9*\s -
      7))/1372}, {(9*\s+7)/20});
    \draw[thick, blue, smooth, samples=200, domain=0.5:0.7619, variable=\s]
    plot ({-5*(9*\s + 7)*(9*\s - 7)^2/1372}, {(5*(9*\s + 7)^2*(9*\s -
      7))/1372}, {(9*\s+7)/20});
    \draw[thick, clr1, smooth, samples=200, domain=0.8:1, variable=\s]
    plot({0}, {0}, {\s});
    \draw[thick, clr1, smooth, samples=200, domain=0.1:0.3, variable=\s] plot({0}, {0}, {\s});
  \end{scope}
  \begin{scope}[xshift=8cm]
   \draw (\xmin,\ymin,0) --  (\xmin,\ymax,0) --
    (\xmax,\ymax,0) --  (\xmax,\ymin,0) -- cycle;
  
    \draw[thick, blue, smooth, samples=200, domain=-1:1, variable=\s]
    plot ({-5*(9*\s + 7)*(9*\s - 7)^2/1372}, {(5*(9*\s + 7)^2*(9*\s -
      7))/1372}, {0}); \draw[thick, clr1, smooth,
    samples=200, domain=-2:2, variable=\s] plot ({0}, {0},
    {(9*\s+7)/20});
    \solidbox{0}{0}{0}{0.2}{blue}{green!20}; 
    \solidbox{0}{0}{0.2}{0.2}{blue}{green!20};
     \draw[thick, blue, smooth, samples=200, domain=-1:-0.793, variable=\s]
    plot ({-5*(9*\s + 7)*(9*\s - 7)^2/1372}, {(5*(9*\s + 7)^2*(9*\s -
      7))/1372}, {0});
    \draw[thick, blue, smooth, samples=200, domain=0.5:0.7619, variable=\s]
    plot ({-5*(9*\s + 7)*(9*\s - 7)^2/1372}, {(5*(9*\s + 7)^2*(9*\s -
      7))/1372}, {0});
    \draw[thick, clr1, smooth, samples=200, domain=0.3:1, variable=\s] plot({0}, {0}, {\s});
  \end{scope}
\end{tikzpicture}
}
 \label{eq:83b}
\end{equation}         
On the left, we have a twisted cubic in $\C^3$ with coordinates
$(x,y,z)$. Replacing $z$ by $az$ in the equations of $C$ has the
effect of compressing $C$ in the $z$ direction by the factor of $a$.
Making the $z\mapsto a z$ substitution and sending $a\to \infty$
compresses the cubic to the $z=0$ plane. The little boxes on the
left mark the two points of the twisted cubic with the same
$(x,y)$-coordinates. What happens to these points as we compress
the cubic?

Consider a local model: a union of the $x$-axis in the $z=0$ plane and the
$y$-axis in the $z=1$ plane. The ideals of the two lines are
\[
  I_{\skwd} = (y,z) \,, \quad I_{\skwu} = (x,z-1) \,. 
\]
The ideal of the  union is their product 
\[
  I_{\skw} =  I_{\skwd}   I_{\skwu}   = (xy,y(z-1),xz,z(z-1))\,. 
\]
Replacing $z$ by $az$ and sending $a\to \infty$, we pick out the leading
terms in $z$, that is, 
\[
 I_{\skw}  \to I_{\lim} = (xy,yz,xz,z^2) \subsetneq I_{\crss} =
 (xy,z)\,, 
\]
where $I_{\crss}$ is the ideal of the coordinate cross in the $z=0$
plane. The difference between $I_{\lim}$ and $I_{\crss}$ is just
one function $z$, which vanishes on the coordinate cross, but does
not belong to the limit of $I_{\skw}$. However, the square $z^2$ of
the function $z$ is in the ideal $I_{\lim}$. 

Mathematicians call the
ring $\C[z]/z^2$ the ring of functions on a double point.
This is the limit of $\C[z]/z(az-1)$, which is the ring of functions on two points $\{z=0\} \cup \{z=a^{-1}\}$, as $a\to\infty$.
Two boxes on top of another in the right-hand side of \eqref{eq:83b}
mean that the limit has a double point that sticks out in the
$z$-direction.

The ideals $I_{\lim}$ and $I_{\crss}$ are examples
of \emph{monomial} ideals, which, by definition means that they are
generated by monomials. In general, I find it very helpful to
visualize monomials $x^{i_1} y^{i_2} z^{i_3}$ as boxes with coordinates
$(i_1,i_2,i_3)$. Some people affectionately call using boxes to
visualize DT computations  ``boxcounting'', see e.g.\ \cite{OkECM}. 
\begin{equation}
         \raisebox{-1.3 cm}{
            \begin{tikzpicture}[y={(1cm,0.4cm)}, x={(1cm,-0.4cm)},
              z={(0cm,1cm)}]
  \def\xmin{-1.481} \def\xmax{1.866}
  \def\ymin{-1.481} \def\ymax{1.866}
  \def\zmin{-0.1}   \def\zmax{0.8}
  
  \begin{scope}[xshift=0cm]
   \draw (\xmin,\ymin,0) --  (\xmin,\ymax,0) --
    (\xmax,\ymax,0) --  (\xmax,\ymin,0) -- cycle;
  
    \draw[thick, blue, smooth, samples=200, domain=-1:1, variable=\s]
    plot ({-5*(9*\s + 7)*(9*\s - 7)^2/1372}, {(5*(9*\s + 7)^2*(9*\s -
      7))/1372}, {0}); \draw[thick, clr1, smooth,
    samples=200, domain=-2:2, variable=\s] plot ({0}, {0},
    {(9*\s+7)/20});
    \solidbox{0}{0}{0}{0.2}{blue}{green!20}; 
    \solidbox{0}{0}{0.2}{0.2}{blue}{green!20};
     \draw[thick, blue, smooth, samples=200, domain=-1:-0.793, variable=\s]
    plot ({-5*(9*\s + 7)*(9*\s - 7)^2/1372}, {(5*(9*\s + 7)^2*(9*\s -
      7))/1372}, {0});
    \draw[thick, blue, smooth, samples=200, domain=0.5:0.7619, variable=\s]
    plot ({-5*(9*\s + 7)*(9*\s - 7)^2/1372}, {(5*(9*\s + 7)^2*(9*\s -
      7))/1372}, {0});
    \draw[thick, clr1, smooth, samples=200, domain=0.3:1, variable=\s] plot({0}, {0}, {\s});
  \end{scope}
  \begin{scope}[xshift=8cm]
     \draw (\xmin,\ymin,0) --  (\xmin,\ymax,0) --
    (\xmax,\ymax,0) --  (\xmax,\ymin,0) -- cycle;
    \begin{scope}[blue, thick, samples=150, variable=\s]
      \draw plot[domain=0:180]
            ({\xp{(-1.53534-0.77777*cos(\s))}}, {\xm{(-1.53534-0.77777*cos(\s))}})
         -- plot[domain=180:0]
            ({\xm{(-1.53534-0.77777*cos(\s))}}, {\xp{(-1.53534-0.77777*cos(\s))}});
      \draw plot[domain=1:0, samples=300]
            ({\xp{(0.57067+1.20119*\s*\s)}}, {\xm{(0.57067+1.20119*\s*\s)}})
         -- plot[domain=0:1, samples=300]
            ({\xm{(0.57067+1.20119*\s*\s)}},
            {\xp{(0.57067+1.20119*\s*\s)}});
            \solidbox{1.5}{1.5}{1}{0.2}{blue}{green!20}; 
    \end{scope}
    \end{scope}
\end{tikzpicture}
}
 \label{eq:83c}
\end{equation}         
Once we got to the nodal cubic with a double point sticking out, we can
deform inside the Hilbert scheme in a rather different direction. The
extra point can detach and float freely in space, while the nodal
cubic can deform to a smooth planar cubic $E$, see \eqref{eq:83c}.
{} From our discussion of Legendre
curves, we know that $E$ is a curve of genus $1$, thus we still have 
\[
  \chi(\cO_E) + \chi(\cO_{\pt}) = 0 + 1 = 1 \,. 
\]
However, from the GW perspective, this is a disaster. Indeed, there are
no\footnote{for one possible proof, think what the pullback of the
  elliptic integral \eqref{eq:17} would look like under a hypothetical 
  map $\bP^1\to E$}
nonconstant maps of any kind from a genus zero curve to the genus $1$ curve
$E$. In particular, there is certainly no way to parametrize $E$ by
rational functions of one variable. 

More fundamentally, since we can freely add floating points, we can make
the Euler characteristic as large as we want, while it can be shown that
\begin{equation}
  \label{eq:84}
  \Hilb(X,d,\chi) = \varnothing\,, \quad \chi \ll 0 \,, 
\end{equation}
for any given degree $d$. On the other hand, 
\begin{equation}
  \label{eq:85}
  \cMb_{g,n}(X,d) = \varnothing\,, \quad g \ll 0 \,, 
\end{equation}
even if we allow disconnected curves. This clearly goes in opposite
directions, considering the formula
$$
\chi(\cO_C) = 1 - g_{\textup{arithmetic}}(C) \,. 
$$

 \subsection{}
 The conjectural match between GW and DT counts is not a match
 of individual counts but a match of their generating functions.
 On the DT side, we form a generating function analogous to
 \eqref{eq:67} 
\begin{equation}
  \label{eq:DTZ}
  \big\langle \, \cdots \, \big\rangle_{\DT,d} =
  z^{-\frac12 \int_d  c_1(X)} \sum_\chi (-z)^{\chi}  \int_{\Hilb(X,d,\chi)} (\,
  \cdots \,) \,, 
\end{equation}
and then the statement of the GW/DT correspondence \cite{MNOP1,MNOP2} may be
phrased as the equality
\begin{equation}
  \label{eq:86}
  \big\langle \, \cdots \, \big\rangle_{\DT,d}  \propto \big\langle \,
  \cdots \, \big\rangle_{\GW,d}
  \,, \quad z = e^{iu} \,, 
\end{equation}
where in the right-hand side we have the disconnected GW counts. The sign
$\propto$, used in \eqref{eq:86},  means ``proportional'' and an
explicit proportionality factor is also conjectured. It has to do with the
counts of curves of degree zero\footnote{that is, points on the DT
  side, and maps to points on the GW side. } and requires further
modifications for descendent counts. For descendent counts, there
is also a certain nontrivial dictionary between their GW and DT
formulations. There is a way to get
  rid of floating points geometrically, and the corresponding counts are called the
  Pandharipande-Thomas counts \cite{PT1,PT2}.

The equality \eqref{eq:86}
is conjectured to hold for all smooth quasiprojective 3-folds $X$,
including (1) relative counts, (2) counts in families, in particular
equivariant counts, (3) counts ``over Chow'' in the sense that
will be explained below. The reader may find a popular
account given in \cite{Takagi} useful. 

All mathematical ideas have precursors, and the \emph{topological
  vertex} conjecture \cite{AKMV} of M.~Aganagic, A.~Klemm, M.~Mari\~no, and
C.~Vafa was one of the important inputs for the genesis of  the general conjecture
\eqref{eq:86}, together with the boxcounting/Hilbert scheme
reformulation of the topological vertex proposed in
\cite{ORV}.

\colorlet{edgecol}{clr2}      
\colorlet{vertexcol}{clr1}    

\subsection{}\label{s_trees} 
Generating functions are a great tool for analyzing all kinds of
mathematical problems and mathematicians have been using them for
centuries. A relation between two generating functions may mean
one of two things. It could translate into algebraic equations between
their coefficients, as is the case, for example, in enumeration of
trees with $n$ vertices, like in
\begin{equation}
  \label{eq:101}
   \raisebox{-2cm}{\includegraphics[height=100pt]{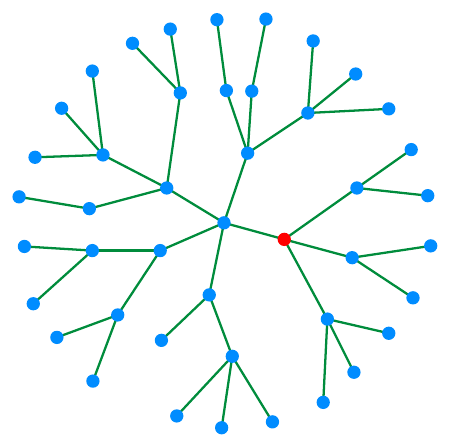}}
 \end{equation}
Trees are interesting combinatorial analogs of curves of genus zero
which often appear in certain classes of enumerative problems.

 Let $t_n$ be the count of trees with $n$ vertices \emph{up to isomorphism}. By now, we are used to such
 counts and we understand that each tree $T$ should contribute
 $1/|\Aut(T)|$ to it, where $\Aut(T)$ is the group of automorphisms of $T$. In \eqref{eq:115}, we have the
 isomorphism classes of trees with 5 vertices, together with
 the corresponding groups of automorphisms. 
 \begin{equation}
\raisebox{-1.2cm}{\begin{tikzpicture}[line cap=round, scale=0.6,
    v/.style={circle, fill=vertexcol, inner sep=1.2pt},
    e/.style={edgecol, line width=0.6pt}]

  \begin{scope}
    \foreach \a/\b in {0/1,1/2,2/3,3/4} \draw[e] (\a,0) -- (\b,0);
    \foreach \a in {0,...,4} \node[v] at (\a,0) {};
    \node at (2,-2) {$\mathrm{Aut}\cong S(2)$};
  \end{scope}

  \begin{scope}[shift={(6,0)}]
    \draw[e] (0,0) -- (-1,1);
    \draw[e] (0,0) -- (-1,-1);
    \draw[e] (0,0) -- (1.2,0) -- (2.4,0);
    \foreach \p in {(0,0),(-1,1),(-1,-1),(1.2,0),(2.4,0)} \node[v] at \p {};
    \node at (0.7,-2) {$\mathrm{Aut}\cong S(2)$};
  \end{scope}

  \begin{scope}[shift={(11,0)}]
    \foreach \ang in {45,135,225,315} \draw[e] (0,0) -- (\ang:1.4);
    \foreach \ang in {45,135,225,315} \node[v] at (\ang:1.4) {};
    \node[v] at (0,0) {};
    \node at (0,-2) {$\mathrm{Aut}\cong S(4)$};
  \end{scope}
\end{tikzpicture}}\label{eq:115}
\end{equation}
This explains the $t_5=\frac12+ \frac12 + \frac1{24}$ term in the sequence 
$$
t_1=1, \quad t_2=\frac12\,, \quad t_3=\frac12, \quad 
t_4=\frac{2}{3}, \quad t_5=\frac{25}{24}\,, \quad \dots \,. 
$$
Let $T(z) = \sum_n t_n z^n$ be the generating function\footnote{What
  would be the similar generating functions for the counts of finite
  sets, up to isomorphism?}. To write
an equation for this sum, we can choose one vertex of a tree to be its
``root'', which is like choosing a marked point on a Riemann surface,
see the red dot in \eqref{eq:101}. 
Let $R(z)  = \sum_n r_n z^n$ be the generating functions for the
rooted trees, up to isomorphism. The reader will have fun seeing that
\begin{equation}
  \label{eq:102}
  R(z) = z \frac{d}{dz} T(z) \,, \quad T(z) = R(z) - \frac12 R(z)^2
  \,, 
\end{equation}
from which it follows that $t_n = n^{n-2}/n!$. See Appendix
\ref{A_trees}. The functions $T(z)$ and
$R(z)$ are series expansions at the point $z=0$ and the relations
\eqref{eq:102} do not take us away from the vicinity of this point.
As a result, they are equivalent to polynomial relations between the
coefficients.

The GW/DT correspondence is \emph{not} like this. The DT side
is a series around $z=0$, which is known or expected to converge
for $|z|<1$ in the complex plane. To get the GW counts, we should
expand the result at the point $u=0$, which means $z=1$. If the point
$z=1$ were inside the radius of convergence, then each GW count would be
a sum of contributions of all DT counts. However, $z=1$ is on the
boundary of the radius of convergence and, in fact, the presence of
the $u^{2g-2}$ terms with $g\le 0$ indicates a pole of finite order at
$z=1$. This looks like a real issue, but the conjectural rationality
of the DT series saves the day\footnote{Hilbert schemes are \emph{not}
  orbifolds, and in the absence of equivariance or relative conditions
DT counts are integers. It is a classical theorem of Fritz Carlson
\cite{FritzC}, that a series with integer coefficients and radius of
convergence 1 is either a rational function or has the unit circle as
its natural boundary. The latter will prevent it from being analytic in a
punctured neighborhood of $z=1$ and thus rationality is really forced
by the shape of the conjectural GW/DT correspondence.}. In fact, once one establishes or
guesses the degree of the rational function, it is enough to compute
finitely many coefficients of $z$ to find it, and this gives all
remaining DT coefficients and all GW counts.

\section{It does\textsuperscript{*}}

\starfootnotetext{for many 3-folds $X$, and conjecturally for all}

  \subsection{}

The idea of moduli spaces is closely related to the idea of \emph{families}
of objects. Let us  go back to our very first moduli space --- the moduli space 
$\cM_\triangle$ of triangles.  What is a curve in $\cM_\triangle$? It is a
1-dimensional family of triangles, which may be pictured as in
\eqref{eq:106} 
\begin{equation}
  \label{eq:106}
  \raisebox{-1.5 cm}{\begin{tikzpicture}[x=2.5cm, y=2.5cm, scale=0.8, line join=round, rotate=70]
  \foreach \i in {0,...,10} {
    \pgfmathsetmacro{\t}{\i/10}
    \pgfmathsetmacro{\g}{0.1+\i/10*0.8}         
    \draw[color={rgb,1:red,0;green,\g;blue,1}, thick]
      ({-\t/2},{-\t/2}) -- (1,{-\t*\t}) -- (0,{1+\t*\t}) -- cycle;
  }
\end{tikzpicture}}
\end{equation}
In \eqref{eq:106}, we interpret triangles as polygonal curves. 
One can assemble all these curves into a surface $\cX$, in which the 3rd
coordinate is given by the parameter of the family 
\begin{equation}
  \label{eq:107}
  \raisebox{-1.5cm}{\begin{tikzpicture}
    \begin{scope}
     [xshift=-2cm, yshift=-0.5cm,x={(-0.8cm,-1.2cm)}, y={(2.2cm,-0.2cm)}, z={(0cm,2.6cm)}, line
      join=round,scale=0.6] \foreach \i in {0,...,10} {
        \pgfmathsetmacro{\t}{\i/10}
        \pgfmathsetmacro{\g}{0.1+\i/10*0.8} 
        \draw[color={rgb,1:red,0;green,\g;blue,1}, thick] (
{-\t/2},{-\t/2},\t) -- (1,{-\t*\t},\t) -- (0,{1+\t*\t},\t) -- cycle;
}
\end{scope}
\draw[->] (0,0)--(2,0) node[midway, below] {$\pi$};
\draw[ultra thick] (3,-1)--(3,1);
\node[left] at (-4,0) {$\cX$};
\node[right] at (3,0) {$B$};
\end{tikzpicture}} 
\end{equation}
The members of the family \eqref{eq:106} are fibers of
the projection $\pi$  to the third
coordinate in \eqref{eq:107}.
The same logic applies to maps $f: B\to \cM_\triangle$ for
arbitrary $B$. The hypersurface 
\[
  \cX = \{(x,b), x \in f(b) \} \subset \R^2 \times B \,,
\]
assembles all triangles parametrized by $B$ and comes with a
natural projection $\pi$ to the $B$-factor. The
fiber $\pi^{-1}(b)$ is precisely the triangle $f(b)$.
In general, when mathematicians talk about a family
of triangles, curves, manifolds etc., being parametrized by points of $B$, they imagine
a map $\pi: \cX \to B$, the fibers of which are the
objects being parametrized.

Several remarks about this are in order. First, mathematicians like to
visualize $\pi$ as projecting down, and they call $B$ the \emph{base}
of the family. Second, some assumptions need to be made about $\pi$ to ensure that the fibers change
continuously (or smoothly,  holomorphically etc.). Third, the
relation between families $\pi:\cX \to B$ and maps $f:B \to
\cM_{\textup{fibers}}$, where $\cM_{\textup{fibers}}$ is some moduli
space of fibers, starts getting
more complicated once the fibers start having nontrivial
automorphisms. And, finally, whether or not studying families $\pi$
can be usefully translated into studying maps to some moduli space $\cM_{\textup{fibers}}$,
interesting families still tightly constrain each
other, making the family viewpoint a very productive one. 

\subsection{}
The usual definition of a family of smooth $3$-folds is a smooth
map $\pi: \cX \to B$ to a smooth base $B$, such that the fibers
of $\pi$ are 3-dimensional. Gromov-Witten theory \emph{works}
in families and it associates to $\pi$ a moduli space
$\cMb_{g}(\pi)$, parametrizing curves $C$ with a map $f:C\to \cX$
such that the composition $\pi\circ f$ is constant. In other words,
all of $f(C)$ lies in one fiber of $\pi$. By construction, we have
\begin{equation}
  \label{eq:108}
  \xymatrix{
    \cMb_{g}(\pi^{-1}(b)) \quad \ar@{^{(}->}[rr]\ar[d]&& \cMb_{g}(\pi)
     \ar[d]^{\pi\circ f}\\
   b \quad \ar@{^{(}->}[rr]^{\iota_b} && B \,, 
    }
\end{equation}
meaning that the spaces $\cMb_{g}(\pi^{-1}(b))$ naturally form a family
over the base $B$. This family, in general, is \emph{not} continuous.
A curve in one fiber may \emph{fail} to deform to nearby fibers. This
is the whole point of facing \emph{obstructions} in deformation
theory. The virtue of virtual classes is their ability to handle
obstructions uniformly. For example, Behrend and Fantechi, working
in the algebraic setting, define \cite{BF97} 
\begin{equation}
  \left[\cMb_{g}(\pi)\right]_{\textup{virtual}} \in
  \cA_{\textup{vir dim}+\dim B}(\cMb_{g}(\pi))\otimes_{\Z}\Q
\label{eq:110}
\end{equation}
where, for any $\cM$, one defines\footnote{The groups \eqref{eq:112}
  are called \emph{Chow groups}. We will have little use for them in
  these notes, but \emph{Chow varieties}, which are of distinctly different flavor, will be of great importance. To avoid confusion,
  we use the longer name rational equivalence classes to refer to
  elements of $\cA_n(\cM)$.} 
\begin{equation}
  \label{eq:112}
  \cA_{n}(\cM) = \frac{\textup{$n$-dimensional cycles in
    $\cM$}}{\textup{rational equivalence}}\,.
\end{equation}
The numerator in \eqref{eq:112} is a $\Z$-linear combination of
algebraic subvarieties $Z_i \subset \cM$ of dimension $n$,
and one needs to pass to rational equivalence classes
in
\eqref{eq:110} because forcing a curve to lie in a given 3-fold
is an \emph{excess intersection} problem. People use this phrase 
when their equations cut out a subvariety of larger dimension
than the number of unknowns minus the number of equations.
The virtual cycle is a cycle of the expected dimension, but it is 
only defined up to rational equivalence. 

John
Pardon works outside of the algebraic setting, and for him 
\href{https://en.wikipedia.org/wiki/Homology_(mathematics)}{homology}
groups replace the groups \eqref{eq:112}. For an algebraic variety
$\cM$, there is a natural map
\begin{equation}
  \label{eq:116}
  \cA_n(\cM) \to \HBM_{2n}(\cM)\,, 
\end{equation}
where the superscript here refers to Armand Borel and John Moore.
They introduced their version of homology, also known as homology
with closed support, in 1960 \cite{BM60}. There is no difference with ordinary
homology if $\cM$ is compact but, in general, this is the right
group to receive the map in \eqref{eq:116}. 
As we will see, figuring
out the correct homological home for the virtual class in
Pardon's most general setup is, actually, rather involved.

Going back
to the virtual class in \eqref{eq:110}, it 
can be pulled back via $\iota_b$ in \eqref{eq:108} for any smooth
point $b$ of the base $B$, giving
\begin{equation}
  \label{eq:109}
  \iota^!_b \left[\cMb_{g}(\pi)\right]_{\textup{virtual}}  =
  \left[\cMb_{g}(\pi^{-1}(b))\right]_{\textup{virtual}} \,. 
\end{equation}
Schematically, this situation, when one class on the total space of the
family induces a class in every fiber, may be
pictured as in \eqref{eq:105fam}
\begin{equation}
  \label{eq:105fam}
  \raisebox{-2cm}{\includegraphics[height=100pt]{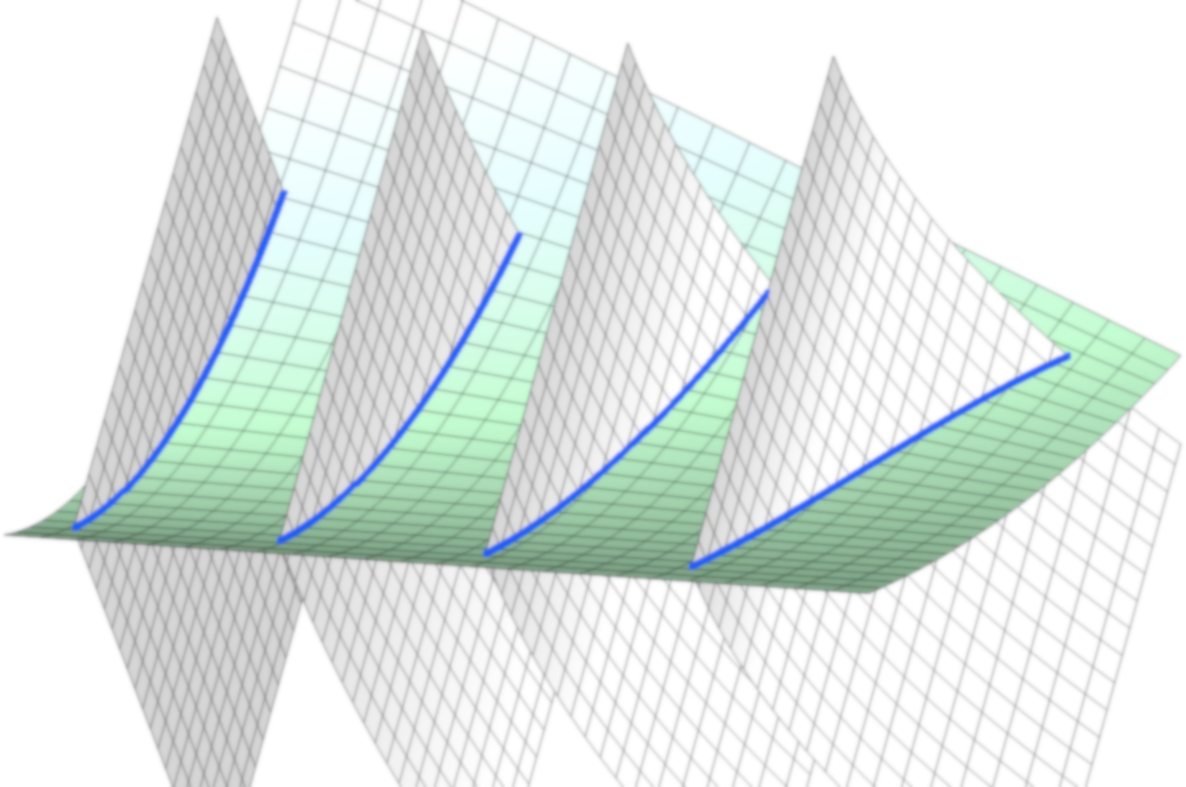}}
\end{equation}
Bear in mind, however, that the actual, not virtual, dimension of the fibers
in \eqref{eq:110} may jump, contrary to what \eqref{eq:105fam} may be
suggesting.
An important consequence of this construction is the \emph{deformation
  invariance} of counts, schematically
\begin{equation}
  \label{eq:113}
  \int_{\left[\cMb_{g}(\pi^{-1}(b))\right]_{\textup{virtual}}} \dots =
  \int_{\left[\cMb_{g}(\pi^{-1}(b'))\right]_{\textup{virtual}}} \dots
\end{equation}
as long as $b$ and $b'$ lie in the same connected component of the
base $B$ and the enumerative constraints
indicated by dots in \eqref{eq:113} are defined for the whole
family. 

Richard Thomas established parallel foundations on the DT side in 
\cite{ThCass}.

\subsection{}

A very special case of the previous construction are the equivariant
counts. In the simplest example of a 3-fold $X$ with an action of the
group $\Ct$, we can form the family
\begin{equation}
  \label{eq:111}
  \cX = ( X \times (\C^{n+1} \setminus \{0\}))/\Ct
  \xrightarrow{\quad \pi \quad} (\C^{n+1} \setminus \{0\})/\Ct =
  \C\bP^{n} = B \,, 
\end{equation}
where $\Ct$ acts on $ X \times (\C^{n+1} \setminus \{0\})$
diagonally. 
Each fiber of \eqref{eq:111} is isomorphic to $X$, but these fibers
are globally
twisted over the base $B$.

To define the equivariant counts, we need some enumerative
constraints defined in the whole family. For example,
we may require curves to meet 
a $\Ct$-fixed point of $X$. We take
the virtual class $\left[\cMb_{g}(\pi)\right]_{\textup{virtual}}$,
intersect it with constraints, and project the resulting cycle
to the base $B\cong \C\bP^{n}$. This gives an element of 
$$
\bigoplus_{k=0}^{n} \cA_k(\C\bP^{n}) \otimes_\Z\Q \cong \Q[h]/h^{n+1},
\quad h=\left[ \C\bP^{n-1} \right]\,, 
$$
where the multiplication operation is the intersection of cycles.
This is how equivariant counts become polynomials. Note that
the choice of $n$ in \eqref{eq:111} is arbitrary and taking
the limit $n\to\infty$ is the natural thing to do. By the same
mechanism, for
a group of the form
\begin{equation}
  \label{eq:113b}
  T = (\Ct)^r 
\end{equation}
equivariant counts are polynomials in $r$ variables.

\subsection{}

There is a very powerful principle of \emph{localization} for
$T$-equivariant counts. In a certain precise sense, only those curves
that are 
\emph{fixed} by the action of $T$ contribute to the equivariant
counts. Their contributions involve the information about
the action of $T$ on both the 
deformation and obstruction spaces, see \cite{GP99}.
The $T$-fixed curves in $X$ are often very constrained. In particular,
\begin{itemize}
\item[(1)] the image $f(C)$ must be a union of $T$-orbits of dimension $0$
  and $1$, 
\item[(2)] any irreducible component $C_i$ of $C$ mapping nontrivially
must be isomorphic to $\C\bP^1$, with the map given by $f(z) = z^{m_i}$
on it. 
\end{itemize}
In the most constrained \emph{toric} case, $X$ has finitely many $T$-orbits. 
For example, $X=\C\bP^3$ is a toric 3-fold, with $T$ scaling
homogeneous coordinates arbitrarily. There is a nice
combinatorial way to visualize toric 3-folds as polytopes and
it associates a tetrahedron to $\C\bP^3$. Its faces of different
dimensions correspond to $T$-orbits, the closures of which
are the coordinate points, lines, planes, and all of $X$. 
\begin{equation}
\label{eq:118}
\raisebox{-1.5cm}{
 \begin{tikzpicture}[scale=1.2] 

\begin{scope}[x=1cm,y=1cm,line cap=round,line join=round,
  visible/.style={draw=black,line width=.65pt},
  hidden/.style={draw=black!55,line width=.45pt,dash pattern=on 2pt off 2pt}]
\coordinate (v0) at (-0.00000,-1.27500);
\coordinate (v1) at (1.32621,-0.51616);
\coordinate (v2) at (-1.32621,-0.51616);
\coordinate (v3) at (-0.00000,0.8);
\draw[hidden] (v1)--(v2);
\draw[] (v0)--(v2) (v2)--(v3);
\draw[visible,clr2] (v0)--(v3)--(v1)--cycle; 
\end{scope}

\begin{scope}[xshift=4cm, x=1cm,y=1cm,line cap=round,line join=round,
  visible/.style={draw=black,line width=.85pt},
  hidden/.style={draw=black!55,line width=.45pt,dash pattern=on 2pt off 2pt}]
\coordinate (v0) at (-0.00000,-1.27500);
\coordinate (v1) at (1.32621,-0.51616);
\coordinate (v2) at (-1.32621,-0.51616);
\coordinate (v3) at (-0.00000,0.8);
\coordinate (v30) at (-0.00000,0.4);
\coordinate (v32) at (-0.172,0.629);
\coordinate (v31) at (0.172,0.629);

\begin{scope}[yshift=0.8cm,line cap=round, line join=round, thick, clr2, rotate=90,scale=0.3]
  \draw (0,0) ellipse (1.75 and 0.96);
  \begin{scope}[shift={(0,0.117)}]
    \draw (-1,0.1) .. controls (-0.333,-0.467) and (0.333,-0.467) .. (1,0.1);
    \draw (-0.6,-0.172) .. controls (-0.2,0.176) and (0.2,0.176) .. (0.6,-0.172);
  \end{scope}
\end{scope}

\draw[hidden] (v1)--(v2);
\draw[] (v0)--(v1) (v0)--(v2);
\draw[visible, clr2] (v0)--(v30) (v2)--(v32) (v1)--(v31);
\node[circle, fill=clr1, inner sep=0.8pt] at (v30) {}; 
\node[circle, fill=clr1, inner sep=0.8pt] at (v31) {}; 
\node[circle, fill=clr1, inner sep=0.8pt] at (v32) {}; 
\end{scope}

\end{tikzpicture}
}
\end{equation}
Figure \eqref{eq:118} provides a visualization of two different elements
of $\cM_{1}(\C\bP^3,3)^T$. One is our old friend --- the union of
three coordinate lines in one of the coordinate planes. The other
has 4 irreducible components: an elliptic curve joined at nodes
with 3 copies of $\C\bP^1$. The map $f$ shrinks the elliptic curve
to  a $T$-fixed point, while mapping the rational components to the
coordinate axes. The total contribution of $f$ factors, in a certain precise sense,
into contributions of components collapsed by $f$ and those mapped
to the coordinate lines. 
These two types of contributions are called the \emph{equivariant
  vertices} and edges, respectively,
the latter being rather elementary in both GW and
DT contexts. In particular, to prove the primary GW/DT
correspondence for toric varieties, it is enough to match the
equivariant vertices on both sides.
See \cite{Takagi} for more on this. 

\subsection{}
Equivariant localization gives one way to break curve counts into 
simpler pieces. Another way to do it is to use \emph{degeneration
  formulas} \cite{Li02,LW15}, and this goes as follows. Suppose
the total space $\cX$ of a family $\pi: \cX \to B$ of 3-folds is
smooth, but some fibers are unions of smooth 3-folds $X_i$ along
smooth divisors $D_{ij}$. The local model for this is
\begin{equation}
  \cX = \C^4 \xrightarrow{\quad x_1 x_2 \quad} \C = B\label{eq:112_}
  \end{equation}
which may be pictured as in 
\eqref{eq:105b}
\begin{equation}
  \label{eq:105b}
  \raisebox{-2cm}{\includegraphics[height=100pt]{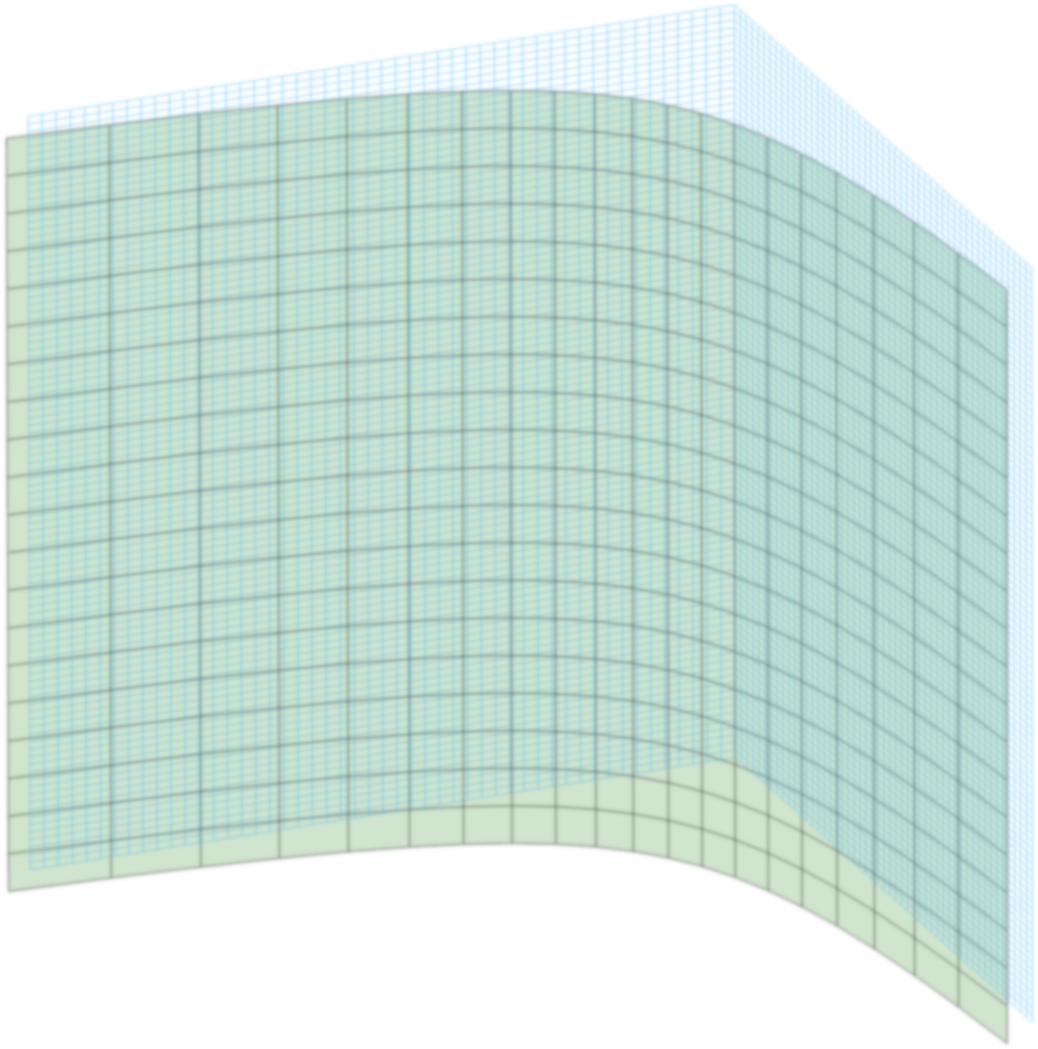}}
\end{equation}
Its fiber over $0\in B$ is the union of $X_1=\{x_1=0\}$ and
$X_2=\{x_2=0\}$ along $D_{12}=\{x_1=x_2=0\}$.
Degeneration formulas allow one to glue curve counts in $X$
from curve counts in individual $X_i$'s relative to the divisors $D_{ij}$.

While explaining relative counts will be left outside the scope of
these notes\footnote{The lectures \cite{Takagi} have some discussion of them.},
the conjectural correspondence between relative conditions in
GW and DT theory has a very simple form. Deformation invariance,
gluing formulas, and equivariant localization
allow one to break up the enumerative problem for $X$ into certain simpler
pieces, which can be then analyzed separately. Thus one can 
deduce the GW/DT correspondence for certain broad
classes of varieties $X$ from its validity in a finite number of
model geometries. John Pardon expanded this toolbox dramatically,
as we will see below.

\subsection{} 

Of particular importance in the above program are
the cases when $X$
fibers in surfaces $S$ over a curve $Y$
\begin{equation}
  \label{eq:100}
  \xymatrix{
    S \ar@{^{(}->}[r] & X \ar[d] \\
    & Y\,, 
    } 
  \end{equation}
  the fiber $S$ belongs to a certain very special class of surfaces 
  \[
   A_n = \textup{minimal resolution of }\{xy=z^{n+1}\}\,, \quad A_0
   \cong \C^2, A_1 = T^*\bP^1\,, \dots \,.
  \] 
  While the fibers $S$ are not compact, they admit an action of a torus,
  in fact a 2-dimensional torus, and this makes the equivariant counts
  well-defined. For $n=0$, these geometries are called \emph{local curves}. They
  are total spaces of the normal bundle $N_{X/Y}$ to a smooth curve $Y$
  inside some
ambient 3-fold. For $n>0$, the exceptional locus of the resolution is
a chain of rational curves. The surface $S$ having very few curves
makes for a controlled and manageable geometry of curves in
the 3-fold $X$. The resulting GW/DT curve
counting can be organized in a very nice fashion using representation
theory of the Lie algebra $\widehat{\mathfrak{gl}}(n+1)$, see
\cite{Takagi}.

Historically, the $n=0$ local curves case was done first by Bryan and Pandharipande on the GW side \cite{BrPand} and by 
\cite{OP5} on the DT side. The  $n>0$ case was built upon this foundation
later by Maulik and Oblomkov \cites{Maulik:An, MO:An, MO:DT}.
I think if one wanted to redo this analysis now in a \emph{vingt ans apr\`es}
spirit, it is better to take $n=1$ as the logical starting point
\footnote{On the DT side, there is a very powerful move that has
  to do with counting of sheaves of rank $r>1$, and already the $r=2$
  case gives an easy shortcut to final answers. This move is not available
  on the GW side, but having $A_n$-fibers is in a certain precise sense
  a mirror situation to having sheaves of rank $r=n+1$.}.

From the GW/DT identification of the geometries \eqref{eq:100},
the paper \cite{MOOP} deduces the identification of equivariant
vertices, which are the key building block in localization formulas for
curve counts in toric varieties\footnote{Equivariant vertices are
  equivariant generalizations of the topological vertex of \cite{AKMV},
  and the topological vertex conjecture is established at this point
  as a corollary}. This proves GW/DT correspondence for primary
insertions for all toric varieties. Many other $X$ can be reduced
to toric varieties by degeneration and the corresponding program
was successfully carried out by Pandharipande and Pixton
\cites{PP1,PP2,PP3,PP4,PP5}. At the technical heart of this work is a mechanism
for exchanging relative insertions, which are used in degeneration
formulas, for nonrelative ones. The quintic threefold $X_5$, that is, a
threefold cut out by an equation of degree $5$ in $5$ homogeneous
coordinates is an example of a target $X$ for which Pandharipande and
Pixton proved the GW/DT correspondence. For decades, this $X_5$ has been a classic
hard test case for enumerative geometers. By having a more
elaborate degeneration scheme, one can certainly imagine pushing the
PP approach further and further.

John Pardon's paper \cite{JP4} takes the \emph{divide et impera} 
approach to a whole different level. He sets up a scheme in which
he can deform neighborhoods of individual curves in $X$ essentially 
independently of each other. This lets him break up $X$ very easily,
and reduce everything to the case of local curves, that is,
the case $n=0$ in \eqref{eq:100}. The only technical assumption
he needs to make is on the sign of the first Chern class $c_1(X)$,
the quantity that appears in the virtual dimension formulas
\eqref{eq:26} and \eqref{eq:26DT}. Pardon's argument requires
that $\int_Z  c_1(X)   \ge 0$ for all curves in $Z\subset X$. An important
special case is $c_1(X)=0$, which is known as the \emph{Calabi-Yau}
condition. For example, the quintic threefold $X_5$ is a Calabi-Yau
threefold.

\subsection{}
To explain Pardon's approach, we first need to explain in what
sense the GW/DT correspondence is conjectured to work ``over Chow''. 
Given a map  $f:C\to X$, let 
$$
f(C) = \bigcup_i Z_i
$$
be the decomposition of the image $f(C)$ into irreducible
components $Z_i$. The map $f$ need not be
injective and the generic point of $Z_i$ may have
$d_i\ge 1$ preimages in $C$. In particular, this means
$$
\deg f  = \sum d_i \deg Z_i \,. 
$$
Here, and in what follows, we interpret degrees
$$
\deg Z_i \in H_2(X,\Z)
$$
as the homology classes of $Z_i$. We will denote by
$$
(c_1(X), \deg Z) = \int_Z c_1(X)
$$
the pairing between these homology classes and the first Chern class
of $X$.

By definition, an effective 1-\emph{cycle} $Z$ in $X$ is a formal sum of
irreducible curves \footnote{including the empty sum}. We indicate
repeated terms in
these sums by coefficients. Effective cycles are classified by
a certain algebraic variety $\Chow(X)$, called the Chow variety of
$X$. It has a component $\Chow(X,d)$ for each degree $d$.
Setting
\begin{equation}
  \label{eq:82}
  \cycle(f) = \sum d_i \, Z_i \in \Chow(X) 
\end{equation}
gives a well-defined map
\begin{equation}
  \label{eq:87}
  \cycle: \cMb_g(X,d) \to \Chow(X,d) \,,
\end{equation}
which forgets the genus and many other details of the map, such
as collapsed components, ramification points etc.

We may
replace the integration over all of $\cMb_g(X,d)$ by the integration over the fibers
of the map \eqref{eq:87} and, since the map \eqref{eq:87}
forgets the genus, we can also sum up the contribution of
all genera, weighted by $u^{2g-2}$. What does this mean
to integrate over the fibers of the map to $\Chow(X)$?
This works just like our discussion of equivariant counts. 
Switching to homology, the
virtual class of $\cMb_g(X,d)$ is a certain distinguished
Borel-Moore homology
class in the moduli space\footnote{Instead of following the arrow in
  \eqref{eq:116},  one can \emph{lift} the virtual classes to K-theory
  and beyond. While lots is known about K-theory lifts on both sides,
  the paths of GW and DT seem to diverge there, as far as I know.}. Imposing
enumerative conditions amounts to taking the 
\href{https://en.wikipedia.org/wiki/Cap_product}{cap product} of the
virtual class with the cohomology class defined by enumerative
conditions. Finally, one pushes the
resulting homology class of smaller dimension forward under
\eqref{eq:87}.

There is a parallel procedure on the DT side, and with this
reformulation one can see both sides of the GW/DT correspondence
\eqref{eq:86} as an equality of generating functions for certain
homology classes in the Chow variety.

Incidence
conditions are pulled back from the Chow variety and thus to
establish the GW/DT correspondence for incidence conditions (also
known as primary insertions) it is
enough to work with pushforwards\footnote{Pardon's actual
  argument is for the Pandharipande--Thomas analog of \eqref{eq:103}.}
\begin{align}
\langle \, \, \rangle_{\GW\to\Chow}&= \textup{prefactor} \sum_g u^{2g-2} \cycle_*\left(
        \left[\cMb_g(X)_{\textup{disconnected}}\right]_{\textup{virtual}}\right) \label{eq:103-1}
  \\ 
\langle \, \,\rangle_{\DT\to\Chow} &= \textup{prefactor} \sum_\chi (-z)^\chi\cycle_*\left(
        \left[\Hilb(X,\chi)\right]_{\textup{virtual}}\right)
\label{eq:103}
\end{align}
of only the 
virtual classes themselves. The series in \eqref{eq:103} are 
functions of $u$ and $z$, respectively, valued in the
group
\begin{equation}
\Pi(X) = \bigoplus_{d\in H_2(X,\Z)}
H^{\textup{BM}}_{2(c_1(X),d)}(\Chow(X,d))\,. \label{eq:114}
\end{equation}
We will call the objects \eqref{eq:103-1} and \eqref{eq:103} the enumerative
cycles in the Chow variety.

\subsection{}

Pardon's first key idea is to exploit the compatibility between the
enumerative cycles for different $X$. The formation of $\Chow$ varieties works in families, which means that
for every family $\pi$ we get a
family 
\begin{equation}
  \label{eq:100b}
  \Chow\left(\raisebox{0.64cm}{\xymatrix{
        X \,\, \ar@{^{(}->}[r] \ar[d]&
        \cX \ar[d]^{\pi} \\
    b \,\,\ar@{^{(}->}[r] &B 
  }}\right)
  \quad = \quad 
  \raisebox{0.64cm}{\xymatrix{
     \Chow(X) \,\, \ar@{^{(}->}[r] \ar[d]&
      \Chow(\pi) \ar[d] \\
   b \,\,\ar@{^{(}->}[r]   & B\,, 
  }}
  \end{equation}
  of Chow varieties over the same base $B$. The variety
  $\Chow(\pi)$ parametrizes
  cycles in the fibers of $\pi$.
  Further, given a map  $\Phi$ of families, we get a map of Chow varieties
  $\Chow(\Phi)$ in the same direction
\begin{equation}
  \label{eq:100c}
  \Chow\left(\raisebox{0.64cm}{\xymatrix{
        \cX'\ar[d]_{\pi'} \ar[r] \ar[d] \ar@{}[dr]|{\Phi}&
        \cX \ar[d]^{\pi} \\
    B' \ar[r] &B 
  }}\right)
  \quad = \quad 
  \raisebox{0.64cm}{\xymatrix{
     \Chow(\pi')  \ar[r] \ar[d] \ar@{}[dr]|{\Chow(\Phi)}&
      \Chow(\pi) \ar[d] \\
   B' \ar[r]   & B\,. 
  }}
\end{equation}
  Pardon builds a theory in which enumerative cycles are
  \emph{contravariant}
  \begin{equation}
    \label{eq:1}
    \Chow(\Phi)^* \langle \, \, \rangle_{\pi}  = \langle \, \, \rangle_{\pi'}
  \end{equation}
  with respect to \emph{two} kinds of maps. 
 
The first case is when $\Phi$ is an \emph{open inclusion}.
This case works beautifully. On the one hand, 
the virtual class, and whole deformation theory from which it is built, only cares about the
geometry $X$ in the immediate vicinity of the curves being
enumerated. On the other hand, the groups $H^{\textup{BM}}$ have a natural pullback operation
with respect to open inclusions.

The other kind of functoriality Pardon needs is with respect to
restriction to a closed subset $B' \subset B$. This presents an
issue, as the groups $H^{\textup{BM}}$ do not have such functoriality,
and in \eqref{eq:109} we relied on smoothness of the base
$B$ to pullback the virtual class via $b\to B$. For what follows,
it would be much too restrictive to work over smooth bases,
but Pardon circumnavigates this difficulty by introducing certain 
different groups, which we will denote by $\Pi(\pi)$ in his honor.
Approximately, these are
the cohomology groups of the base $B$ with coefficients in
the $H^{\textup{BM}}$-groups of the fiber.

The groups $\Pi(\pi)$ contain the enumerative cycles and
have the sought restriction properties. By construction,
this makes enumerative cycles live in the limit 
  \begin{align}
    \label{eq:104}
   \langle \, \, \rangle  \in  \Pi(\textup{all}) = \varprojlim  \Pi(\pi)
  \end{align}
  where the maps between different families are open
  inclusions and pullbacks by inclusion of bases.

  \subsection{}

  In addition to being an abelian group, \eqref{eq:104} is
  naturally a \emph{bialgebra}, which provides additional
  tools for investigating its structure. By construction, the Chow variety is an algebraic semigroup, the operation being
  addition of cycles. The pushforward by addition in Chow
  makes each $\Pi(\pi)$ an algebra.

  There is also a coalgebra structure $\Delta$, for which the
  enumerative cycles are \emph{group-like}, which means
  \begin{equation}
    \label{eq:117}
    \Delta \langle \, \, \rangle  = \langle \, \, \rangle  \otimes
    \langle \, \, \rangle \,. 
  \end{equation}
  To see it, observe that the limit \eqref{eq:104} maps
  to all possible $\Pi(\pi)$. Given two families $\pi_1$ and $\pi_2$,
  we may define
  \[
  \pi_1 \sqcuptimes \pi_2:  \cX_1 \times  B_2 \sqcup B_1 \times \cX_2
  \to B_1 \times B_2 \,. 
\]
The base of this family is the product of the bases, while its fibers
are disjoint unions of fibers. We have 
  \[
    \Pi(\pi_1 \sqcuptimes \pi_2) = \Pi(\pi_1) \otimes \Pi(\pi_2)
  \]
  whence the map
  \[
   \Delta: \Pi(\textup{all}) \to  \Pi(\textup{all}) \otimes
   \Pi(\textup{all}) \,.
 \]
 There is also the bialgebra $\Pi^*(\textup{all})$, in which
 the universal enumerative conditions live. Its definition and
 properties are dual to those of $\Pi(\textup{all})$. Actually, Pardon
 is focusing on this dual bialgebra in \cite{JP4}. 
  
  \subsection{}

  Pardon considers 3-folds $X$ with $c_1(X)\ge 0$.
  Restricting the above construction to just such
  3-folds gives a slightly different bialgebra
  \begin{equation}
    \label{eq:3}
    \bPi= \Pi(\textup{all 3-folds with $c_1(X) \ge 0$})  \,. 
  \end{equation}
  Pardon's next important idea is that \eqref{eq:3}, when
  properly understood, is quite small and, in particular, completely
  determined by how it restricts to local curves! 

  This is a recurring theme in mathematics that a very strict
  order can be brought to a bewildering mass of data when
  all the compatibilities between the different parts of the
  data are taken into consideration. For instance, something
  similar in spirit has been happening in the same Gromov-Witten
  theory, but viewed from a different angle. A cycle map sends $f:C \to X$ to its image in $X$, counting multiplicity.
  Instead, we can forget $f$ altogether and push forward the
  virtual classes to the orbifold $\cMb_{g,n}$ classifying pointed
  curves. These will satisfy natural compatibility conditions
  for different $g$ and $n$, stemming from the fact that
  the boundary $\cMb_{g,n} \setminus \cM_{g,n}$ is formed by
  nodal curves, which are glued from curves of smaller genus.
  The totality of these compatibility conditions is collected in the
  axioms of a \emph{cohomological field theory} \cite{KM94}, and very strong
  structural results about CohFTs have been obtained in
  what may be called Givental-Teleman theory \cite{Givental01,Teleman12}. See e.g.\
  \cite{Pand:CohFT} for a recent survey.

  \subsection{}

\definecolor{squareA}{RGB}{0,140,255}    
\definecolor{squareB}{RGB}{0,140,60}     
\definecolor{diagcol}{RGB}{0,0,255}    

  To show that the group \eqref{eq:3}  is small,
  Pardon first uses a certain \emph{graph trick}, which
  allows him to provide every 1-cycle $Z\subset X$ with its
  own deformation directions. This happens on the side of the dual Pardon
  bialgebra $\bPi^*$ of insertions, that is, enumerative
  conditions. Let $\Chow(\pi)\to B$ be a family of Chow varieties and
  let $\kappa$ be an enumerative condition that cuts down $\Chow(\pi)$
  to some compact set $K$. We start with a totally innocent
  modification of this insertion. We take a direct product of our original family with some $\R^N$ 
  \begin{equation}
  \Chow(\pi) \times \R^N \xrightarrow{\quad \pi_N \quad} B \times
  \R^N\,, \label{eq:120}
\end{equation}
  and replace $\kappa$ with
  $\kappa \boxtimes \pt$. This means we require our curves to
  lie over a given point $0\in \R^N$ and satisfy $\kappa$. Clearly,
  this does not change the curve counts at all. In other words, $\kappa$
  and $\kappa \boxtimes \pt$ are equal as elements of the dual
  Pardon algebra $\bPi^*$. Now imagine that
  $N$ is so large that we can find an embedding $f: K \to \R^N$, as in
  \eqref{eq:119}. 
  \begin{equation}
    \label{eq:119}
\raisebox{-3cm}{
\begin{tikzpicture}[scale=1.6, line join=round]
  \begin{scope}[cm={1,-0.3,1,0,(0,0)}, squareA]   
    \draw[thick] (0,0) -- (2,0) -- (2,2) -- (0,2) -- cycle;
    \begin{scope}[shift={(1,1)}, rotate=45, scale=0.5]
      \draw[thick, smooth, samples=200, domain=0:360, variable=\s]
        plot ({cos(\s)}, {3*cos(\s)*sin(\s)});
    \end{scope}
  \end{scope}
  \begin{scope}[cm={-0.3,0.6667,0.3,0.6667,(0,0)}, squareB]   
    \fill[opacity=0.2] (1,1) circle ({sqrt(2)});   
    \begin{scope}[shift={(1,1)}, rotate=45, scale=0.5]
      \draw[thick, smooth, samples=200, domain=0:360, variable=\s]
        plot ({cos(\s)}, {3*cos(\s)*sin(\s)});
    \end{scope}
  \end{scope}
  \begin{scope}[cm={1,0.3667,1,0.6667,(0,0)}, diagcol]
    \begin{scope}[shift={(1,1)}, rotate=45, scale=0.5]
      \draw[thick, smooth, samples=200, domain=0:360, variable=\s]
        plot ({cos(\s)}, {3*cos(\s)*sin(\s)});
    \end{scope}
  \end{scope}
  \begin{scope}[shift={(1.2929,-0.1939)}]
    \begin{scope}[cm={-0.3,0.6667,0.3,0.6667,(0,0)}, squareB]
      \fill[opacity=0.2] (1,1) circle ({sqrt(2)});
      \begin{scope}[shift={(1,1)}, rotate=45, scale=0.5]
        \draw[thick, dotted, smooth, samples=200, domain=0:360, variable=\s]
          plot ({cos(\s)}, {3*cos(\s)*sin(\s)});
      \end{scope}
    \end{scope}
  \end{scope}
  \fill[squareB] (0,0.8619) circle (1.2pt);
  \fill[squareA] (1.2929,-0.1939) circle (1.2pt);
  \fill[diagcol] (1.2929,0.6680) circle (1.2pt);
  \draw[->, >=stealth, thick, shorten <=3pt, shorten >=3pt] (0,0.8619) -- (1.2929,0.6680);
  \begin{scope}[shift={(2.7071,-0.4061)}]
    \begin{scope}[cm={-0.3,0.6667,0.3,0.6667,(0,0)}, squareB]
      \fill[opacity=0.2] (1,1) circle ({sqrt(2)});
      \begin{scope}[shift={(1,1)}, rotate=45, scale=0.5]
        \draw[thick, dotted, smooth, samples=200, domain=0:360, variable=\s]
          plot ({cos(\s)}, {3*cos(\s)*sin(\s)});
      \end{scope}
    \end{scope}
  \end{scope}
  \fill[squareB] (0,1.8047) circle (1.2pt);
  \fill[squareA] (2.7071,-0.4061) circle (1.2pt);
  \fill[diagcol] (2.7071,1.3986) circle (1.2pt);
  \draw[->, >=stealth, thick, shorten <=3pt, shorten >=3pt] (0,1.8047) -- (2.7071,1.3986);
  \draw[->, >=stealth, thick, shorten <=3pt, shorten >=3pt] (0,1.3333) -- (2,1.0333);
  \draw[thin] (1.2929,0.6680) -- (1.2929,-0.1939);
  \draw[thin] (2.7071,1.3986) -- (2.7071,-0.4061);
  \draw[thin] (2,1.0333) -- (2,-0.3);
  \node[font=\small] at (0,2.2357) {$\textup{Chow}(\pi)$};
  \node[left=2pt] at (0,1.3333) {$K$};
  \node[below=1pt] (fK) at (2,-0.3) {$f(K)$};
  \node[anchor=base] at (0,0 |- fK.base) {$B\times \mathbb{R}^N$};
\end{tikzpicture}}
\end{equation}
We can extend $f$ to a continuous map $K \subset U \to \R^N$, where
$U$ is open, and construct a homeomorphism
$$
U \times \R^N \owns (u,y) \xrightarrow{\quad T_f\quad } 
(u,y+f(u)) \in U \times \R^N \,. 
$$
The continuous family $T_{tf}$ for $t\in [0,1]$ contains the identity map $T_0$, whence it acts
trivially on insertions.  Therefore,
$$
\kappa = \kappa_f \quad \textup{in $\bPi^*$}
$$
where the insertion 
$$
\kappa_f = (T_{f})_* (\kappa \boxtimes \pt)
$$
is supported on the set $\{(k,f(k))\} \subset K \times \R^N$ for the
family \eqref{eq:120}. Crucially, the support of $\kappa_f$ has at
most one point over each point $(b,y)$ of the enlarged base $B \times \R^N$; this means that at most \emph{one} cycle $Z_{b,y}$ contributes to the curve counts for
a given $b$. Shrinking the whole family to an open neighborhood of the
union $\bigcup_{b,y} Z_{b,y}$ makes it possible to deform each cycle
$Z$ 
in $K$ essentially independently. 

In an open neighborhood of $Z$, we can reglue along the flows of
vector fields. This is an important technique, and with the $c_1(X)\ge
0$ assumption it 
is powerful enough to perturb $Z$ to a union of smooth cycles. This is how the eventual reduction to the
  case of local curves becomes visible at the horizon. The path to the finish, however, lies through
  the need to work with complex manifolds that cannot be embedded in some
  projective space, something we warned about in footnote \ref{innocent}.

  On the Gromov-Witten side, leaving the world of quasiprojective
  manifolds is not an issue, as everything is defined for real
  symplectic manifolds. In fact, it is even OK to use a complex 
  structure that is not integrable in the neighborhood of $Z$.
  Those were used by Ionel and Parker to prove Gopakumar-Vafa
  integrality in a similar setting \cite{IP}. Pardon cites \cite{IP}
  as an important source of inspiration. On the DT side, however, this is a 
  much less explored terrain\footnote{Pardon writes:
   \emph{we believe that there is no essential difficulty in translating everything
to the complex analytic setting by substituting the theory of Douady spaces in place of
the theory of Hilbert schemes. Unfortunately, we do not know a
reference for this}.}.

\subsection{}

To see the project through, Pardon employs families over totally 
unconventional bases $B$. People in enumerative
geometry find this very fresh and exciting. For a simple example,
suppose we have a complex-analytic family over $\C\bP^1\cong S^2$.
We can triangulate $\C\bP^1$ and identify each triangle with a face of
a tetrahedron $\tetrahedron \subset \R^3$ by a \emph{real}-analytic map, like in
\begin{equation}
  \label{eq:105_}
    \raisebox{-2cm}{\includegraphics[scale=0.6]{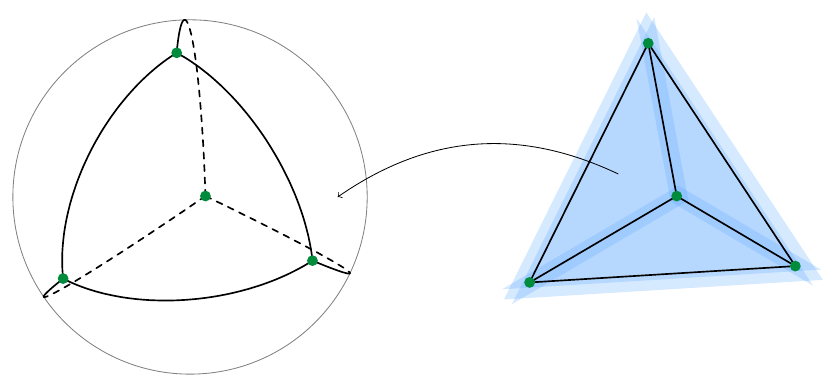}}
\end{equation}
This will produce a real-analytic family over the surface
$B_{\tetrahedron}$ of the tetrahedron, which
will complex-analytically extend to a small neighborhood of $B_{\tetrahedron}$
in the union of 4 complex planes. The fact that the base of the new family is
reducible is an extra bonus --- it allows one to deal with each component
separately, as if we had partitions of unity in the complex world. 

The final result of \cite{JP4} is the primary GW/DT
correspondence for all 3-folds $X$ with $c_1(X) \ge 0$. It reads
\begin{Theorem}[Pardon \cite{JP4}, Theorem 1.7]
  For any element $\gamma\in H^*_c(\mathcal{Z}_{\mathrm{sF}}/\mathrm{Cpx}_3)$
  of chern number $k$, the power series $\mathrm{GW}(\gamma)$ and
  $\mathrm{PT}(\gamma)$ satisfy the MNOP correspondence with weight $k$. In
  particular, Conjecture~1.6 holds if $X$ (or, more generally, every fiber of
  $X\to B$) is semi-Fano (meaning the evaluation of $c_1$ on every curve is
  $\ge 0$).
\end{Theorem}
This is a major, major result. It is the exclamation point in
Pardon's Fields Medal citation, the concluding paragraph of which
reads: \emph{Most recently, Pardon made a major breakthrough in enumerative geometry, namely in the
problem of comparing different methods that have been proposed to count curves in certain
complex 3-folds. Maulik, Nekrasov, Okounkov and Pandharipande had conjectured a deep and
surprising connection between the generating functions for Gromov-Witten invariants and
Donaldson-Thomas invariants. Pardon proposed a highly innovative approach to this problem
when the anti-canonical bundle is nef.}

I would like to ask the reader to join me in heartfelt congratulations
to John Pardon on being awarded the Fields Medal and wish him fair
winds and following seas for his continuing voyage of great geometric
discoveries. 

\appendix

\section{Appendix}

\subsection{Continuity}\label{A1} 
As we  will see in a moment, any map $f:\R^n \to \R^m$ given by
polynomials is continuous\footnote{it is even smooth, that is,
  infinitely differentiable}, so let's pick one and try to abstract the
general definition of continuity from it. Consider the map
in Figure \eqref{eq:88}
\begin{equation}
  \label{eq:88}
  \raisebox{-3cm}{\includegraphics[height=150pt]{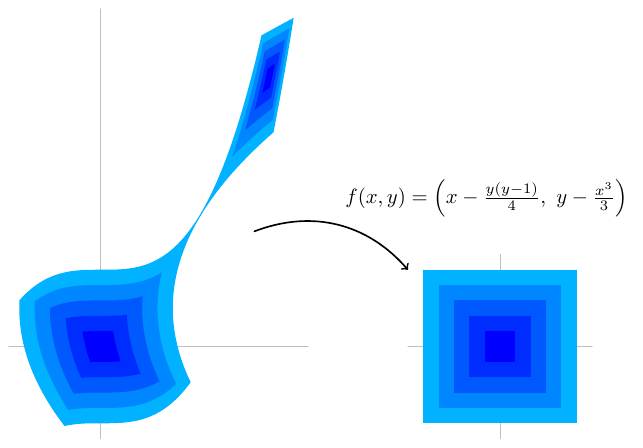}}
\end{equation}
which is just some random polynomial map $f: \R^2 \to \R^2$ taking
the origin $(0,0)$ to itself. What does it do to the nearby
points? We want to say that the closer is $(x,y)$ to the origin in
the source of $f$, the closer is $f(x,y)$ to $f(0,0)$ in the target of
$f$.

Let's pick some measure of proximity and, in order not to tie
ourselves to the Euclidean distance in $\R^2$, let's choose
\begin{equation}
  \label{eq:89}
  \|(x_1,y_1), (x_2,y_2) \|_\infty = \max( |x_1-x_2|,|y_1-y_2|) \,. 
\end{equation}
In English, \eqref{eq:89} means that
two points of $\R^2$ are $< \varepsilon$ apart if and only if both
of their coordinates are $<\varepsilon$ apart. In particular, the
open 
unit ball $B_{1}$ for this distance, that is, the set of points at distance
$<1$ from the origin is the open unit square in the plane. On the right in \eqref{eq:88}, we
have plotted the balls $B_{\varepsilon_i}$ for
$\varepsilon_i \in \{\frac15,\frac25,\frac35,\frac45,1\}$, while on
the left we have their preimages under $f$
\begin{equation}
  \label{eq:90}
  f^{-1}(B_{\varepsilon_i}) = \{(x,y), f(x,y) \in
  B_{\varepsilon_i}\} \,. 
\end{equation}
These are funny looking sets, but our concern now is their behavior near
the origin, which lies in all of them by construction. Note that
each of them contains the origin in its \emph{interior}. In
particular, each of the sets \eqref{eq:90} contains a sufficiently
small open ball $B_{\delta_i}$ of size $\delta_i>0$ around the
origin. This is the famous ``for any $\varepsilon$, there exists
$\delta$'' story. For all  $(x,y)\in B_{\delta_i}$, we have
$f(x,y)\in B_{\varepsilon_i}$, which quantifies the ``the closer
$\dots$ the closer $\dots$'' sentence above. 

Clearly, the exact measure \eqref{eq:89} of proximity used is not
important. To see the important point more clearly, let us talk
about some abstract map $f$, taking a point $\boldsymbol{a}$
to a point $\boldsymbol{b} =
f(\boldsymbol{a})$. The key fact is that whenever $\boldsymbol{b}$
lies in the interior of some set $B$, be it a circle, or a square, or some other shape,
then $\boldsymbol{a}$ lies in the interior of  $f^{-1}(B)$. What is
the precise meaning of  $\boldsymbol{b} \in B$ being an \emph{interior point}?  It
means that $B$ contains some neighborhood
$U$ of $\boldsymbol{b}$, where, by definition, a neighborhood is an arbitrary \emph{open}
set containing $\boldsymbol{b}$. I hope the reader is not ready to give up and
wants to know the precise definition of an open set. What is it, finally?

Well, in the general definition of a \emph{topological space} $X$,
one can declare an arbitrary collection of subsets of $X$ open as long as: (i) the empty set is open, (ii) the whole
space $X$ is open, and (iii) open sets are closed under arbitrary
unions and finite intersections. Our goal in these notes, however,
is to do ``normal'', everyday topology in which a set $U \subset \R^n$ is
declared open if, together with every point $\boldsymbol{b}$, it contains a
sufficiently small ball (or cube, or $\dots$) centered at
$\boldsymbol{b}$. 

Whatever the definition of the open sets, a map $f$ is continuous if
and only if the \emph{preimage} of an open set is open. This
definition is both short and useful, and I hope that after the above discussion
the reader can see how it translates into the  $\forall \varepsilon
\, 
\exists \delta$ parlance. It is also good to check that one can add and
multiply continuous functions, which shows that our $f$, as well as
any other maps given by polynomials, is indeed
continuous.

\subsection{Manifolds}\label{A2}

All of our manifolds  and orbifolds $M$
are assumed to be Hausdorff and second-countable. 
Second countable means that there are
countably many open sets $U_i\subset M$ which generate all open sets by taking
unions. Assuming it is the set-theoretic defense
against spaces that require uncountably many charts. Those do not
appear naturally in our story, anyway, but do present a problem for, 
essentially, every single technical tool people use on manifolds, including
partition of unity, metrics, integration, transversality etc.
All of those involve summing contributions from charts, and
there is no meaningful way to sum uncountably many nonzero numbers. 

A topological space $X$ is called
Hausdorff if any pair $x_1 \ne x_2$ has nonintersecting
neighborhoods $U_1 \cap U_2 = \varnothing$ in $X$.
This is an obvious property of the topology of $\R^n$ and
the reader may wonder why people find it important.
The main reason is that quotients, including quotients by an
action of a group, are typically \emph{not} Hausdorff.

For a simple example, consider the action of additive group $\R$ on
$\R^2$ by
$$
(x,y) \mapsto ( x +ty, y) \,, \quad t \in \R \,.
$$
The orbits of this action are plotted in \eqref{eq:91}
\begin{equation}
  \label{eq:91}
  \raisebox{-0.75cm}{\begin{tikzpicture}[x=3cm, y=1.5cm]
  \definecolor{linecol}{rgb}{0,0.7,1}     
\colorlet{pointcol}{blue}  
  \foreach \i in {-3,-2,-1,1,2,3,4,5,6,7,8,9,10} {
    \draw[linecol, very thin] (-2,\i/10) -- (2,\i/10);
  }
  \foreach \i in {-40,...,40} {
    \fill[pointcol] (\i/20,0) circle (0.8pt);
  }
\end{tikzpicture}}
\end{equation}
Each horizontal line $y\ne 0$ is an orbit and each point $(x,0)$ on
the $x$-axis is an orbit. These orbits are points in the quotient and
any neighborhoods of the orbits $(x_1,0)$ and $(x_2,0)$ share points of the form
$\{y=\varepsilon\}$. 

Being in the same orbit of a group or, more generally,
being isomorphic with respect to some notion of isomorphism, is
a property that may \emph{break} in the limit. In the limit, we
will get a pair of points $x_1,x_2$ which are not isomorphic
themselves but which have arbitrarily small isomorphic perturbations.
These create all sorts of problems, which we avoid  by making
the Hausdorff assumption.

\subsection{Complex numbers}\label{A3} 
Numbers of the form
\begin{equation}
  \label{eq:92}
  z = x + i y\,, \quad x,y \in \R 
\end{equation}
can be added and multiplied using the rule $i^2=-1$. These are
typically plotted at points $(x,y)$ of the complex plane $\C \cong
\R^2$.
\begin{equation}
  \label{eq:94}
  \raisebox{-2cm}{\begin{tikzpicture}[scale=1.3, >=stealth]
  \draw[->] (-0.5,0) -- (4.6,0) node[right] {$\Re z$};
  \draw[->] (0,-0.5) -- (0,2.5) node[right] {$\Im z$};

  \draw[dashed, gray] (3,0) -- (3,2);
  \draw[dashed, gray] (0,2) -- (3,2);
  \node[below] at (3,0) {$x$};
  \node[left]  at (0,2) {$y$};

  \draw[thick, clr2] (0,0) -- (3,2)
       node[midway, above, sloped] {$|z|=\sqrt{x^2+y^2}$};
  \fill[clr2] (3,2) circle (1.5pt) node[above right,black] {$z=x+iy$};

  \draw[clr1, thick, ->] (1.1,0) arc (0:33.69:1.1);
  \node[clr1, anchor=west] at (1.2,0.28) {$\arg z$};
\end{tikzpicture}}
\end{equation}
Addition and multiplication of complex numbers is 
equivalent to the addition and multiplication of matrices of the
form
\begin{equation}
  \label{eq:93}
  Z =
  \begin{bmatrix}
    x & -y \\
    y & x 
  \end{bmatrix}
\end{equation}
which is the matrix by which multiplication by $z$ acts on the
coordinates of the complex plane. We recognize in \eqref{eq:93}
a matrix that dilates by the absolute value $|z| = \sqrt{x^2+y^2}$ and rotates by
the angle $\arg z\in \R/2\pi \Z$. As a result we infer
\begin{equation}
  \label{eq:95}
  | z_1 z_2| = |z_1| |z_2|\,, \quad  \arg(z_1 z_2) = \arg(z_1) +
  \arg(z_2) \,. 
\end{equation}
In particular, every nonzero complex number $z$ has its inverse
$z^{-1}$, with
\begin{equation}
  \label{eq:95b}
  | z^{-1}| = |z|^{-1}\,, \quad  \arg(z^{-1}) = - \arg(z) \,, 
\end{equation}
which means that one can divide by nonzero complex numbers, that is,
complex numbers form a \emph{field}.

Every nonzero complex number has \emph{two square roots} which
differ by a sign
\begin{equation}
  \label{eq:96}
  | \pm \sqrt{z}| = |z|^{1/2}  \,, \quad \arg(\pm \sqrt{z}) =
  \frac{\arg(z)}{2}, \frac{\arg(z)}{2}+\pi, 
\end{equation}
see Figure \eqref{eq:97} 
\begin{equation}
  \label{eq:97}
  \raisebox{-2cm}{\begin{tikzpicture}
    \draw (-3,0)--(3,0); 
    \draw[thick,clr2] (0,0) -- (60:2);
    \draw[->,dashed,clr2, thick] (62:2) arc (62:58+360:2);
    \draw[thick,clr1] (0,0) -- (30:1.4142);
    \draw[thick,clr1] (0,0) -- (30+180:1.4142);
    \draw[->,dashed,clr1, thick] (32: 1.4142) arc (32:32+176: 1.4142);
    \fill[clr2] (60:2) circle (2pt) node[black,above right, inner
    sep= 3 pt] {$z$};
    \fill[clr1] (30:1.4142) circle (2pt) node[black,below right, inner
    sep= -1 pt] {$\sqrt{z}$};
     \fill[clr1] (30+180:1.4142) circle (2pt) node[black,below right, inner
    sep= -1 pt] {$-\sqrt{z}$};
  \end{tikzpicture}}
\end{equation}
and note that $\sqrt{z}$ and $-\sqrt{z}$ exchange places if $z$ goes
full circle around the origin. This means that the function $\sqrt{z}$
has naturally two branches, and there is no way around it, as we
saw in the analysis of the elliptic integral.

One can integrate and differentiate functions of a complex variable,
solve algebraic and differential equations for them etc. Often, functions of a
real variable are extended to complex arguments by simply plugging
complex numbers in the corresponding series. For example, we have
\begin{align}
  e^{iy} &= 1 + iy - \frac{y^2}{2!} - i\,\frac{y^3}{3!} +
           \frac{y^4}{4!} + i\,\frac{y^5}{5!} -  \frac{y^6}{6!}+\cdots
           \notag \\ 
           & = \cos(y) + i \sin(y) \,, 
  \label{eq:98}
\end{align}
a special case of which we saw in \eqref{eq:99}. 

\subsection{Groups}\label{A4}

A \emph{group} is a set $G$ together with a binary product  operation
$G \times G \to G$ such that
\begin{enumerate}
  \item[(1)] (Associativity) $(g_1 \cdot g_2) \cdot g_3 = g_1 \cdot (g_2 \cdot g_3)$
        for all $g_1,g_2,g_3 \in G$.
  \item[(2)] (Identity) There is an element $\mathbb{1} \in G$ such that
        $\mathbb{1} \cdot g_1 = g_1 \cdot \mathbb{1} = g_1$ for all $g_1 \in G$.
  \item[(3)] (Inverse) For every $g_1 \in G$ there is an element $g_1^{-1} \in G$
        such that $g_1 \cdot g_1^{-1} = g_1^{-1} \cdot g_1 = \mathbb{1}$.
\end{enumerate}
In addition, the set $G$ may have the structure of a topological space or a smooth
manifold, in which case it is natural to require that the product and
the inverse maps 
are continuous or smooth. This is called a \emph{topological
  group} or \emph{Lie group}, respectively. For example, motions,
congruences, and similarity transformations of $\R^2$ are Lie groups.
Another example is the group $U(n)$ of all $n\times n$ unitary
matrices. As a corollary of Pardon's Theorem \ref{t2}, every orbifold
satisfying its hypotheses is a global quotient by a Lie group and, in
fact, by the group $U(n)$ for some sufficiently large $n$.

A map $f: G\to H$ between two groups is called a homomorphism if
$$
f(g_1 g_2) = f(g_1) f(g_2) \,. 
$$
It is a good idea to check this implies $f(\mathbb{1}_G) =
\mathbb{1}_H$ and that $f$ takes inverse to inverse. A homomorphism
defines a subgroup
$$
\operatorname{Im} f = \{f(g), g\in G\} \subset H
$$
and a \href{https://en.wikipedia.org/wiki/Normal_subgroup}{normal} subgroup
$$
\Ker f = \{g, f(g) = \mathbb{1}_H\} \subset G\,. 
$$
By definition, a finite group $G$ is simple if it does not have any
normal subgroups other than the identity $\{\mathbb{1}_G\}$ or the
whole group. All finite groups are iterated
\href{https://en.wikipedia.org/wiki/Group_extension}{extensions} of
simple groups, the classification of which is a monumental achievement of
20th-century mathematics. A computer-checked formalization of the
classification in the Lean proof assistant was announced in October
2026 by Axiom Math \cite{AxiomCFSG}. 

The simplest simple groups are groups of prime order. It follows from
\eqref{eq:125} that the order of any subgroup divides the order of the
group. Therefore, groups of prime order $p$ are simple and also
generated by any $g\ne \mathbb{1}_G$. Hence $G\cong \Z/p$. 

The next simplest family of finite simple groups are the
\emph{alternating} groups $A(n)$, defined as follows. 
The set $S(n)$ of all permutations of $n$ objects is called the
\emph{symmetric group}. We have
\[
\textup{order} (S(n)) = |S(n)| = n! = n(n-1)\cdots 3\cdot 2 \cdot 1
\,.
\]
Its action permuting variables $x_1,\dots,x_n$ leaves the polynomial
\[
  \Delta(x) = \prod_{i<j} (x_i - x_j)
\]
invariant up to a sign. The corresponding sign
\[
  g \cdot \Delta(x) = \sgn(g) \, \Delta(x)
\]
is called the sign of a permutation. It gives a homomorphism $\sgn: S(n)
\to \{\pm 1\}$. The group
\[
  A(n) = \Ker \sgn \,,
\]
formed by \emph{even} permutations, is called the \emph{alternating}
group. This group is simple for $n\ge 5$, which is precisely the
reason why a general equation of degree $\ge 5$ cannot be solved
in radicals. The books \cites{Artin,Shafarevich} are a wonderful place
to read about this, as well as many other amazing and important
facts about groups\footnote{and many other mathematical objects we met
in these notes}. 

The main examples of Lie groups are groups of matrices with real or complex
coefficients, satisfying such conditions as unitarity or
orthogonality. Similar groups may be defined over other fields
$\Bbbk$, and when the field $\Bbbk$ is finite we get finite groups.
There are 16 families of such \emph{finite groups of Lie type} that
are simple. The rest of the classification is 26 sporadic groups. The
largest of them is called the Monster group. It has 
\begin{align*}
  |G_{\textup{Monster}}| &= 2^{46} \cdot 3^{20} \cdot 5^{9} \cdot 7^{6} \cdot 11^{2} \cdot 13^{3} \cdot 17 \cdot 19 \cdot 23 \cdot 29 \cdot 31 \cdot 41 \cdot 47 \cdot 59 \cdot 71 \\
                           & \approx 8.08 \times 10^{53}
\end{align*}
elements, 
which is several thousand times larger than the estimated number
of atoms in the planet Earth.

By definition, all finite groups are iterated extensions of simple groups, in a way that
may be loosely compared to how the periodic table of elements contains
the ingredients of every possible chemical molecule. To continue the
analogy, in the same way hydrogen and helium completely dominate the ordinary
matter in the universe, there is evidence that most finite groups are
extensions of just $\Z/2$'s, with a rare mix of $\Z/3$.
See \cite{BEO} for the state of matters at the turn of the
century, which must be rather outdated by now.

\subsection{Trees}\label{A_trees} 

This section is added by popular demand to explain the enumeration of trees in Section \ref{s_trees}. Note
that
$$
R(z)-T(z) = \sum_{n} (n-1) t_n z^n
$$
is the enumeration of trees with a marked \emph{edge}. Splitting the tree
along the edge gives an unordered pair of trees, with a marked vertex
each, 
whence \eqref{eq:102}.

To see that
$$
T(z) = \sum_{n>0}\frac{n^{n-2}}{n!} \, z^n
$$
is the solution of \eqref{eq:102}, introduce the function
\begin{equation}
  \label{eq:122}
   F(t,z) = \sum_{n\ge 0} \frac{t(t+n)^{n-1}}{n!}\, z^n
\end{equation}
of an auxiliary parameter $t$. The polynomials of $t$ appearing in it
are known as the \emph{Abel polynomials} \cite{Abel}. The function
\eqref{eq:122}
is the unique solution of the equation
\begin{equation}
  \label{eq:123}
  \frac{\partial}{\partial t} F(t,z) = z F(t+1,z)\,, 
\end{equation}
satisfying $F(0,z)=1$ and  the additional condition that the coefficient of $z^n$ is a
polynomial of $t$ of degree at most $n$. The last condition may also
be phrased as the existence of the limit $\lim_{a\to \infty}
F(at,z/a)$. Clearly, if it exists, the limit has to equal $e^{tz}$ by
\eqref{eq:123}. From this characterization of \eqref{eq:122}, it follows
that
\begin{equation}
  \label{eq:124}
  F(t+s,z) = F(t,z) F(s,z) \,. 
\end{equation}
Extracting the coefficient of $ts$ in \eqref{eq:124} gives
\eqref{eq:102} and finishes the proof.

In view of \eqref{eq:124}, it is natural to take the logarithm of
$F(t,z)$ and, in effect, one finds that
\[
  \ln F(t,z) = t R(z)
\]
where $R(z)$ is the generating function for the rooted trees. This may
be interpreted combinatorially by splitting trees at a vertex, instead
of splitting them at an edge as we did above. 


\end{document}